\documentclass[10pt]{article}
\usepackage[T1]{fontenc}
\usepackage{amsmath,amsthm,amssymb,amsfonts,mathtools,mathrsfs,enumerate}
\usepackage[usenames,dvipsnames]{color}
\usepackage{graphicx,psfrag,epsfig,ifpdf}
\usepackage{subcaption} 
\usepackage{float}
\usepackage{mathabx}
\usepackage{authblk}

\usepackage{pstricks}
\usepackage{pst-bezier}
\usepackage{pst-all}
\usepackage[all]{xy}
\usepackage{nicefrac} 
\usepackage{xfrac}  
\usepackage{frcursive}
\usepackage{tikz-cd} 

\newcounter{parag}[subsection]

\newcounter{paraga}[subsection]
\renewcommand{\theparaga}{{\bf\arabic{paraga}.}}
\newcommand{\paraga}{\medskip \addtocounter{paraga}{1}
\noindent{\theparaga\ } }

\newcounter{pparag}

\newtheorem{theorem}{Theorem}

\newtheorem{lemma}{Lemma}
\newtheorem{proposition}{Proposition}

\newtheorem{definition}{Definition}

\newtheorem*{condition*}{Graph Condition}

\newcommand\beq{\begin{equation}}
\newcommand\eeq{\end{equation}}

\newcommand\al{\alpha}

\newcommand\ga{\gamma}

\newcommand\de{\delta}

\newcommand\eps{{\varepsilon}}
\newcommand\ka{\kappa}
\newcommand\la{\lambda}

\newcommand\om{\omega}

\newcommand\sig{{\sigma}}

\newcommand\ph{\varphi}

\newcommand\jF{{\mathscr F}}

\newcommand\jV{{\mathscr V}}

\newcommand\A{{\mathbb A}}

\newcommand\C{{\mathbb C}}

\newcommand\N{{\mathbb N}}

\newcommand\R{{\mathbb R}}
\newcommand\T{{\mathbb T}}
\newcommand\Z{{\mathbb Z}}

\newcommand\cP{{\mathcal P}}

\newcommand\cA{{\mathcal A}}
\newcommand\cC{{\mathcal C}}
\newcommand\cH{{\mathcal H}}

\def\abs#1{\left\vert#1\right\vert}
\def\norm#1{\Vert#1\Vert}
\newcommand\demi{{\frac{1}{2}}}

\newcommand\setm{\setminus}

\newcommand\Lip{{\rm Lip\,}}

\newcommand\ov{\overline}
\newcommand\til{\widetilde}
\newcommand\ha{\widehat}

\newcommand\inv{^{-1}}
\newcommand\Id{{\rm Id}}
\newcommand\bu{{\bullet}}

\def\cD{{\mathcal D}}
\def\cW{{\mathcal W}}
\def\cO{{\mathcal O}}
\def\cB{{\mathcal B}}
\def\om{\omega}
\def\bw{{\bf w}}
\def\brho{{\boldsymbol \rho}}
\def\bde{{\boldsymbol \delta}}
\def\cF{{\mathcal F}}

\def\abs#1{\left\vert#1\right\vert}
\def\norm#1{\Vert#1\Vert}

\newcommand{\Tore}{\mathbb{T}}

\newcommand{\Fzero}{\mathcal{F}_0}
\newcommand{\Fmu}{\mathcal{F}_\mu}
\newcommand{\bigO}[1]{\ensuremath{\mathop{}\mathopen{}O\mathopen{}\left(#1\right)}}
\newcommand{\smallO}[1]{\ensuremath{\mathop{}\mathopen{}o\mathopen{}\left(#1\right)}}
\newcommand{\funCr}[1]{\mathcal{C}^{#1}}
\newcommand{\func}[1]{\mathcal{C}^{\tiny \infty}(#1)}
\newcommand{\funcs}[3]{\mathcal{C}^{#3}(#1, #2)}

\def\th{\theta}

\newcommand{\AuthorAffils}{%
  \par\medskip
  \noindent\textbf{Oscar Cosserat}\\
  Instituto de Ciencias Matemáticas (CSIC-UAM-UC3M-UCM), Campus de
Cantoblanco, C. Nicolas Cabrera, 15, 28049 Madrid, Spain\\
  \texttt{oscar.cosserat@icmat.es}

  \par\medskip
  \noindent\textbf{Jean-Pierre Marco}\\
  Institut de Mathématiques de Jussieu-Paris Rive Gauche (Sorbonne Université-CNRS), Université Paris Cité, Campus Pierre et Marie Curie, 4 place Jussieu, 75252 Paris Cedex 05, France\\
  \texttt{jean-pierre.marco@imj-prg.fr}
}

\AtEndDocument{\AuthorAffils}

\begin{document}

\title{Nearly optimal uniform lower bounds of the splitting\\  in analytic near-integrable Hamiltonian systems}

\author{Oscar Cosserat and Jean-Pierre Marco}

\date{}

\maketitle

\vskip5mm

\begin{abstract}
We construct an example of an analytic perturbation of an integrable  Hamiltonian system in action-angle form on $T^* \Tore^n,$ $n \geq 3$, such that the splitting angles of the stable and unstable manifolds of simple resonant tori in the perturbed system are bounded from below by a nearly optimal exponential estimate. Our method is geometric and does not rely on any convexity assumption.
\end{abstract}

\vskip2cm


\section{Introduction}

In this introduction we assume that the reader has some familiarity with the notion of splitting angles and their various definitions. We refer to the next section for precise information. 


\subsection{A quick review about the splitting of separatrices}


\paraga {\em Smallness of the splitting.} As was first noticed by Poincaré (\cite{poincare1890, barrow1994}), transverse intersections of stable and unstable manifolds of invariant objects play a crucial role in dynamics, especially in the context of perturbations of integrable Hamiltonian systems. In his famous
Memoir on the restricted three-body problem,  he exhibited the two degree-of-freedom Hamiltonian
$$
F_{\eps,\mu}(\th,r)=-r_1-r_2^2+2\eps\sin^2(\theta_2/2)+\eps\mu\cos \theta_1\sin\theta_2
$$
where $r_i\in\R$ and $\theta_i\in\T$ and where $\mu<\!\!\!<\eps$ are two small parameters. 
The unperturbed torus $r=0$ breaks down when $\eps\neq 0,\mu=0$ and gives rise to a family of periodic orbits $\ga_{\eps,0}$ whose stable and unstable manifolds coincide.  Poincaré proved that when $\mu\neq 0$ is small enough with respect to $\eps$, the stable and unstable manifolds of the corresponding periodic orbits  $\ga_{\eps,\mu}$ no longer coincide but instead admit a transverse intersection\footnote{a homoclinic orbit} with an angle - the {\em splitting} of the invariant manifolds - proportional to $\eps\mu$ (see \cite{poincare1899}, e.g. p 223). The main remark is that $\mu$ has to be chosen exponentially small with respect to $\eps$ to ensure the validity of the various approximations involved in the proof, so that the splitting turns out to be exponentially small with respect to the size of the perturbation. 


\paraga {\em Diffusion and splitting.} The clever use of two parameters simplify a lot the study, but the exponential smallness of the splitting angle is a general feature of  perturbed systems of the form
\beq\label{eq:pertham}
H_\eps(\theta,r)=h(r)+\eps f(\theta,r),
\eeq
which makes its explicit determination beyond the scope of the usual theory of perturbations. In his 1963 paper, Melnikov  elaborated on the original Poincaré ideas 
(see \cite{GH} for a simple presentation) and derived a systematic approach to detect the existence of transverse homoclinic intersections,
together  with the germ of a method to estimate the splitting angles.
Soon after, the interest in this issue has been greatly renewed by the seminal paper of Arnol'd (\cite{arnold1964}), in which the first example of an unstable perturbation of an integrable system was constructed. 
Arnol'd's perturbed system
involves a two-parameter trick similar to Poincaré's one and reads
$$
H_{\eps,\mu}(\theta,r)=\demi(r_1^2+r_2^2+r_3)+\eps(1-\cos \theta_1)+\eps\mu(1-\cos \theta_1)P(\theta_2,\theta_3)
$$
where $r_i\in\R$ and $\theta_i\in\T$, and where $P$ is a suitable trigonometric polynomial. When $\mu=0$, the role of $\eps$ is to create a one-parameter family of hyperbolic two-dimensional tori (in any fixed energy level) whose stable and unstable manifolds coincide, while the role of 
$\mu$ is then to deform these manifolds 
in order to obtain heteroclinic intersections between nearby tori. As in Poincaré's proof, the parameter $\mu$ has to be chosen exponentially small with respect to $\eps$ - more precisely of order $e^{-1/\sqrt\eps}$ - and the 
 splitting angles are again proportional to $\eps\mu$. The main result proved by Arnol'd is that the system $H_{\eps,\mu}$ admits unstable orbits, which experience an $O(1)$ drift along the $r_1$ axis, {\em independent of the size of $\eps$} provided that $\mu$ has been chosen small enough relative to $\eps$. This phenomenon has been called ``Arnol'd diffusion'' since then. At the beginning of his paper Arnol'd announces (without proof) that the {\em diffusion time}\footnote{more precisely, Arnol'd speaks about the diffusion velocity} 
 in the previous system, that is, the time needed for an orbit to experience a drift of length one, is of order $e^{1/\sqrt\eps}$, and is therefore directly connected to the size of the splitting angles. The central question of the possible diffusion times in general systems \eqref{eq:pertham} then motivated an extensive development of the determination of the size of the splitting angles in such systems.


\paraga {\em Exponential stability and optimality questions.} As is well-known, in the opposite direction, Nekhoroshev's theory (\cite{Nek77,Nek79}) and its developments enable one to prove that the actions in systems
\eqref{eq:pertham} remain localized in small domains during very long times, namely, exponentially long with respect to $1/\eps$  in the case of analytic systems. When the unperturbed system $h$ is analytic and quasi-convex, it was proved by Lochak \cite{lochak1992} and Pöschel \cite{poschel1993} that the stability time for analytic perturbations is bounded from below 
by  $\exp \big((1/\eps)^{1/2n}\big)$, where $n$ is the number of degrees of freedom of the system. This lower bound was  improved by Bounemoura-Marco (\cite{BouMa}) and then by Jianlu Zhang and Ke Zhang  (\cite{KeZhang2}) who obtained the value $\exp \big((1/\eps)^{1/2(n-2)-\sig}\big)$ (where $\sig>0$ is arbitrarily small) in the analytic class.

The next natural question is to know whether this latter bound is optimal, in the sense that there exists an example of perturbed integrable system  with unstable orbits whose drifting time is only slightly larger that the previous bound, for a small enough size of the perturbation. This question was investigated first in Marco-Sauzin \cite{JPM2002}  for quasi-convex systems in the Gevrey (and non analytic) classes, then by
Lochak-Marco (\cite{LochMar}) in the analytic class (bound $\leq  \exp (1/\eps)^{1/2(n-3)}$), and finally by Ke Zhang (\cite{KeZhang1}) who reached the value $\exp (1/\eps)^{1/2(n-2)}$.

Besides their own interest, these studies also implicitly show that the main mechanism which yields the existence of orbits violating the Nekhoroshev stability bounds {\em for quasi-convex systems} is essentially the Arnol'd diffusion phenomenon. However, the Nekhoroshev theory applies to a much larger class of unperturbed systems than the quasi-convex ones, namely the {\em steep}  systems, with much more intricate exponents (see Niederman \cite{N22}, Guzzo-Chierchia-Benettin \cite{GCB16}). It is still an open question to determine the instability mechanism which prevails for such steep systems and to analyze the optimality of the stability exponents. However, recent unpublished studies -still partially based on the determination of the splitting angles-  seem to prove that Arnol'd diffusion {\em cannot} play the same role as in the quasi-convex case for this extended setting.


\paraga {\em Existence of homoclinic orbits.}
The splitting of invariant manifolds is well-defined only once the intersection of those manifolds is proved to exist. The Poincaré-Melnikov is one method for proving the existence of such intersections, but it is by no way the only possible one. Indeed, variational methods in the presence of convexity assumptions have proved to be very efficient, beginning with the works by Bolotin \cite{bolotin1997} and culminating with 
the so-called {\em weak KAM theory} of Fathi (see the extensive presentation on Fathi's webpage). 
\vskip1mm
Symplectic approaches based on the intersection properties of Lagrangian submanifolds (related to the famous Arnol'd conjecture on such intersections), also yield efficient methods to prove the existence of homoclinic orbits, beginning with Eliasson (\cite{eliasson1994}) and, using the more recent notion 
of pseudo-holomorphic curves, Cieliebak-Séré (\cite{CS}).


\paraga {\em Analytic determination of the splitting.} The analytic determination of the splitting has been the object of a huge amount of publications which we will not try to describe here. As far as we know, two major directions have been used until now to tackle this problem,
first a quantitative evolution of the Poincaré-Melnikov method and then the Hamilton-Jacobi method, pertaining to the previous symplectic approach. Regarding the former method, most of the works come from the ``Catalan School'' : I. Baldoma, A. Delshams, E. Fontich, M. Guardia, P. Gutierrez, R. de la Llave, J. Paradela, T. Seara, and go from the explicit determination of the splitting in rapidly forced pendulums 
(see the excellent ``review'' in \cite{GOS}) to a wide variety of contexts, including general proofs of the existence of Arnol'd diffusion in the so called {\em a priori} stable setting (see - amongst many others - \cite{DS,DGS}). As for the Hamilton-Jacobi method introduced in \cite{sauzin2001} and  \cite{lochak2003}), we refer the reader to the crowning achievement \cite{LGS} where a striking application to the Chazy classification of motions in celestial mechanics is obtained.


\subsection{Main goal and content of the paper}
In \cite{lochak2003}, we addressed the question of upper bounds for the splitting in one-parameter families of partially hyperbolic tori coming from the destruction of an $m$-resonant torus of a system \eqref{eq:pertham}, with $n\geq2$. Our method is based on geometric considerations, starting from the Nekhoroshev normal forms for analytic systems, and yields to a separation of the splitting angles into three parts: 
\vskip1mm
- one angle is zero (along the homoclinic orbit);
\vskip1mm
- $m$ angles are of order $\sqrt\eps$;
\vskip1mm
- $n-m-1$ angles admit upper bounds exponentially small with respect to $\eps$.
\vskip1mm
In this work we are mainly concerned with the problem of optimality of the {\em upper bounds} for the latter class of splitting angles. We will
construct an explicit family of nearly integrable Hamiltonian systems on $\A^n$ for $n\geq 4$, which admits a one-parameter family of $1$-resonant tori with 
uniform lower bounds for {\em two} splitting angles. These bounds are nearly optimal for such families: the precise statement is in the next section.

\vskip3mm

The main content of the paper is divided into two parts: Sections 3-4-5-6 and Section 7.  The first one is dedicated to the construction of a family of analytic symplectic {\em diffeomorphisms} on the annulus $\A^2$, for which we are able to compute lower bounds of the splitting of a continuous family of invariant circles. The second one first uses a coupling lemma introduced in \cite{JPM2002} to embed the previous family of  into a family of diffeomorphisms on $\A^n$ and then construct a continuous suspension to get our result. 
Let us describe the plan of the paper more precisely.

\vskip1mm

$\bu$ Section \ref{sec:prel} contains some background for the rest of the article. In particular, we briefly recall the notions of invariant hyperbolic tori, stable and unstable manifolds and splitting angles. We then recall the definition of the splitting matrix together with the upper bounds on the splitting angles depicted in \cite{lochak2003}, and we finally state the main result of the present paper on the estimates from below of the splitting angles.

\vskip1mm

$\bu$ As a first example, Section \ref{sec:compact_support} introduces two simple perturbative families of symplectic diffeomorphisms on $\A^2$ where splitting angles occur. Both  models are  smooth and not analytic, for we make a crucial use of compactly supported functions. They both contain the central ideas underlying the construction in the analytic setting of Sections 4-5-6, which we make clear at the end of  Section \ref{sec:compact_support}.

\vskip1mm

$\bu$ Section \ref{sec:system} introduces a family of {\em analytic}  symplectic {diffeomorphisms} $(\Fmu)_{\mu>0}$ on the 
annulus~$\A^2$, which appears as a perturbation of the product of a harmonic oscillator with a hyperbolic pendulum. We state and prove basic properties of $\Fmu$ and state a first result on the estimates from below of the splitting attached to a one-parameter family of invariant circles which foliate a normally hyperbolic invariant two-dimensional annulus of $\Fmu$.

\vskip1mm

$\bu$ Section \ref{sec:graph_param} makes explicit the description of the stable and unstable manifolds of the previous normally hyperbolic invariant annulus and  invariant circles of $\Fmu$: in particular, we construct graph-parametrizations of those.

\vskip1mm

$\bu$ In section \ref{sec:orbits}, we use the graph-parametrizations of the previous section to deduce the existence of transverse homoclinic intersections of the stable and unstable manifolds and we derive lower bounds for the splitting
of the invariant circles of $\Fmu$. In addition, we get estimates on the intersection angle of the invariant manifolds of the hyperbolic annulus of $\Fmu$.

\vskip1mm

$\bu$ In section \ref{sec:thms}, we embed the system $\Fmu$ into a perturbative family of diffeomorphisms systems on $\A^n$, using a coupling device introduced in \cite{JPM2002}. The lower bounds for the splitting of one-resonant tori in this family is easily got from those of $\Fmu$. Then, using the Kuksin-Pöschel method, we suspend this family  into a family of perturbative Hamiltonian systems and get our main result.

\vskip1mm

$\bu$  The appendix contains two sections. The first one briefly develops some useful results about graph-parametrized submanifolds and their perturbations by small smooth diffeomorphisms. We use these results several times, especially in section \ref{sec:graph_param}. The second one gives a central result about the symplectic geometry of stable and unstable manifolds and provides geometrical tools to achieve the study of invariant circles at the end of section \ref{sec:graph_param}.

\section{Basic definitions and main results}\label{sec:prel}

In this section, we recall various definitions and properties that we will use along this article, in particular those of the splitting matrix and the splitting angles. We then recall the upper bounds obtained in \cite{lochak2003}, where the reader can also find a more complete presentation of the splitting angles. We finally state the main result of the paper on the lower bounds.

\vskip1mm

Although most of the following objects could be defined on cotangent bundles, or more generally exact symplectic manifolds, we will limit ourselves here to the case of the annulus $\A^n$ endowed with the angle-action coordinates 
$(\th,r)$ and the usual symplectic structure. We denote by $d$ the usual product distance on $\A^n$.
Given a Hamiltonian function $H$ on $\A^n$, we denote by $X^H$ the Hamiltonian vector field generated by $H$ and, when $X^H$ is complete, we denote by $\Phi^{tH}$ its associated time-$t$ diffeomorphism.


\subsection{Hyperbolic invariant tori and the splitting of invariant manifolds}


We refer to \cite{HPS} for the various definitions of normal hyperbolicity.

\paraga {\em Hyperbolic tori and symplectic geometry in the discrete case.} Recall that if $\ph$ is a symplectomorphism of $\A^n$ and $\cA$ is a compact normally hyperbolic invariant submanifold of $\A^n$, whose stable and unstable normal dimensions coincide, then $\cA$ is symplectic, its stable and unstable manifolds $W^\pm(\cA)$ are coisotropic and 
their characteristic foliations coincide with the dynamical foliations by the invariant manifolds of the points of $\cA$. 
This is also true in the non-compact case, provided that uniformity conditions are satisfied. We refer to  Appendix  \ref{sec:appB} for more details.

\begin{definition}[Hyperbolic torus]
Let $\ph$ be a symplectomorphism of $\A^n$ and let $1\leq k\leq n$. We say that a $k$-dimensional torus $\T^k$ embedded in $\A^n$ and invariant by $\ph$ is {\em 
$(n-k)$-hyperbolic}, or just hyperbolic for short,  when it is a Lagrangian submanifold of a  normally hyperbolic invariant submanifold of dimension $2k$ of $\A^n$.
\end{definition}

The stable and unstable manifolds of a hyperbolic torus $\T^k$ contained in a normally hyperbolic manifold $\cA$ are the restrictions to $\T^k$ of those of $\cA$. One easily proves that they are immersed Lagrangian submanifolds of $\A^n$ (see Appendix \ref{sec:appB} again). 

\begin{definition}[Homoclinic points] Let $\T^k$ be a hyperbolic torus for $\ph$. 
    A point $\xi \in \A^n$ is said to be \emph{homoclinic to $\T^k$} if there is a point $\gamma \in \T^k$ such that
   $$
        \lim\limits_{n \to \infty}d\big(\ph^n(\xi), \ph^n(\gamma)\big) =         
        \lim\limits_{n \to -\infty}d\big(\ph^n(\xi), \ph^n(\gamma)\big) = 0,
    $$
    so that $\xi\in W^+(\T^k)\cap W^-(\T^k)$.
The point $\xi$ is said to be {\em transverse} if $W^\pm(\T^k)$ transversely intersect at $\xi$ in $\A^n$.
\end{definition}


\paraga {\em Hyperbolic tori and symplectic geometry in the continuous case.} Given a Hamiltonian $H$ on~$\A^n$ with complete vector field $X^H$, a normally hyperbolic invariant submanifold for $X^H$ is also a normally invariant submanifold for $\Phi^H$, and a hyperbolic torus for $X^H$ is also a hyperbolic torus for $\Phi^H$. These objects and their asymptotic manifolds so inherit the same symplectic properties as in the discrete case. The only (but main) difference is that the stable and unstable manifolds of a hyperbolic torus which intersect transversely necessarily contain a homoclinic 1-dimensional orbit since both are Lagrangian and contained in the same energy level. This will be reflected by the vanishing of one splitting angle in the following.


\paraga{\em Splitting directions and angles.}
Let $\ph$ be a  symplectomorphism of $\A^n$ which leaves a hyperbolic $k$-dimensional tori $\T^k$ invariant. 
Let us introduce a useful condition on the invariant manifolds in order to define the splitting of $W^\pm(\T^k)$ in a simple way\footnote{more general conditions can be found in~\cite{lochak2003}}. 

\def\Gr{{\rm Gr}}
\begin{condition*}\label{cond} Let $O$ be an open domain of $\T^n$. Let $p\in\{1,\ldots,+\infty,\om\}$.
We say that $W^{\pm}(\T^k)$ admit  {\em $C^p$ graph-parametri\-zations over $O$} if there are two $C^p$ functions $S^\pm:O\to\R$ such that the graphs 
$$
\Gr(dS^\pm)=\big\{(\th, dS^\pm(\th))\mid \th \in O\big\}
$$
are contained in $W^\pm(\T^k)$.
\end{condition*}

When $W^{\pm}(\T^k)$ admit $C^2$ graph-parametrizations over $O$, a point $\th\in O$ such that 
\beq\label{eq:hompoint}
dS^+(\th)=dS^-(\th)=r
\eeq
gives rise to a homoclinic point $(\th,r)$, for which we define the splitting in the following way.

\begin{definition}[Splitting matrices and angles] Assume that $W^{\pm}(\T^k)$ admit $C^2$ graph parametri\-zations $dS^\pm$ over $O$ and fix a homoclinic point $\xi=(\th,r)$ satisfying \eqref{eq:hompoint}.
We define the {\em splitting matrix $\mathfrak{S}(\xi, \ph)$ at  $\xi$} as the Hessian matrix of the difference $S^+ - S^-$ at the point $\theta$, that is: 
\begin{equation}
\mathfrak{S}(\xi, \ph)=\big[\partial_{\theta_i \theta_j}^2 (S^+ - S^-)(\theta)\big]_{1\leq i,j\leq n}.
\end{equation}
This matrix is symmetric. Its eigendirections are called the \emph{splitting directions} at $\xi$ and the associated eigenvalues are the {\em splitting angles} relative to the coordinates $(\th,r)$.
\end{definition}

More about the variance of the splitting matrix and angles relative to the coordinates systems can be found in \cite{lochak2003}.


\subsection{Geometric upper bounds of the splitting of resonant tori}

In this part we briefly recall the main results of \cite{lochak2003} regarding the structure of the splitting matrix and upper bounds on the splitting angles attached to resonant tori in perturbations of action-angle Hamiltonian systems.

\paraga {\em The setting.} We consider analytic systems of the form 
$$
H(\th,r)=h(r)+\eps f(\th,r)
$$
defined for $r$ in a domain $D$ of $\R^n$ and $\th\in\T^n$, $n\geq 2$. We assume that $h$ and $f$ admit holomorphic continuations 
to  complex neighborhoods of $D$ and $\T^n\times D$ in $\C^{2n}$ (with the usual convention on periodic functions). We denote
by $\om=\nabla h \colon D\to\R^n$ the frequency map attached to $h$.

\paraga {\em Normal forms.} 
Let $n=d+m$ with $1\leq d\leq n-1$. We split the variables $x\in\R^n$ or $\T^n$ into two parts: $x=(\ha x,\ov x)$ with $\ha x\in\R^d$ and $\ov x\in\R^m$.
We fix  a frequency vector of the form $(\ov\om,0)\in\R^n$,
where $\ha\om\in\R^d$ is $\tau$-diophantine, that is, satisfies:
\beq
\abs{\ha\om\cdot k}\geq \frac{\ga}{\abs{k^{\tau-1}}}, \quad \forall k\in\Z^d\setm\{0\},
\eeq
for some $\ga>0$ and $\tau\geq d$. Assume moreover that $0\in D$ and $\om(0)=(\ha\om,0)$.
%
The central result in the geometric approach of \cite{lochak2003} is the following normal form lemma, directly deduced 
from~\cite{poschel1993}. 

\vskip2mm
\noindent{\bf Lemma.} {\em Fix $C>0$. Then,  there are positive constants $a,b$ such that,  for $\eps>0$ small enough, 
there is a symplectic  embedding $\cC_\eps$ defined over a fixed complex neighborhood $\jV$ of $\T^n\times B(0,C\eps)$,  such that for 
$(\ph,I)\in\jV$, 
\beq
H\circ \cC_\eps(I,\ph)=h(I)+\eps Z_\eps(I,\ov\ph)+R_\eps(I,\ph)
\eeq
where $\norm{Z_\eps}_\jV\leq a$  and $\norm{R_\eps}_\jV\leq \exp(-b (1/\eps)^{1/2\tau_1})$ (where $\norm{\ }_\jV$ stands for the $C^0$ norm over the complex neighborhood $\jV$).} \vskip2mm

\paraga {\em Geometric assumptions on the hyperbolic tori.} Assume the existence of a family
$(T_\eps)_{\eps>0}$ of  invariant $d$-dimensional hyperbolic tori contained in the previous domain $\T^n\times B(0,C\eps)$. Assume moreover that some connected components of their stable and unstable manifolds containing $T_\eps$ are 
both contained in $B(0,C\eps)$ and admit simultaneous
graph-parametrizations over an open domain~$O$ in~$\T^n$.

\paraga {\em Geometric upper bounds on the splitting directions and angles.}
Assume that $h$ is strictly convex. Under natural assumptions on the Taylor development of $Z$ (see \cite{lochak2003}), it turns out that the splitting matrix  for the truncated system 
$$
h(I)+\eps Z_\eps(I,\ov\ph)
$$
at a given point $\xi$ satisfying \eqref{eq:hompoint} takes the form
$$
S_\eps(\xi)=
\left(
\begin{array}{lll}
O_{(d,d)}&O_{(m,d)}\\
O_{(d,m)}&M(\eps)
\end{array}
\right),
$$
where the $O$ stand for the null matrices of suitable dimensions and $M(\eps)$ is a symmetric square matrix of dimension $m$, which admits 
a limit $M$ when $\eps\to0$. The matrix $M$ admits $m-1$ positive eigenvalues and one zero eigenvalue (due to the fact that the system is continuous). 
Consequently, $S_\eps(\xi)$ admits 
$d+1$ zero eigenvalues and $m-1$ positive eigenvalues.

\vskip2mm

The splitting matrix for the complete system $H\circ \cC_\eps$ is an $O\big(\exp(-b (1/\eps)^{1/2\tau})\big)$ perturbation of the matrix $S_\eps(\xi)$, which yields in this setting the following form:
$$
\mathfrak{S_\eps}(\xi)=\sqrt\eps(1+O(\eps))\big(S_\eps(\xi)+O(e^{-b\eps^{-\frac{1}{2\tau}}})\big)(1+O(\eps)).
$$
Flinally, thanks to the symmetry of the matrix, the eigendirections and the eigenvalues of $\mathfrak{S_\eps}(\xi)$ are  
$
O(\exp(-b (1/\eps)^{1/2\tau_1}))
$
perturbations of those of the matrix ${S_\eps}(\xi)$. In particular, it admits one zero eigenvalue (again due to the fact that the system is continuous), $m-1$ eigenvalues of order $\sqrt\eps$ and $d$ eigenvalues of order
\beq
O(\exp(-b (1/\eps)^{1/2\tau})).
\eeq
These are precisely the eigenvalues we are interested in in this paper.

\vskip2mm

{\em We will actually construct a perturbation of a quasi-convex unperturbed system. This does not change the previous analysis and can be verified by
taking appropriate Poincaré sections whose description is implicitly given in \cite{lochak2003}.}


\subsection{The main results: explicit lower bounds for the splitting}

Let $d$ be the supremum distance on $\mathbb{C}^n$ and let $D$ be a domain in $\R^n$. For $\rho >0$, we set 
$$
V_\rho = \{z \in \mathbb{C}^n/\mathbb{Z}^n, d(z, \Tore^n) \leq \rho \},\qquad 
W_\rho(D) = \{ z \in \mathbb{C}^n, d(z, D) \leq \rho \}
$$ 
and $U_\rho(D) = V_\rho \times W_\rho(D).$
We denote by $(p_j)_{j \geq 0}$  the ordered sequence prime numbers and for any $j \geq n-3$, we set
 $$
 \ha{r}^j = \Big(\frac{1}{p_{j-(n-3)}}, \ldots, \frac{1}{p_j}\Big) \in \mathbb{R}^{n-2}.
 $$
We now state our main two theorems.

\begin{theorem}[Lower bounds for the splitting, discrete case]\label{thm:discrete}

Let $n \geq 3$ and set 
\beq\label{eq:ham1}
h(r) = \frac{1}{2}\sum\limits_{i=1}^n r_i^2.
\eeq
Then, there exist $\rho > 0$ and  a family of analytic diffeomorphisms $(\Psi_j)_{j \geq 0}$ of $\A^n$ whose extension to $U_\rho(\mathbb{R}^n)$ exist and satisfy
\begin{equation}
    \epsilon_j := \| \Psi_j - \phi^h \|_{\funCr{0}(U_\rho)} \underset{j \to \infty}{\to} 0
\end{equation}
such that, for any $r_1^0 \in \mathbb{R}$, the $(n-1)$-torus
\begin{equation}
    \Tore_{(r_1^0,\ha{r}^j)} = \big\{(\theta,r) \in \Tore^n \times \mathbb{R}^n\mid \theta_2 = 0,\ r_1 = r_1^0,\ r_2 = 0,\ \ha{r} = \ha{r}^j \big\}
\end{equation}
(where $\ha r=(r_3,\ldots,r_n)$) is invariant and hyperbolic for $\Psi_j$. Moreover, there is a $\ka>0$ such that for any integer $j$ large enough, 
$ \Tore_{r_1^0, \ha{r}^j}$ admits two homoclinic points whose first two splitting angles satisfy
\begin{equation}\label{eq:lower_bounds_discrete}
    \alpha_1^j \geq \exp\Big(-\kappa \big(\frac{1}{\epsilon_j}\big)^{\frac{1}{2(n-2)}}\Big) 
 \quad   \text{ and }  \quad
    \alpha_2^j \geq \exp\Big( - \kappa \big)(\frac{1}{\epsilon_j}\big))^{\frac{1}{2(n-2)}}\Big),
\end{equation}
and for which the splitting directions converge to the axes 
$\theta_1$ and $\theta_2$ when $j\to\infty$.
\end{theorem}

\vskip2mm

For any $R >0$, let us set $B_R = \{x \in \mathbb{R}^n, \| x \| \leq R \}$.

\begin{theorem}[Lower bounds for the splitting, continuous case]\label{thm:cont}

Let $n \geq 4$ and set 
\beq\label{eq:ham2}
h(r) = \sum\limits_{i=1}^{n-1} r_i^2 + r_n.
\eeq
Fix $R >1$. Then, there exist $\rho >0$ and a sequence of analytic Hamiltonians $(H_j)_{j \geq 0}$  on $U_\rho(B_R)$ such that, for any $e \in \mathbb{R},$ there exists a continuous family $(\Tore_{j , r_1})_{r_1 \in [-R, R]}$ of $(n-1)$-dimensional hyperbolic invariant tori for $H_j$, contained in $H_j^{-1}(\{e\}).$
Moreover, there is a  $\kappa >0$ such that for any $j \in \mathbb{N},$ large enough, for any $r_1 \in [-R, R],$ $(\Tore_{j , r_1})$ admits 2 homoclinic points contained in the section $\{ \theta_n = 0 \} \cap H_j^{-1}(\{e\})$, whose first two splitting
angles satisfy
\begin{equation}\label{eq:lower_bounds_continuous}
    \alpha_1^j \geq \exp\Big(-\kappa \big(\frac{1}{\epsilon_j}\big)^{\frac{1}{2(n-3)}}\Big) 
    \quad \text{ and }  
    \quad   \alpha_2^j \geq \exp\Big(-\kappa \big(\frac{1}{\epsilon_j}\big)^{\frac{1}{2(n-3)}}\Big).
\end{equation}
and  for which the splitting directions converge to the $\theta_1$ and $\theta_2$ axes as $j \to \infty$.  
\end{theorem}

Theorem \ref{thm:cont} is deduced from Theorem \ref{thm:discrete} by an analytic suspension process, which explains the
form of the unperturbed Hamiltonian \eqref{eq:ham2}, together with the shift of 1 in $n$. The study of \cite{lochak2003} being 
dedicated to the continuous case, the comparison between the bounds on the splitting is based on Theorem~\ref{thm:cont}
only\footnote{even though similar results could be obtained in the discrete case, following the same lines but at the cost of a much more lengthy study}. 
We want to emphasize the fact that we are concerned here only with {\em uniform}  bounds 
of the splitting attached to a {\em continuous} family of  hyperbolic tori, while the results of \cite{lochak2003} 
give estimates of the splitting for a {\em single} hyperbolic torus located near a point with frequency vector 
$(\ha\om,0)$, where $\ha\om$ admits the Diophantine exponent $\tau\geq n-2$ in our example.  
One is therefore led to compare our uniform splitting exponent $\frac{1}{2(n-3)}$ in Theorem \ref{thm:cont} to 
that obtained in the case where $\tau$ is {\em minimal} amongst the Diophantine exponents encountered 
in the continuous family. This gives in this case the 
splitting exponent $\frac{1}{2(n-1)}$ (since the minimal value for $\tau_1$ is $d=n-1$). Our uniform exponent is therefore only
almost optimal\footnote{and gets closer to optimality when the dimension $n$ grows}. This is essentially due to the suspension
we have to perform to get the continuous case, and to our starting diffeomorphism $\Fmu$ which lives on $\A^2$.


\section{Two toy models for splitting angles in the smooth category}\label{sec:compact_support}

In this section, we construct two toy models exhibiting splitting angles in the smooth category, on $\A$ and $\A^2$ respectively. Section \ref{sec:splitting_on_A} gives an elementary construction of a splitting angle on $\A$ using the separatrix of the simple pendulum. Then, we introduce a  symplectic diffeomorphism $\Psi \colon \A^2 \to \A^2$ admitting a hyperbolic annulus of dimension $2$, denoted by $\mathcal{A}$. In Section \ref{sec:angle_on_A2}, we exhibit a transverse intersection of the $3$-dimensional stable and unstable invariant manifolds $W^{\pm}(\mathcal{A}, \Psi)$.  The annulus $\mathcal{A}$ is foliated by invariant circles. Section \ref{sec:splitting_on_A2} uses coisotropic geometry to pass from the coisotropic submanifolds $W^{\pm}(\mathcal{A}, \Psi)$ to the Lagrangian submanifolds $W^{\pm}(C_{r_1}, \Psi)$. For any $r_1 \in \R$, $W^{+}(C_{r_1}, \Psi)$ and $W^{-}(C_{r_1}, \Psi)$ intersect each other transversely and this provides a family of splitting angles in $\A^2$. All these constructions make use of compactly supported smooth functions. Note finally that
our diffeomorphisms in this sections are {\em not} perturbations of integrable ones, for the sake of simplicity.


\subsection{A splitting angle for a smooth modification of the pendulum on $\A$}\label{sec:splitting_on_A}

Let us denote by 
\beq\label{eq:pendulum}
P(\vartheta, \mathfrak{r})=\demi \mathfrak{r}^2+\cos(2\pi \vartheta)-1
\eeq
 the Hamiltonian of the simple pendulum on $\A$. The time-$1$ flow
of $P$ has a hyperbolic fixed point at $O=(0,0)$ and we will denote by $W^\pm(O)$ the {\em upper part} of its separatrix.

\begin{equation}\label{eq:sep}
W^\pm(O)=\{(\vartheta,\mathfrak{r}) \in \A\mid  \mathfrak{r} = 2 \sin{\pi \vartheta}\}.
\end{equation}

\vskip-3mm
\begin{figure}[h]
\centering
\includegraphics[width=0.3\textwidth]{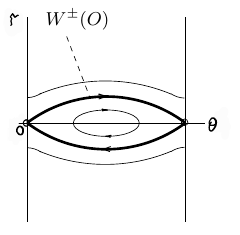}
\vskip-3mm
\caption{Phase plane of the simple pendulum}
\end{figure}

\begin{figure}
    \centering

    \begin{subfigure}{0.4\textwidth}
        \centering
        \includegraphics[width=0.6\linewidth]{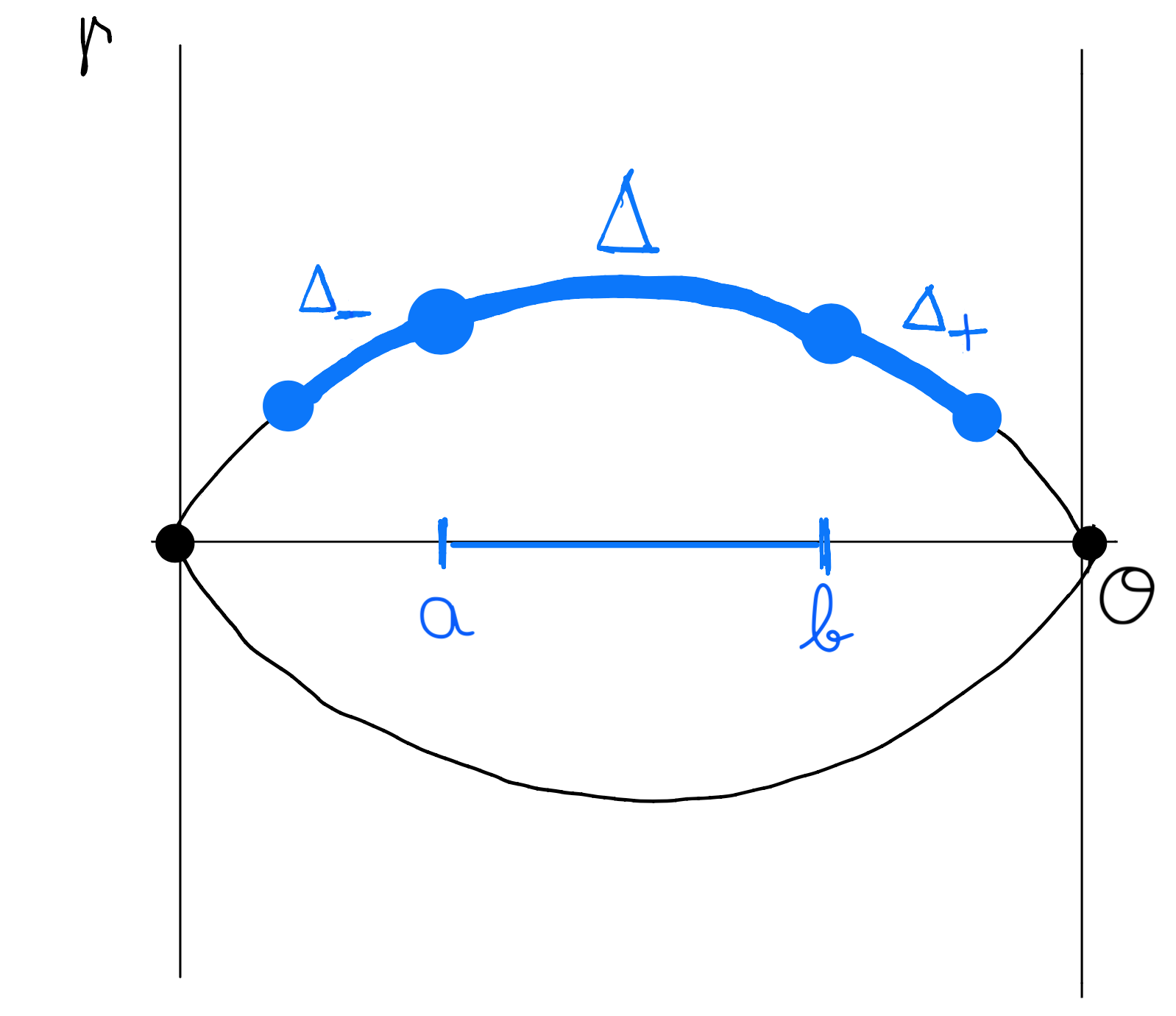}
        \caption{The arcs $\Delta_-$, $\Delta$, $\Delta_+$}
        \label{fig:delta}
    \end{subfigure}
    \hfill
    \begin{subfigure}{0.4\textwidth}
        \centering
        \includegraphics[width=0.6\linewidth]{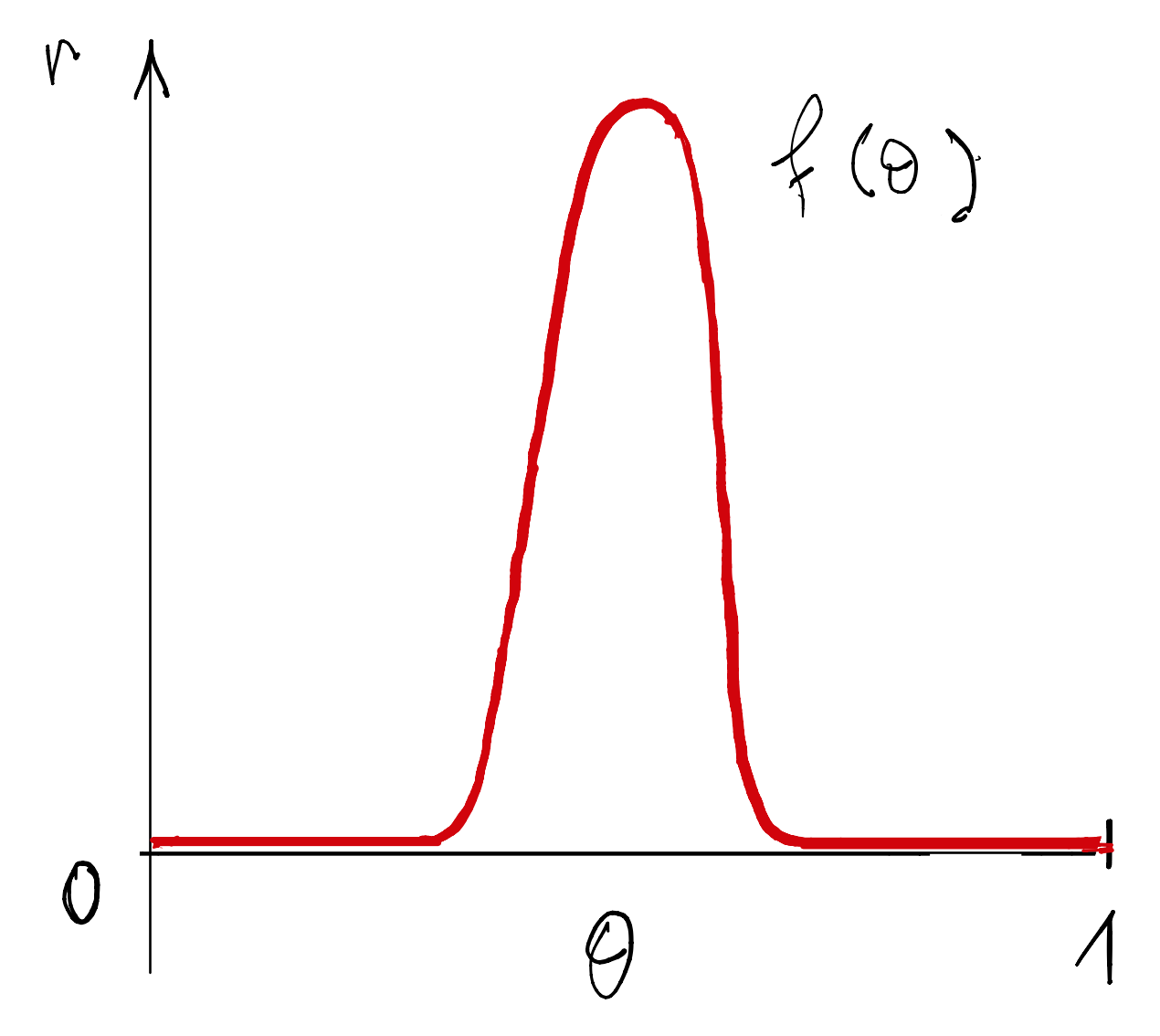}
        \caption{Graph of the bump function $f$}
        \label{fig:f2}
    \end{subfigure}

    \vspace{0.5cm} 

    \begin{subfigure}{0.4\textwidth}
        \centering
        \includegraphics[width=0.6\linewidth]{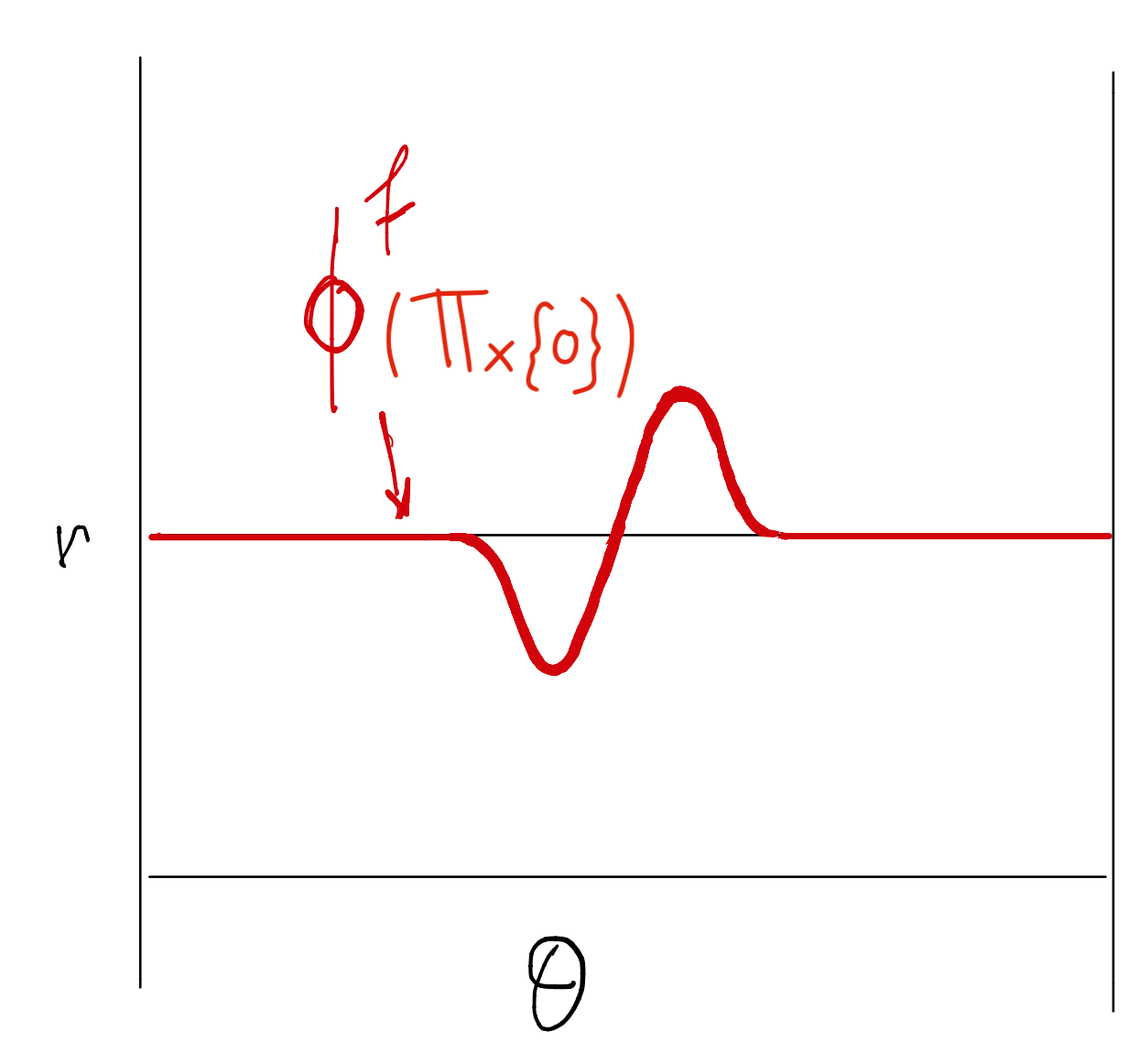}
        \caption{The image $\Phi^{f}(\T \times \{ 0 \})$}
        \label{fig:phi_f2}
    \end{subfigure}
    \hfill
    \begin{subfigure}{0.4\textwidth}
        \centering
        \includegraphics[width=0.6\linewidth]{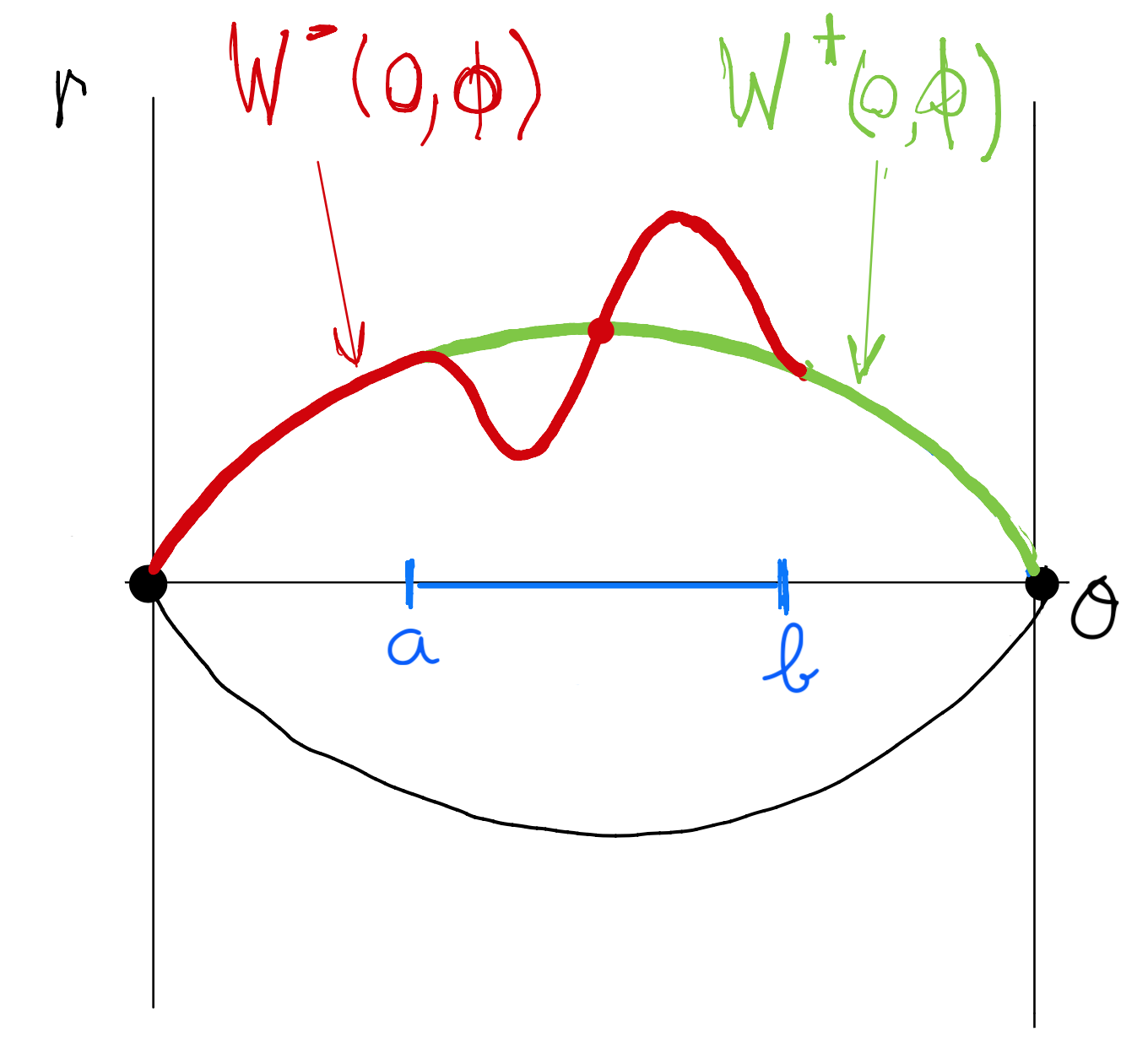}
        \caption{Transverse intersection of $W^{-}(O, \phi)$ with $W^{+}(O, \phi)$}
        \label{fig:splitting_pendulum}
    \end{subfigure}
    \caption{Splitting angle of $\phi$}
    \label{fig:all}
\end{figure}

Let $\Delta \subset W^\pm(O)$ be a fundamental domain of the simple pendulum, that is, an arc 
$$
\Delta = \{ (\vartheta, \mathfrak{r}) \in W^\pm(O), a \leq \vartheta \leq b\}
$$ 
centered at  $(\frac{1}{2}, 2)$ and such that 
$\Phi^P(a, 2 \sin(\pi a)) = (b, 2 \sin(\pi b))$, see Figure \ref{fig:delta}. Let $\alpha >0$ and $f \colon \T \to \R$ be a smooth function such that:
\begin{equation}\label{eq:f}
\left\{
\begin{aligned}
  & \operatorname{Supp}(f) = [a,b], \\
  & f\!\left(\tfrac{1}{2}\right) = 1, \\
  & \forall\, \vartheta \in [a,b], \quad f'(\vartheta) = 0 \;\Longrightarrow\; \vartheta = \tfrac{1}{2}, \\
  & f''\!\left(\tfrac{1}{2}\right) = -\alpha.
\end{aligned}
\right.
\end{equation}
The time-$1$ flow $\Phi^f \colon \A \to \A$ reads
\begin{equation}\label{eq:phif}
(\vartheta, \mathfrak{r}) \mapsto (\vartheta, \mathfrak{r} - f^{'}(\vartheta)).
\end{equation}
Our perturbation will be the diffeomorphism 
$$
\phi = \Phi^f \circ \Phi^P
$$
Note that $O = (0,0)$ remains a fixed point for $\phi$. 
We now prove that the invariant manifolds $W^{\pm}(O, \phi)$ admit a splitting angle.  
We introduce $\Delta_{-} = \Phi^{-P}(\Delta)$ and $\Delta_{+} =  (\Phi^P)(\Delta)$ as in Figure~\ref{fig:delta}. Since $\Phi^f$ coincides with $\Id$ on $\{ (\vartheta, \mathfrak{r}) \in \A, \vartheta \notin [a, b] \}$, $\Delta_{\pm} \subset W^{\pm}(O, \phi)$. The action of $\phi^{-1}$ on $\Delta_+$ is the same as that of $\Phi^{-P}$:
\begin{equation}\label{eq:delta+}
\phi^{-1}(\Delta_{+})= \Phi^{-P} \circ \Phi^{-f}(\Delta_+) = \Phi^{-P}(\Delta_{+})= \Delta,
\end{equation}
and therefore $\Delta \subset W^+(O, \phi)$. But the action of $\phi$ on $\Delta_-$ no longer coincides with that of 
$\Phi^{P}$:
\begin{equation}\label{eq:delta-}
\phi(\Delta_-) = \Phi^f \circ \Phi^P(\Delta_-) = \Phi^f(\Delta)
\end{equation}
and therefore $\Phi^f(\Delta) \subset W^{-}(O, \phi)$. Since $f^{'}$ vanishes at $\vartheta = \demi$, it follows from Equation \eqref{eq:phif} that $W^{+}(O, \phi)$ and $W^{-}(O, \phi)$ intersect at $(\demi, 2)$.  Now, by \eqref{eq:phif}, $\Phi^f(\Delta)$ admits a slope $\alpha$ at $\vartheta = \demi$, as illustrated Fig. \ref{fig:phi_f2}. In other words, the root of $f^{'}$ creates a homoclinic intersection and the non-vanishing of $f^{''}$ at this root makes it transverse. The point of $(\vartheta, \mathfrak{r})$ coordinates $(\demi, 2)$ is therefore a transverse homoclinic point of splitting angle $\alpha$ for $\phi$, as illustrated by 
Fig.~\ref{fig:splitting_pendulum}.

\subsection{Coupling the pendulum with an oscillator on $\A^2$}\label{sec:angle_on_A2}

We now couple the Hamiltonian of a rotator with $P$, that is:
\begin{equation}\label{eq:P}
\cP(\th,r)=\demi r_1^2 + P(\th_2,r_2)=\demi (r_1^2+ r_2^2)+\cos(2\pi\th_2)-1, \hspace{1 cm} (\th,r) \in \A^2,
\end{equation}
and we set $\Fzero=\Phi^{\cP}$. Consequently, $\Fzero$ admits a normally hyperbolic invariant submanifold\footnote{the lack of compactness in this simple context causes no trouble} 
 $\mathcal{A} =  \mathbb{A} \times \{O\}$ diffeomorphic to the annulus $\T\times\R$. Its stable and unstable manifolds are $3$-dimensional and coincide:
\begin{equation}
    W^{\pm}(\mathcal{A}, \Fzero)  = \mathbb{A}  \times W^{\pm}(O, \Phi^P).
\end{equation}
With the natural identification of $\cA$ with $\A$, the restriction of $\Fzero$ to $\mathcal{A}$ is the classical integrable twist map
\begin{equation}
\Fzero  ( \theta_1,r_1)=(\theta_1 + r_1, r_1), \hspace{1 cm} (\th_1,r_1) \in \A,
\end{equation}
so that $\A$ is foliated by the invariant circles $C_{r_1}=\T \times \{r_1\}$, $r_1 \in \R$. 
Again, the invariant manifolds of these circles coincide and we consider their upper part:
\begin{equation}
W^\pm(C_{r_1}, \Fzero) = C_{r_1}\times W^\pm(O, \Phi^P).
\end{equation}

\begin{figure}[H]
    \centering
    \begin{subfigure}{0.65\textwidth}
        \centering
        \includegraphics[width=0.9\linewidth]{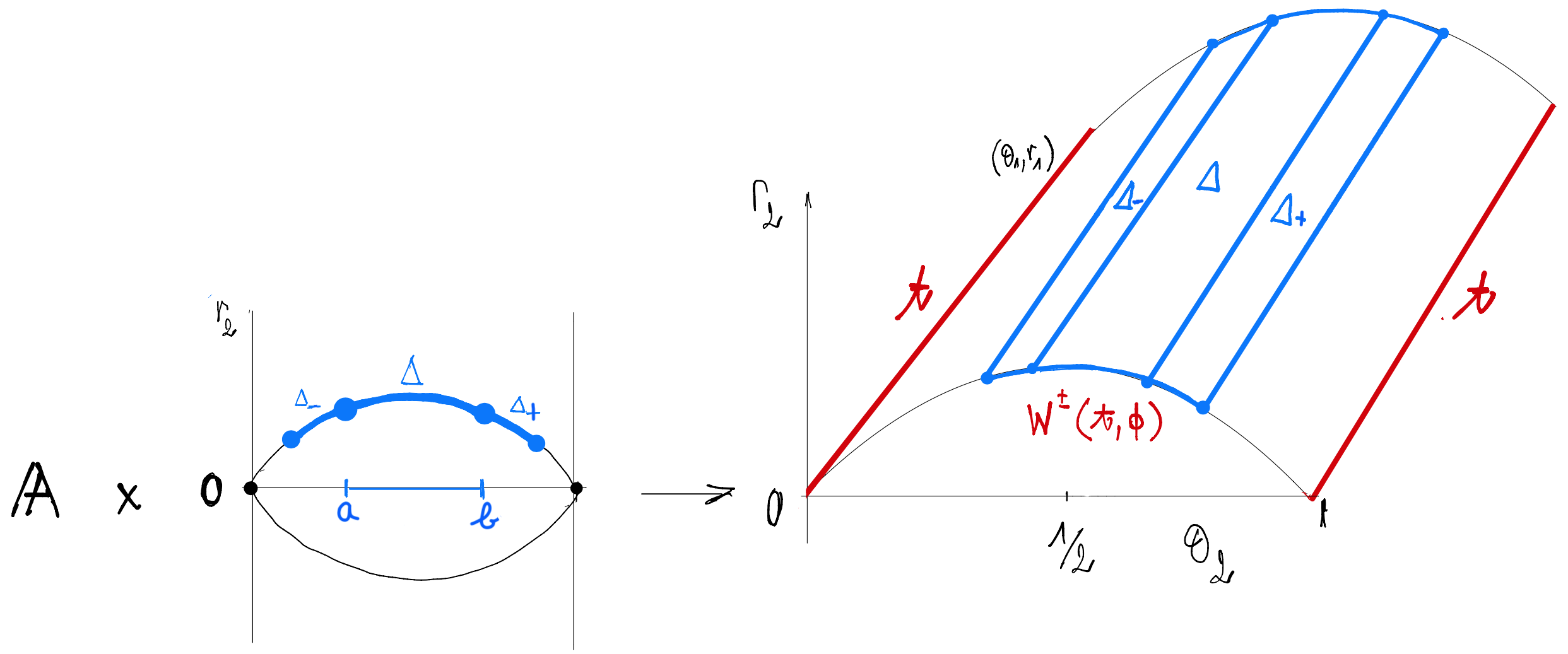}
        \caption{The $3$ subsets $\Delta_-$, $\Delta$, $\Delta_+$ of $W^{\pm}(\mathcal{A}, \Phi^{\mathcal{P}})$}
        \label{fig:2d_delta}
    \end{subfigure}
    \vskip2mm
    \begin{subfigure}{0.65\textwidth}
        \centering
        \includegraphics[width=0.9\linewidth]{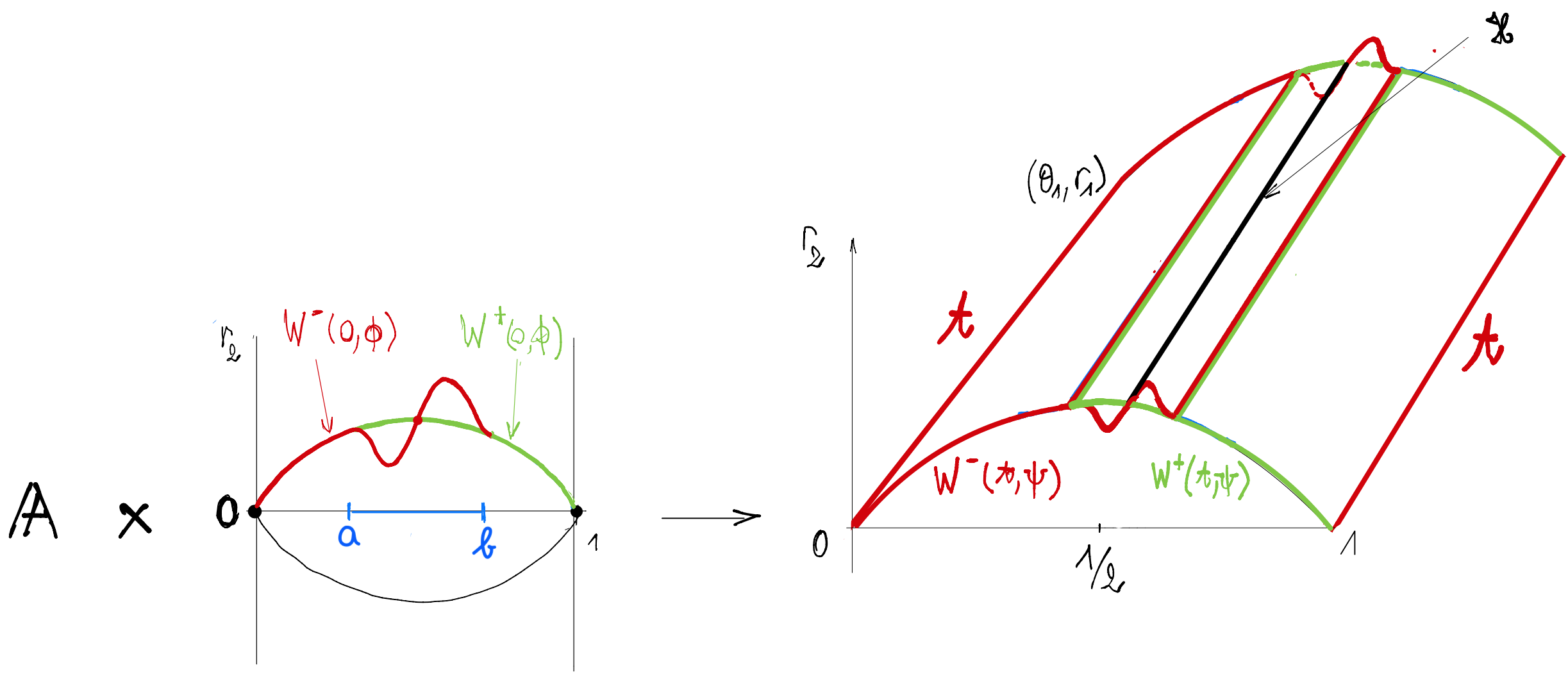}
        \caption{A family of angles at the intersection $W^+(\mathcal{A}, \Psi) \cap W^-(\mathcal{A}, \Psi)$}
        \label{fig:angle_coisotropic}
    \end{subfigure}
    \caption{Construction of a transverse intersection of coisotropic submanifolds of $\A^2$}
\end{figure}

Let us now introduce our  second toy model, which is the composition
\beq
\Psi = \Phi^{f_1 \otimes f_2} \circ \Phi^{\mathcal P},
\eeq
with $f_1$, $f_2 \in \mathcal{C}^{\infty}(\T)$ to be specified and $f_1\otimes f_2(\th_1,\th_2)=f_1(\th_1)f_2(\th_2)$.
As in \eqref{eq:phif}, the time-$1$ flow $\Phi^{f_1 \otimes f_2} \colon \A^2 \to \A^2$ is easily seen to read
$$
(\theta, r) \mapsto \big(\theta_1, \theta_2, r_1 - f_1^{'}(\theta_1) f_2(\theta_2), r_2 - f_1(\theta_1) f_2^{'}(\theta_2)\big).
$$
We pick out a bump function $f_2 \in \mathcal{C}^{\infty}(\T)$  as in \eqref{eq:f} and set $B = \{\th_2\notin [a,b]\}\subset \A^2$. As above, $\Phi^{f_1\otimes f_2}=\Id$ on $B$, so that $\mathcal{A}$ is normally hyperbolic for $\Psi$ since it is contained in the interior of~$B$. Furthermore,
$$
W^{\pm}(\mathcal{A}, \Psi) \cap B = W^\pm(\mathcal{A}, \Phi^{\mathcal{P}}) \cap B.
$$
We now mimick the construction of Section \ref{sec:splitting_on_A}, only replacing the fixed point $\{O\}$ by the invariant annulus $\mathcal{A}$ as in Fig. \ref{fig:2d_delta}. As for $f_1$, we choose
\begin{equation}\label{eq:def_f1}
f_1 \colon \theta_1 \mapsto \frac{\sin(2 \pi \theta_1) + 2}{2 \pi},
\end{equation}
so that $f_1$ does not vanish. The two hypersurfaces $W^+(\mathcal{A}, \Psi)$ and $W^-(\mathcal{A}, \Psi)$ intersect each other over each point where $f_2^{'}$ vanishes. In particular, they intersect transversely along the annulus 
$$
\mathcal{H} = \{ \theta_1 \in \T, \theta_2 = 1/2, r_1 \in \R, r_2 = 2 \}.
$$ 
At any $(\theta_1, 1/2, r_1, 2) \in \A^2$, the intersection angle of both manifolds $W^\pm(\cA,\Fmu)$ along the $\theta_2$ direction and in the $r_2$ component reads 
$$
- f_1(\theta_1) f_2^{''}(\demi) =\frac{\sin(2 \pi \theta_1) + 2}{2 \pi}\, \alpha,
$$ 
with $\al=f_2''(1/2)$. The mechanism of this transverse intersection is illustrated Fig. \ref{fig:angle_coisotropic}.

\subsection{The splitting angles of the hyperbolic circles for $\Psi$}\label{sec:splitting_on_A2}

For any $x \in \mathcal{A}$, we define the stable and unstable invariant manifolds of $x$:
\[
W^\pm( x , \Psi) = \left\{y \in \A^2, d\left( \Psi^{\pm n}(x), \Psi^{\pm n}(y)\right) \underset{n \to \infty}{\rightarrow} 0 \right\}.
\]
which yield a foliation of $W^\pm(\cA,\Psi)$. The remarkable fact is that this foliation coincide with the characteristic foliation
of the coisotropic manifolds $W^\pm(\cA,\Psi)$, which enables one to easily get estimates on the leaves (see Appendix \ref{sec:appB}). Moreover, these foliations are $\Psi$-equivariant
 $$
 \Psi(W^+( x , \Psi)) = W^+( \Psi(x) , \Psi)\quad \text{and}\quad \Psi^{-1}(W^-( x , \Psi)) = W^-( \Psi^{-1}(x) , \Psi).
 $$
 (see \cite[Thm. 6.4.9]{katok1995}).
 
\vskip2mm

The characteristic foliations yield natural maps $\pi_\pm \colon \mathcal{A} \to \mathcal{H}$, obtained as section maps of 
the flow generated ant  Hamiltonian which admits $W^\pm(\A,\Psi)$ as level sets. The maps $\pi_\pm$ are therefore exact
for the induced symplectic structures of $\cA$ and $\cH$.

\vskip2mm

For any $r_1 \in \R$, the manifolds $W^\pm(C_{r_1}, \Psi)$ are Lagrangian. We will get two homoclinic points for $C_{r_1}$
by proving that $\pi_{\pm}(C_{r_1})$ admit two intersection points, for which it will be easy to determine the splitting angles.

\vskip2mm

\begin{figure}[H]
    \centering
    \hfill
    \begin{subfigure}{0.45\textwidth}
        \centering
        \includegraphics[width=0.9\linewidth]{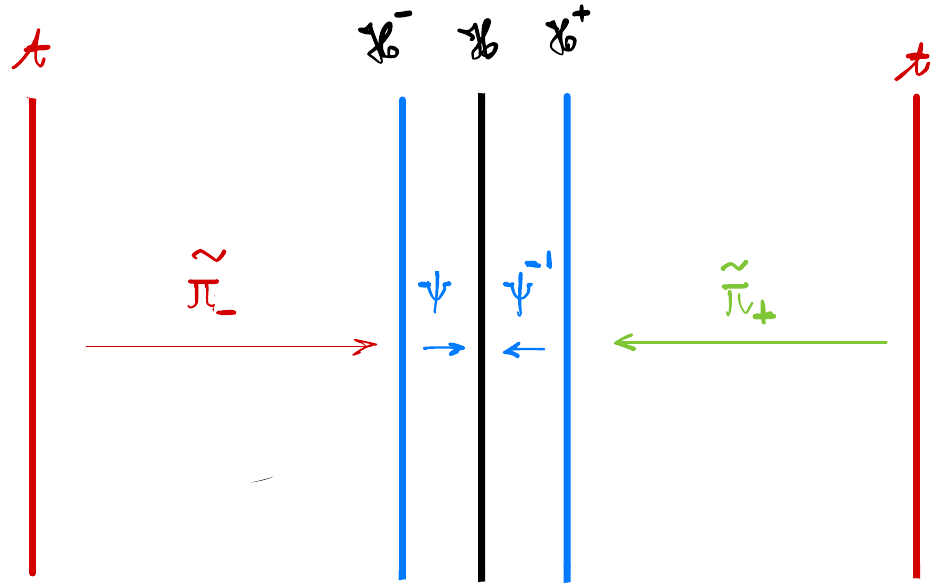}
        \caption{The $2$ maps $\tilde{\pi}_{\pm} \colon \A \to \mathcal{H}_{\pm}$}
        \label{fig:pi_tilde}
    \end{subfigure}
    \hskip1cm
    \begin{subfigure}{0.45\textwidth}
        \centering
        \includegraphics[width=0.9\linewidth]{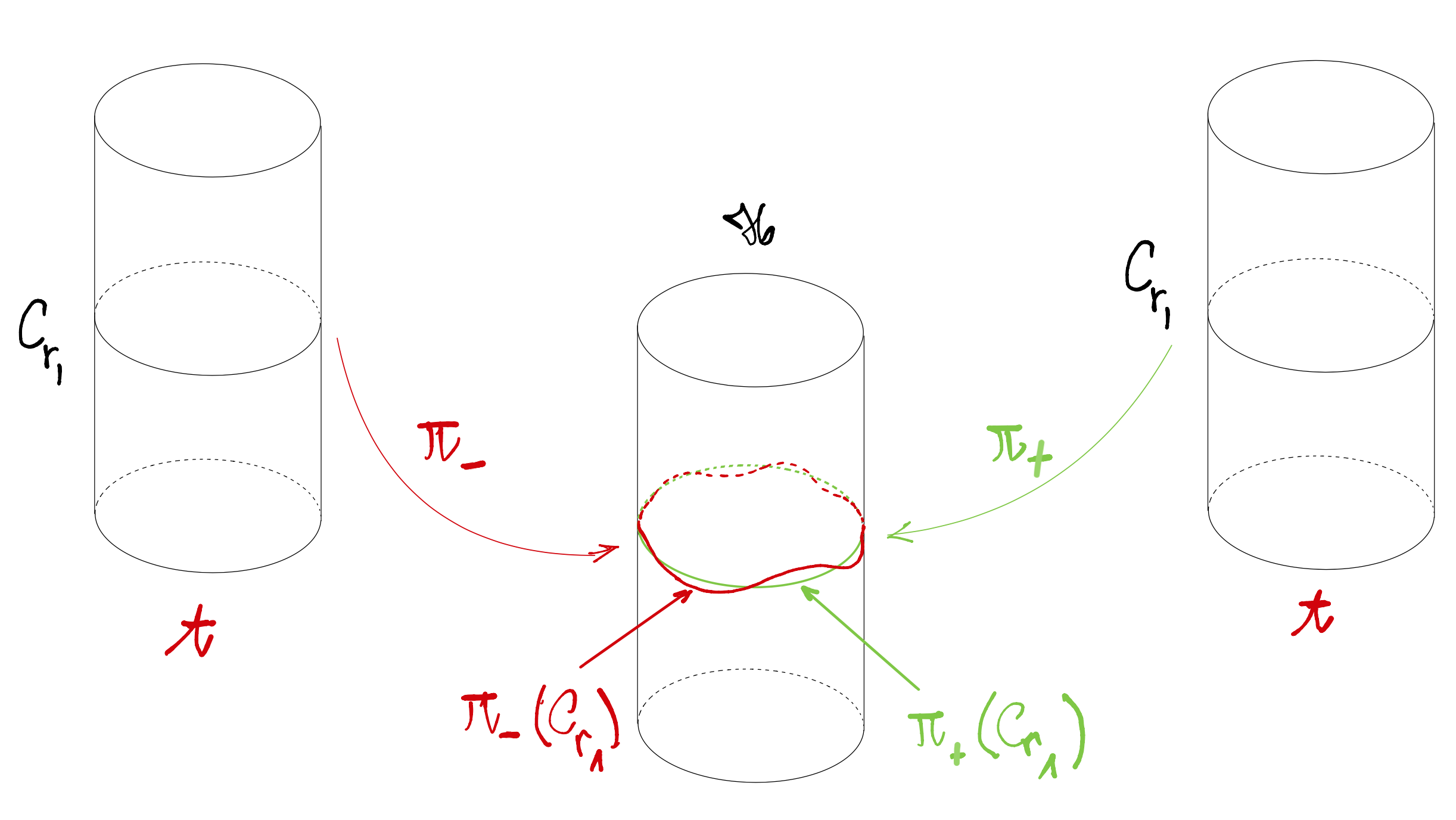}
        \caption{Transverse homoclinic intersections in the annulus $\mathcal{H}$}
        \label{fig:splitting}
    \end{subfigure}
    \caption{The geometric construction}
\end{figure}

As in Section \ref{sec:splitting_on_A}, we introduce $\mathcal{H}_{-} = \Psi^{-1}(\mathcal{H})$ and $\mathcal{H}_{+} = \Psi(\mathcal{H})$. As above, the characteristic foliations induce natural maps 
$\tilde \pi_\pm \colon \mathcal{A} \to \mathcal{H}_{\pm}$ (see Fig. \ref{fig:pi_tilde}). Now, since $\Phi^f$ coincides with $\Id$ on $B$, the characteristic foliations of $W^\pm(\cA,\Psi)$   coincide with those of $\Phi^{\mathcal P}$ on $B$:
\begin{equation}\label{eq:inv_B}
\forall x \in \mathcal{A}, \quad  B \cap W^{\pm}(x, \Psi) =  B \cap W^{\pm}(x, \Phi^{\mathcal{P}}).
\end{equation}
Fix $r_1$ and set $C_\pm = \tilde{\pi}_\pm(C_{r_1}) \subset \mathcal{H}_{\pm}$. By Equation \eqref{eq:inv_B}, the circles $C_\pm$ are obtained by transporting the circle $C_{r_1}$ along the separatrices $W^{\pm}(O)$ of Equation \eqref{eq:sep} until they reach $\mathcal{H}_{\pm}$. 

\vskip2mm

Let us identify $C_{r_1}$ with $C_\pm$ by holonomy transport. By equivariance of the dynamic foliations, one iteration of $\Psi$ (resp. $\Psi^{-1})$ from the annulus $\mathcal{H}_{-}$ (resp. $\mathcal{H}_{+}$) is enough to reach $\mathcal{H}$:
$$\Psi^{-1}(C_+) = \pi_{+}(C_{r_1}),\qquad \Psi(C_{-}) = \pi_{-}(C_{r_1}).$$
By the same token as for the simple pendulum (\eqref{eq:delta+},\eqref{eq:delta-}),
\begin{equation*}
\begin{array}{lllll}
\Psi^{-1}(C_+) &=& \Phi^{- \mathcal{P}} \circ \Phi^{- f_1 \otimes f_2}(C_+) &=& C_{r_1} \\
\Psi(C_-) &=& \Phi^{f_1 \otimes f_2} \circ \Phi^{\mathcal{P}}(C_-) &=& \Phi^{f_1 \otimes f_2}(C_{r_1})
\end{array}.
\end{equation*}

\vskip2mm

The restriction of $\Phi^{f_1 \otimes f_2}$  to $\{\theta_2 = \demi, r_2 = 2 \}$ reads $(\theta_1, r_1) \mapsto (\theta_1, r_1 - f_1^{'}(\theta_1)f_2(\demi))$. Transverse homoclinic points therefore occur at the roots of $f_1^{'} \colon \T \to \R$. For any $r_1 \in \R$,  we obtain $2$ transverse homoclinic points $(\frac{1}{4}, \demi, r_1, 2)$ and $(\frac{3}{4}, \demi, r_1, 2)$, and they admit splitting angles in the $\theta_1$ direction of value $ f_1^{''}(\frac{1}{4})f_2(\demi) = - 2 \pi$ and $ f_1^{''}(\frac{3}{4}) f_2(\demi)= 2 \pi$ respectively.


\subsection{Passing to the analytic category}\label{sec:complement}

Sections 4-5-6 of this paper are dedicated to mimicking the previous construction in the analytic category. Since this will necessitate a number of technical details, we describe here our construction in an informal way. The main modification is that the compact supported function $f_2$ has to be replaced by an analytic (even entire) one, which we choose to have a large enough contact to $0$ at the origin (and which will eventually depend on the perturbation parameter), while our analytic system will read
$$
\Fmu=\Phi^{\mu f_1\otimes f_2^{(\mu)}}\circ\Phi^\cP
$$ 
where $\mu\to0$. Hence the system is also well-defined on $\A_c^2$, where $\A^c=(\C/\Z)\times \C$. See Figure 5 in the next section for the graph of $f_2^\mu$.


This yields the following consequences.

\begin{enumerate}

\item Thanks to the high contact of $f_2$ with $0$ at the origin, the (complex) system $\Fmu$ admits a complex invariant annulus $\cA_c=\A_c\times\{0\}$ for $\mu\geq0$.

\item A Moser normalization around the fixed point of the (complex) pendulum yields a block of the form
$$
(\th_1,r_1)\in \A_c,\quad (u,s)\in D(0,\de)^2
$$
where $D(0,\de)$ stands for the complex disc of radius $\de$. The behavior of the system along the $u$-disc is expanding, while it is contracting along the $s$-disc.

\item The Chaperon method for proving the existence of invariant manifolds is specially well-adapted to our case and enables us to prove the existence of local stable and unstable manifolds attached to the annulus $\cA_c$ and contained in the box
$(u,s)\in D(0,\de)^2$. We also get estimates on the closeness of these manifolds $W^\pm(\cA_c,\jF_\mu)$ to the unperturbed ones $W^\pm(\cA_c,\jF_0)$.

\item We then restrict this result to the real space, which yields local stable and unstable manifolds for the real part $\cA$ of $\cA$. They turn out to be graph parametrized, and again we have estimates on their closeness to the unperturbed ones. 

\item It is then plain to show the existence of a fixed positive integer $m$ such that $(\Phi^P)^m(W^-_\mu)$ and 
$(\Phi^P)^{-m}(W^+_\mu)$ intersect along a homoclinic annulus contained in a strip centered on $\th_2=1/2$ and are graph parametrized.

\item We then get graph-parametrized invariant manifolds for $\cA$ and the perturbed system $\Fmu$ by replacing 
$(\Phi^P)^{\pm m}(W^{\mp}_\mu)$ by $\Fmu^\pm(W^{\mp}_\mu)$, using the smallness of $f_2^\mu$ in the complement of a small neighborhood of $1/2$. 
These are the stable and 
unstable manifolds of $\cA$ for $\Fmu$, they intersect along a homoclinic annulus close to the previous ones and are graph parametrized.

\item The end of the proof follows exactly same lines as for the compact-supported case. 

\end{enumerate}

\section{A family of near-integrable symplectomorphisms on $\A^2$}\label{sec:system}


In this section, we introduce a  family $\Fmu \colon \mathbb{A}^2 \to \mathbb{A}^2$, $\mu\geq0$, of perturbations of the
time-$1$ flow of the integrable system $\Fzero$ introduced in the previous section. The construction of $\Fmu$ involves two perturbative functions, 
whose roles are explained in detail. In particular, $\Fmu$ admits  a 2-dimensional invariant annulus (diffeomorphic to $\T\times\R$)
and foliated by invariant circles.
We conclude this section by 
statements on lower bounds for the splitting at these points.

\def\cP{{\mathcal P}}
\subsection{Definition and first properties of the family $\Fmu$}

We consider again the integrable system $\Fzero = \Phi^{\cP} \colon \A^2 \to \A^2$, with $\cP$ as in Equation \eqref{eq:P}. 
Here $\mu$ is the small parameter which will control the size of the perturbation, see \eqref{eq:sizerealpert} below.

\paraga{\em The perturbed family $\Fmu$, $\mu\geq 0$.} Let us now describe our perturbed system. We will first introduce two suitable functions $f_1$ and
$f_2^\mu$ (beware that here, $\mu$ is a superscript and not an exponent) on the annulus $\A$, which depend only on the angle variable. 

\vskip2mm

$\bu$ {\em The function $f_1$.} As in \eqref{eq:def_f1}, we set
\beq 
f_1 \colon \theta_1 \mapsto \frac{\sin(2 \pi \theta_1) + 2}{2 \pi}.
\eeq
Besides its analyticity, the only properties of $f_1$ we will use is that $f_1$ does not vanish (see the proof of Proposition~\ref{prop:hom_annulus}) and is not constant (see  \eqref{eq:hom_angles2}).

\vskip2mm

{\em We introduce a constant $\sig>0$, which we implicitly consider as an analytic width 
(and will be chosen below), and for any $\mu>0$, we set
\begin{equation}\label{eq:nu}
   \nu(\mu) =  \frac{| \log{\mu} |}{2 \pi \sigma}.
\end{equation}
The constant $\sig$ is somewhat artificial, since our statements are to be valid for $\mu$ small enough, so that changing $\sig$ only affects the maximal possible value for $\mu$ (which is not our concern here). So we abbreviate $\nu(\mu,\sig)$ in $\nu(\mu)$ or
just $\nu$ when the context is clear.}

\vskip2mm

$\bu$ {\em The function $f_2^\mu$.} 
We finally set
\begin{equation}
         f_2^\mu \colon \theta_2 \mapsto  \sin{(\pi \theta_2)}^{\nu(\mu)},
\end{equation}
which is designed to mimick a compact supported bump function: $f_2^\mu$ is exponentially small in the neighborhood of the origin, 
while it remains equal to 1 at $1/2$. 
\begin{figure}[h]
\centering
\includegraphics[width=0.3\textwidth]{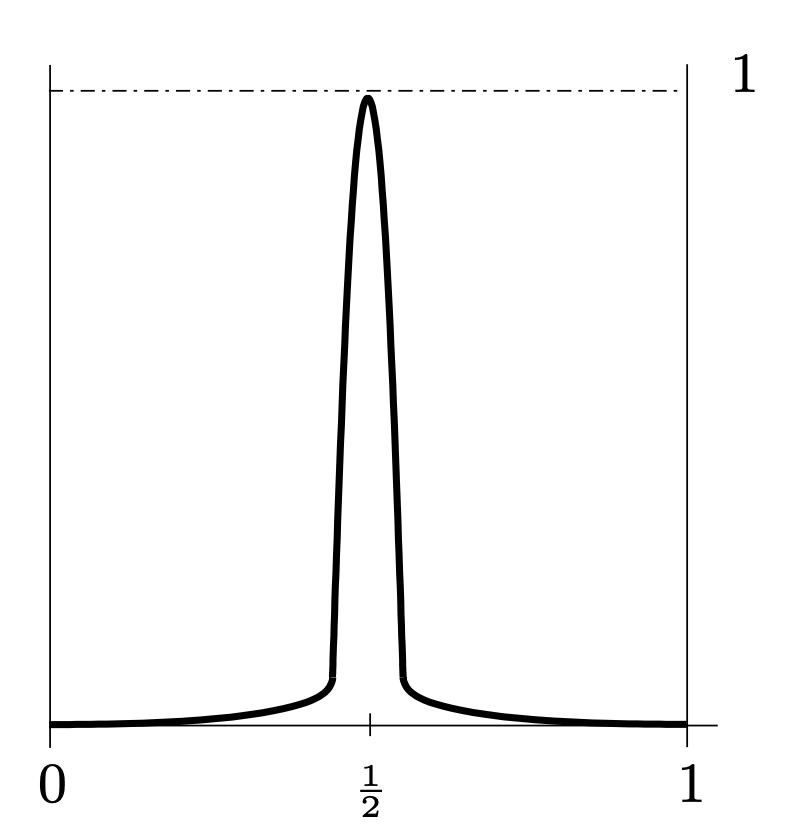}
\vskip-3mm
\caption{Graph of $f_2^\mu$}
\end{figure}

\noindent More precisely:
\begin{itemize}
\item In a fixed neighbohood of  $\theta_2 = 0,$ 
$\nu(\mu)$ is the largest number such that:
    \begin{equation}\label{eq:con_fmu}
        \exists C > 0, \; |f_2^{\mu}(\theta_2)| \leq C (\theta_2)^{\nu(\mu)}.
    \end{equation}
    \item At $\theta_2 = \frac{1}{2},$ $f_2^\mu(\frac{1}{2}) = 1$ and the following convergence holds uniformly around $\theta_2 = \frac{1}{2}$: 
\begin{equation}
        \sup \Big\{ | f_2^\mu(\theta_2) - 1| \mid |\theta_2 - 1/2| < \frac{1}{\nu(\mu)} \Big\}  \underset{\mu \to 0}{\rightarrow} 0.
\end{equation}
This uniform convergence will play a crucial role in our estimates of the splitting matrix.
\end{itemize}

$\bu$ {\em The diffeomorphism $\Fmu$.} We finally introduce the scaled tensor product
\beq\label{eq:f^mu}
f^\mu =\mu f_1\otimes f_2^\mu:\quad (\th_1,\th_2) \mapsto \mu f_1(\th_1)f_2^\mu(\th_2)
\eeq
and our system $\Fmu$  will have the form
\beq
\Fmu=\Phi^{f^\mu}\circ \Fzero.
\eeq
The main advantage of this choice comes from the fact that $\Phi^{ f^\mu}$ admits an explicit expression. As in \eqref{eq:phif},
\begin{equation}\label{eq:mufmu}
 \Phi^{ f^{\mu}} (\theta_1, \theta_2, r_1,r_2)= \big(\theta_1, \theta_2, r_1 - \mu f_1^{'}(\theta_1) f_2^\mu(\theta_2), 
 r_2 - \mu f_1 (\theta_1) (f_2^{\mu})^{'}(\theta_2)\big).
\end{equation}

\paraga{\em First estimates in the real setting.} In particular, by direct computation
$
\norm{\Phi^{ f^{\mu}}-\Id}\leq \pi\mu\nu
$
where $\norm{\ }$ stands here for the maximum of the $4$ components of $(\Phi^{ f^{\mu}}-\Id)(\th,r)$ when $(\th,r)\in\R^4$. Hence
\beq\label{eq:sizerealpert}
\norm{\jF_\mu-\jF_0}=\norm{(\Phi^{f^\mu}-\Id)\circ\jF_0}\leq \pi\mu\nu,
\eeq
so that $\jF_\mu$ is a uniform $C^0$ perturbation of size $O(\mu\abs{\log\mu})$ of $\jF_0$ when $\mu\to0$. 
This easy computation will be applied to complex extensions of the various functions in the following.

\paraga{\em The invariant annulus $\cA$.} 
Finally, one can take advantage of the contact of $f_2^\mu$ with $0$ at the origin and deduce from \eqref{eq:con_fmu} that the
annulus $\cA$ remains invariant and normally hyperbolic\footnote{this point will be proved with more details in the complex setting in the next section} 
 under $\Fmu$, and that the restriction of $\Phi^{ f^{\mu}}$ to $\cA$ reduces to the identity. 
Consequently,  the circles $C_{r_1}\subset \cA$, $r_1 \in \R$, are still invariant under $\Fmu$.


\subsection{Lower bounds of the splitting angles for $\Fmu$}
As an intermediate step of our study, we obtain direct results on the existence of homoclinic points for the circles $C_{r_1}\subset\cA$
together with lower bound of their splitting. 
We fix a $\sig>0$ and keep the notation and assumptions of the previous paragraph.

\begin{theorem}\label{prop:homoclinic}
For $\mu$ small enough, there exists two transverse 
homoclinic intersections $\hat{\xi}_{r_1, \mu},$ $\check{\xi}_{r_1, \mu}$ for $C_{r_1}.$
\end{theorem}

\begin{theorem}\label{thm:splittingFmu}
For $\mu$ small enough, the eigenvectors $(d_1(\mu), d_2(\mu))$ 
of the splitting matrix at $\hat{\xi}_{r_1, \mu}$ and $\check{\xi}_{r_1, \mu}$ are asymptotic to the $\theta_1$ and $\theta_2$ axes respectively. 
Furthermore, for any $0 < \mu < \bar{\mu}$, the splitting angles $\alpha_1(\mu)$ and $\alpha_2(\mu)$ verify 
\begin{equation}
   |\alpha_1(\mu)| \geq \mu  \text{ and }  |\alpha_2(\mu)| \geq \mu \nu(\mu).
\end{equation}
\end{theorem}

Theorem \ref{prop:homoclinic} is proven in Section \ref{sec:hom_circ} and Theorem \ref{thm:splittingFmu} is proven in Section \ref{sec:hom_int}. As a byproduct of our proof, we will also show the existence of a transverse intersection between the $3$ dimensional invariant manifolds of $\cA$. This intersection is diffeomorphic to an annulus $\A$, and we will get estimates on the angle formed
by both manifolds in the tangent space $\R^4$ at each point of their intersection.

\section{Graph-parametrizations of the invariant manifolds of $\Fmu$}\label{sec:graph_param}


In this section we introduce the extension of $\cF_\mu$ to a complex neighborhood of the real annulus $\cA$
and use first the Chaperon method to simultaneously prove that  that the corresponding complex invariant annulus $\cA_c$ is normally
hyperbolic and determine graph-parametrizations for its local invariant manifolds. The main interest of this setting is that all the necessary estimates 
are easily deduced from the Cauchy inequalities. We then go back to the real setting and continue the local invariant
manifolds of $\cA$ to obtain global ones,  over large enough domains to prove the existence of a transverse homoclinic annulus in the 
next section. Finally we obtain (by simple derivation) analytic graph-parametrization for the characteristic 
leaves of the coisotropic invariant manifolds manifolds of~$\cA$, which coincide with the invariant manifolds
of its points (see Appendix~\ref{sec:appB}), as already indicated above.




\subsection{The complex extension of $\cF_\mu$ and the local invariant manifolds }
In this part we work with local complex extensions with the various functions, for which we keep the initial notation.


\paraga{\bf The (local) complex normal form of $\cF_0$.} Let $\A_c$ be the complex annulus $(\C/\Z)\times \C$.
We consider the Hamiltonian on $\A_c^2$, endowed with its natural symplectic form and coordinates $(\th,r)$, defined by
\beq
\cP(\th,r)=\demi r_1^2+\demi r_2^2+\cos \th_2-1,
\eeq
with associated differential equations (with real time variable)
\beq
\dot \th_1=r_1,\quad \dot r_1=0,\quad \dot \th_2=r_2,\quad \dot r_2=-\sin\th_2.
\eeq
The complex annulus $\cA_c=\{(\th_1,r_1,0,0)\mid (\th_1,r_1)\in\A_c\}$ is clearly invariant under the flow $\Phi^\cP$,
and our goal is to analyze the associated dynamics  in the neighborhood of $\cA_c$.

\vskip3mm

{\bf a. Local normal form for  the complex pendulum $P(\th_2,r_2)=\demi r_2^2+\cos \th_2-1$.}
By the Moser theorem (\cite{moser1956}), there exists $\bde>0$ and symplectic coordinates 
$$
s=\frac{1}{\sqrt2}(\th_2-r_2),\quad u=\frac{1}{\sqrt2}(\th_2+r_2)
$$  
on
 $$
 B_\bde = \big\{(s,u) \in \mathbb{C}^2, |u|< \bde, |s|< \bde \big\}
 $$ 
 such that in this domain the  Hamiltonian $P$ relative to the new variables reads:
\begin{equation}\label{eq:def_Q}
Q(su) = 2 \sqrt{\pi} s u + R((su)^k).
\end{equation}
where $R$ is a convergent power series beginning by a term of order 2 in $su$. This shows that the product $su$ is a 
first integral and that  the dynamics is trivial: 
$$
u(t)= u_0\,e^\al t, \quad s(t)=-s_0\,e^{-\al t}
$$
with $\Re \al >0$.
The point $0\in\C^2$ is therefore hyperbolic, and its stable and unstable manifold are straightened out:
$
W^+_{loc}(0)=\{u=0\},\quad W^-_{loc}(0)=\{s=0\}.
$

\vskip3mm

{\bf b. Local normal form for  $\cF_0$.}
In the tubular neighborhood
$\mathbb{A}_c \times B_\bde \subset \mathbb{A}_c^2$ of $\cA_c$, $\cF_0$ takes the form
$$
\Fzero = \Phi^{\frac{1}{2}r_1^2 + Q(su)}.
$$
The product structure of $\Fzero$ shows that the annulus $\cA_c$ is normally hyperbolic (since the Lyapunov exponents on
$\cA_c$ vanish) and its local invariant 
manifolds are straightened in $\A_c\times B_\bde$:
\begin{equation}
 W^+_{loc}(\cA_c,\Fzero)=\{u=0\},\quad W^-_{loc}(\cA_c,\Fzero)=\{s=0\}.
\end{equation}

\vskip2mm

{\bf In order to avoid cumbersome assumptions, in the following we always assume that the real numbers $\de>0$ 
we choose satisfy $\de<\bde$. Each choice of the radius $\de$ in the following impose that we choose the analyticity width
$\sig$ (introduced in the definition of $\nu(\mu,\sig)$) larger than $\de$, which we will always implicitly do.}


\subsection{The Chaperon setting} 
Let us recall first for the convenience of the reader the Chaperon theorem in its simplest Lipschitz form, keeping his notation.
Given a complete metric space $X$ and a complete subspace $Y$ of a metric
space $F$, we endow $X\times F$ and $Z := X\times Y$ with the product  (max) distance and consider a Lipschitzian
map $h = (f, g) : Z\to X \times F$ with the following properties.
\vskip2mm
1. There is a positive constant $\rho_0\inv$
such that $d(g(x, y), g(x, y')) \geq \rho_0\inv d(y, y')$ for all $x, y, y'$. 
Thus, each $g_x : y \mapsto g(x, y)$ is injective.
\vskip2mm
2. We have $Y \subset g_x(Y )$, hence the formula $G(x, y) := g_x\inv(y)$
defines a Lipschitzian mapping $G:Z\to Y$.
\vskip2mm
It follows that the Lipschitz constant $\nu_0$ of $G$ with respect to $Y$ is at most $\rho_0$.
We denote by $\mu_0$  its Lipschitz constant with respect to $X$, by $\la_0\inv$ its Lipschitz
constant with respect to both variables and by $\ka_0$ that of $f$.

\vskip3mm

\noindent{\bf Theorem (Chaperon)}.  {\em Assume $Y$ bounded and $\mu_0 + \nu_0 \max(\ka_0,1) < 1$ (resp.
$\max(\ka_0,1) < \la_0$). Then, the points $z\in Z$ such that the sequence $(h_n(z))_{n\in\N}$ is
well-defined in $Z$ form the graph $W^s$ of a Lipschitzian function $\ph : X\to Y$ whose
Lipschitz constant satisfies  
$$
\Lip(\ph) 
\leq \frac{\mu_0}{1-\nu_0\ka_0}<1\qquad \text{resp.} \qquad
\Lip(\ph) 
\leq \la_0\inv<1
$$
}

In the following, we will only consider the case of the stable manifold, the unstable manifold being completely similar. 
To implement the Chaperon theorem  work in  $\A_c\times B_\de$ relative to the coordinates $\th_1,r_1,u,s$. 
We set, given $\de>0$
$$
X_\de = \{x=(\theta_1,r_1,s) \in \mathbb{C}^3,  |s| < \delta \},\qquad
Y_\de = \{u \in \mathbb{C}, |u| < \delta \}\subset F=\{u \in \mathbb{C}, |u| < \bde \}
$$
so that the product $Z=X_\de\times Y_\de$ can be identified with the neighborhood $\A_c\times B_\de$. We will need 
the following perturbative estimate.

\begin{lemma}\label{lemma:4.1}
There exists $\delta >0,$ $\mu_0 >0$ and $c_0 \in\, ]0, 1[$ such that for any $0 \leq \mu \leq{\mu_0}$
\begin{equation}
    \| \Fmu - \Fzero \|_{\funCr{2}( B_{\delta})} \leq c_0^{\nu(\mu)}.
\end{equation}
\end{lemma}

\begin{proof}
By equation \eqref{eq:mufmu}, there exists 
$c_0 \in ]0,1[,$
\begin{equation}
    \| \Phi^{f^\mu} - \Id \|_{\funCr{0}(\cB_\bde)} \leq c_0^{\nu(\mu)}.
\end{equation}
As a consequence, denoting by $l$ the Lipschitz constant of $\Fzero$ over 
$ B_{\bde}$, for $\de$ such that $l\de\leq \bde$:
$$
    \| \Fmu - \Fzero \|_{\funCr{0}( B_{\delta})} = \| (\Phi^{f^\mu} - \Id ) \circ \Fzero\|_{\funCr{0}( B_{\delta})}
    \leq \| \Phi^{f^\mu} - \Id \|_{\funCr{0}( B_{l \delta})}
    \leq \| \Phi^{f^\mu}- \Id \|_{\funCr{0}(\cB_\bde)}
    \leq c_0^{\nu(\mu)},
$$
Reducing again $\de$ gives the result by the Cauchy inequalities,
which concludes the proof.
\end{proof}

In particular, one can assume $\de$ and $\mu$ so small that $\cF_\mu(B_\de)\subset B_\bde$ and use the product structure  of 
the points of $B_\bde$
to introduce the notation $\cF_\mu(x,u)=(x',u')$ for $(x,u)\in B_\de$ and write
$$
x'=f^\mu(x,u),\quad u'=g^\mu(x,u).
$$
Beware that the notation $f^\mu$ here could be confusing, but the context will be clear enough to avoid any trouble.
 
 \vskip2mm
 
The next three lemmas will enable us to apply the Chaperon result.

\begin{lemma}\label{lem:approx}
There exists $\mu_0 >0,$ $\delta_0>0,$ $\rho \in \,]0,1[$ such that for any $(\delta, \mu) \in\, ]0, \delta_0[ \times [0, \mu_0],$ for any $x \in X_\delta,$
\begin{equation}
    g_x^\mu \colon U_\delta \to \mathbb{C} \colon u \mapsto g^\mu (x,u)
\end{equation}
verifies
\begin{equation}\label{eq:gx_dilate}
    \forall \; u,u' \in U_\delta,\quad  |g_x^\mu(u) - g_x^\mu(u')| \geq \rho^{-1} |u-u'|.
\end{equation}
As a consequence, $g_x \colon U_\delta \to g_x(U_\delta)$ is a diffeomorphism and $U_\delta \subset g_x(U_\delta).$
\end{lemma}

\begin{proof}
The proof is immediate since $g_x^0(u)=e^{\al u}$ with $\Re\al>0$ and $g_x^\mu$ is a $C^1$ perturbation of~$g_x^0$.
\end{proof}

Now, for $0 < \delta < \delta_0,$ we set
\begin{equation}
h^{\mu} \colon \begin{array}{ccc}
  B_\delta & \to & U_\delta  \\
    (x,u) & \mapsto & (g_x)^{-1}(u)
\end{array}.
\end{equation}

\begin{lemma}\label{lemma:4.3}
There exists $\mu_0>0$ and $c_0 \in ]0, 1[$ such that for any $0 \leq \mu \leq \mu_1,$
\begin{equation}
    \|h^\mu - h^0\|_{\funCr{0}(B_{\delta_0})} \leq c_1^{\nu(\mu)}.
\end{equation}
\end{lemma}

\begin{proof}
Let $(x,u) \in  B_{\delta_0}.$ Then, by lemma \ref{lemma:4.1},
\begin{equation}
    \|g_x^0(h^\mu(x,\mu)) - g_x^0 (h^0(x,u))\| = \| g_x^0(h^\mu(x,\mu)) - g_x^\mu(h^\mu(x,u))\| \leq c^{\nu(\mu)}.
\end{equation}
We conclude the proof by applying equation \eqref{eq:gx_dilate}.
\end{proof}

The next lemma is proved by the same argument as Lemma~\ref{lem:approx}.

\begin{lemma}\label{lemma:diff_hyp}
There exists $\mu_0 >0,$ $\delta_0>0$ and $\lambda_0 > \kappa_0 >1,$ such that for any $0 \leq \mu \leq \mu_0,$
\begin{equation}
    \| Df^\mu \|_{\funCr{0}(B_{\de_0})} \leq \kappa_0 \text{ and } \| Dh^\mu \|_{\funCr{0}(B_{\de_0})} \leq \lambda_0^{-1}.
\end{equation}
\end{lemma}



\subsection{\bf The local invariant manifolds in the complex domain.} 
We are now in a position to apply the sequence spaces techniques from\footnote{see \cite{chaperon2004}, in particular p. 1361-1362}  to
prove the following proposition.

\begin{proposition}\label{prop:complex_param}
There exists $\de_0 >0$ and $\mu_0>0$ such that: 
\begin{enumerate}
    \item for any $0 \leq \mu \leq \mu_0,$ $W_{\de_0}^\pm(\mathcal{A}, \Fmu)$ is graph-parametrized by $v_\mu^\pm \colon X^\pm_{\de_0} \to \mathbb{C}$;
    \item both graph-parametrizations are holomorphic;
    \item there exists $\tilde{c} \in ]0,1[$ such that for any $0 \leq \mu \leq \mu_0$:
    \begin{equation}\label{eq:prop_sec4}
        \|v_\mu^\pm - v_0 \|_{\funCr{0}(X_{\de_0}^\pm)} \leq \tilde{c}^{\nu(\mu).}
    \end{equation}
\end{enumerate}
\end{proposition}

We will give only a sketch of proof and refer to the article \cite{chaperon2004} for all details. We focus on the stable manifold, the proofs for the unstable one being similar.
We introduce the set of sequences
\begin{equation}
        \mathcal{J}_\mu = \{(z_n)_{n \in \mathbb{N}} \in (B_{\delta_0})^{\mathbb{N}}, \forall n \geq 0, \;  z_{n+1} = \Fmu (z_n) \}
\end{equation}
and we get rid of the subscripts: $ B$ stands for $ B_{\delta_0},$ and $X$ stands for $X^+_{\delta_0}.$

\vskip2mm

The main remark is that the stable set $W^{+}_{\tilde \delta}(\mathcal{A}, \Fmu)$ is graph-parametrized by $v_\mu \colon X \to U$ if and only if for any 
$(z_n)_{n \in \mathbb{N}} \in \mathcal{J}_\mu,$  $z_0 = (x_0, v_\mu(x_0))$. 

\vskip2mm

Let $\kappa \in ] \kappa_0, \lambda_0[$ and $a \in  B$. We equip the space of bounded iterates
\begin{equation}
    \mathcal{Z}_\kappa = \{ (z_n)_{n \in \mathbb{N}} \in  B^{\mathbb{N}} \mid \sup\limits_{n \geq 0} \kappa^{-n} \| z_n - a \| < \infty \}
\end{equation}
with the metric
\begin{equation}\label{eq:def_metric}
    d_{\mathcal{Z}_\kappa}((z_n)_n, (z_n^{'})_n) = \sup\limits_{n \geq 0} \kappa^{-n} \| z_n - z_n^{'} \|.
\end{equation}
The space $\mathcal{Z}_\kappa$ does not depend on $a$ and $(\mathcal{Z}_\kappa, d_{\mathcal{Z}_\kappa})$ is complete (\cite[Lem. 4]{chaperon2004}). 
We also remark that $\mathcal{J}_\mu \subset \mathcal{Z}_\kappa.$ 

\vskip2mm

Let us denote by $(\tilde{\mathcal{Z}}_\kappa, d_{\mathcal{Z}_\kappa})$ 
the analogue of $\mathcal{Z}_\kappa$ formed by the sequences indexed by positive integers, so that
$\mathcal{Z}_\kappa = X \times (U \times \tilde{Z}_\kappa)$. We can therefore introduce the  functional:
\begin{equation}
    C^\mu \colon \begin{array}{cclcccccc}
        X\times U \times \tilde{\mathcal{Z}}_\kappa&  \to&   U \times \tilde{Z}_\kappa \\
        \big(x_0, u_0,(x_n, u_n)\big)_{n \geq 1} & \mapsto&  \big(h^\mu(x_0, u_1),(f^\mu(x_n, u_n), h^\mu(x_n, u_{n+1}))\big)_{n \geq 1}
    \end{array}.
\end{equation}
Now, $((x_0, u_0), (x_n, u_n)_{n \geq 1}) \in \mathcal{J}_\mu$ if and only if $C^\mu(x_0, u_0, (x_n,u_n)_{n \geq 1}) = (u_0, (x_n,u_n)_{n \geq 1}).$ Let $x_0 \in X.$ By lemma \ref{lemma:4.3}, $f^\mu$ is contracting and $g^\mu$ is expanding. Thus, $C^\mu(x_0, \cdot)$ is a contracting map and admits a unique fixed point $V^\mu$ in the complete space $U \times \tilde{\mathcal{Z}_\kappa}.$ The desired map $v_\mu \colon X \to U$ is given by the first component of $V^\mu$, that is: 
$$
v_\mu(x_0)= h^\mu (x_0, u_1).
$$
which proves the first item.

\vskip2mm
Let us sketch the proof of the holomorphy of $v_\mu$. Following \cite{chaperon2004}, we slightly modify  the topology on our sequence spaces in order to make 
it coarser and enable us to apply the implicit function theorem.

Let $\lambda \in ]\kappa, \lambda_0[$ and $P_\lambda = U \times \tilde{Z}_\lambda$ endowed with the metric 
$d_\lambda$ defined by the equation \eqref{eq:def_metric}; note that $d_\lambda < d_\kappa$ and $P_\kappa \subset P_\lambda$.
We set $E_\lambda = \{ (\delta z_n)_{n>0} \in (\mathbb{C}^4)^{\mathbb{N}^*}\mid \sup\limits_{n>0} \lambda^{-n} \| \delta z_n \| < \infty \},$ equipped with the norm 
$$
\|(\delta z_n)_{n>0}\| = \sup\limits_{n>0} \lambda^{-n} \| \delta z_n \|.
$$ 
We can now introduce the tangent spaces
\begin{align}
    \forall \xi \in P_\lambda, \; \partial_\xi P_\lambda &= \mathbb{C} \times E_\lambda\\
    \forall \zeta \in X \times P_\lambda, \;  \partial_\zeta (X \times P_\lambda) &= \mathbb{C}^3 \times (\mathbb{C} \times E_\lambda),
\end{align}
all coming equipped with the product norms. In the spirit of \cite[Lem. 9]{chaperon2004}, we can show that $C^\mu \in \funcs{X \times P_\kappa}{P_\lambda}{1},$ meaning that there exists $DC^\mu \colon X \times P_\kappa \to L(\partial(X \times P_\kappa), \partial P_\lambda)$ such that
\begin{equation}\label{eq:diffVmu}
    \forall \zeta \in X \times P_\kappa, \; \forall \delta \zeta \in \partial_\zeta(X \times P_\alpha), \| C^\mu(\zeta + \delta \zeta) - C^\mu(\zeta) - 
    DC^\mu(\zeta)\delta \zeta \|_\lambda = \bigO{\| \delta \zeta \|_{\kappa}}
\end{equation}
and the $O$ stands uniformly with respect to $\zeta \in X \times P_\kappa$.

\vskip2mm

It follows that for any $\zeta \in X \times P_\kappa,$ the partial derivatives 
$$
\partial_1 C^\mu(\zeta) \colon \mathbb{C}^3 \to \partial P_\lambda,\qquad
\partial_2 C^\mu(\zeta) \colon \partial P_\alpha \to \partial P_\lambda
$$ 
are linear continuous. Furthermore, 
\begin{equation}
    \partial_2 C^\mu(\zeta) = \mathcal{D}_\lambda C^\mu \circ j,
\end{equation}
$j \colon \partial P_\kappa  \hookrightarrow \partial P_\lambda$ being the natural inclusion and $\mathcal{D}_\lambda C^\mu (\zeta) \colon \partial P_\lambda \to \partial P_\lambda$ being the partial derivatives of $C^\mu$ in $P_\lambda$. Since $C^\mu$ is Lipschitz, for any $\zeta \in X \times P_\kappa,$ and $\mu >0$ small enough,
\begin{equation}
\| \mathcal{D}_\lambda C^\mu(\zeta) \|_{\lambda} \leq \max(\frac{\kappa_0}{\lambda}, \frac{\lambda}{\lambda_0})<1
\end{equation}
and $\Id_{\partial P_\lambda} - \mathcal{D}_\lambda C^\mu (\zeta) \circ j \in L(\partial_\zeta P_\lambda \to \partial_\zeta P_\lambda)$ is invertible. By direct computation
\begin{equation}
D V^\mu \colon
\begin{array}{cclc}
X & \to& L(\mathbb{C}^3, \partial P_{\lambda} )\\
x & \mapsto &  D V^\mu(x) = (Id_{\partial P_\lambda} - \mathcal{D}_\lambda C^\mu(x, V_\mu(x))^{-1} \circ \partial_1 C(x, V_\mu (x)).
\end{array}
\end{equation}
As in \eqref{eq:diffVmu}, the differentiability of $V^\mu$ follows from 
\begin{equation}
    \forall x \in X, \; \forall \delta x \in \mathbb{C}^3, \; \| V^\mu(x + \delta x) - V^\mu(x) - DV^\mu(x) \cdot \delta x \|_\lambda = \bigO{\| \delta x \|_\kappa}.
\end{equation}
Since $v_\mu$ is the first component of $V^\mu \in \funcs{X}{P_\lambda}{1}$, one proves its holomorphy this way.

\vskip3mm

Let us show the estimate \eqref{eq:prop_sec4}. Setting $l = \max ( \frac{\kappa_0}{\kappa}, \frac{\kappa}{\lambda_0}),$ $l<1$ provides an upper bound on the Lipschitz constant of $C^\mu$ and this bound is uniform on $\mu.$ Therefore, using the fixed point property of $V_\mu(x),$
\begin{equation}
    d_{\mathcal{Z}_\kappa}( V_\mu(x), V_0(x)) \leq \frac{1}{1-l} d_{\mathcal{Z}_\kappa}(C^\mu(x, V_0(x)), C^0(x, V_0(x)))
\end{equation}
Hence, from Lemmas \ref{lemma:4.1} and \ref{lemma:4.3},
\begin{align*}
&    d_{\mathcal{Z}_\kappa}(C^\mu((x_n,u_n)_{n \geq 0}), C^0((x_n,u_n)_{n \geq 0}))\\
&    = \max(\sup\limits_{n \geq 1} \kappa^{-n} \| f^\mu(x_{n-1}, u_{n-1}) - k^0(x_{n-1}, u_{n-1})\|,\sup\limits_{n \geq 0} \kappa^{-n} \| h^\mu(x_{n}, u_{n+1}) - h^0(x_{n}, u_{n+1})\|)\\
&    \leq \max(c_0, c_1)^{\nu(\mu)}.
\end{align*}
For $1 > \tilde{c} > \max(c_0, c_1)$ and $0 \leq \mu \leq \mu_0$ small enough,
\begin{equation}
    d_{\mathcal{Z}_\kappa}( V_\mu(x), V_0(x)) \leq \frac{1}{1-l} \max(c_0, c_1)^{\nu(\mu)} \leq \tilde{c}^{\nu(\mu)}.
\end{equation}
Since $v_\mu$ and $v_0$ are the first components of $V_\mu$ and $V_0$ respectively, this ends the proof of the proposition.


\subsection{Globalisation: graph-parametrizations of the manifolds $W^\pm(\cA,\Fmu)$}
{\em All the graph-parametrization of the local invariant manifolds $W^\pm(\cA,\Fmu)$ will be defined over domains of the form
\vskip2mm$\bu$
$D_{\gamma}^- = \{(\theta_1, \theta_2, r_1) \in \Tore^2 \times \mathbb{R}\mid  \theta_2 \in \,]0, \gamma[\}$,
\vskip2mm$\bu$
$D_{\gamma}^+ = \{(\theta_1, \theta_2, r_1) \in \Tore^2 \times \mathbb{R}\mid \theta_2 \in \,]1-\gamma, 1[\}.$
\vskip1mm
\noindent where $\ga$ is a parameter in $]0,1[$.
\vskip2mm
The corresponding local invariant manifolds will be denoted by
$W_{\gamma}^\pm(\mathcal{A},\Fmu)$, so that there are functions
$w^\pm_{\ga,\mu}: D_{\gamma}^\pm\to\R$
such that 
$$
W_{\gamma}^\pm(\mathcal{A},\Fmu)=\big\{ (\theta_1, \theta_2, r_1, r_2) \in D_{\gamma}^\pm\times \R, \; r_2=w^\pm_{\ga,\mu} (\th_1,\th_2,r_1)\big\}.
$$
Since $W^+(\cA, \mathcal{F}_0) = W^-(\cA, \mathcal{F}_0)$, we just write $w_0 = w_0^+ = w_0^-$.
}

\vskip1mm

\begin{figure}[h]
\centering
\includegraphics[width=0.5\textwidth]{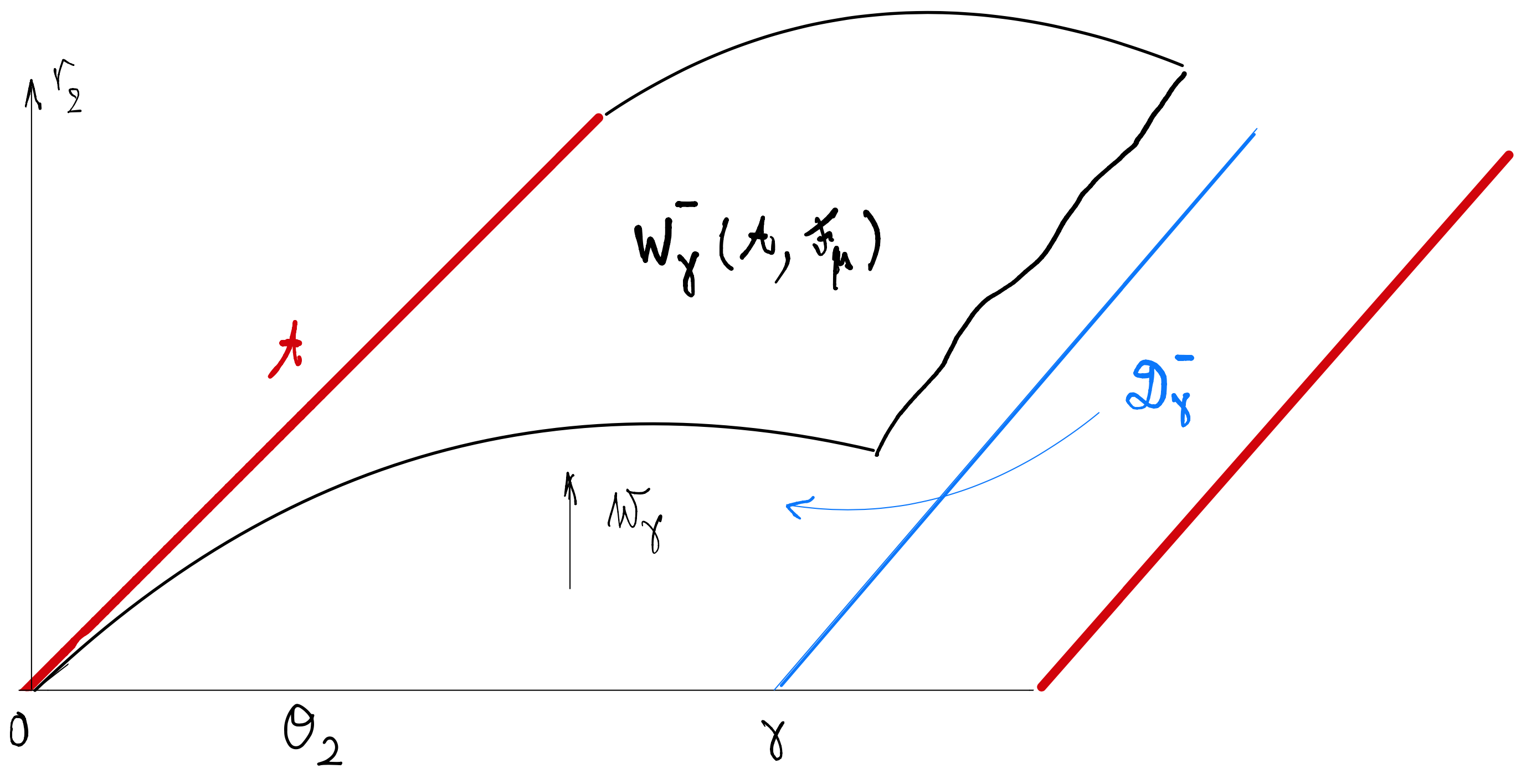}
\vskip-3mm
\caption{Parametrization of $W^-_{\gamma}(\cA,\Fmu)$}
\end{figure}

Our goal is to obtain graph-parametrizations defined on the domains 
$\cD^-=D_{0.6}^-$ and  $\cD^+=D_{0.6}^+$. 
We  write  $\cW^\pm(\cA,\Fmu)=W_{0.6}^\pm(\cA,\Fmu)$, and we will be especially interested in
the parametrizations of these manifolds over $\cD:=\cD^-\cap\cD^+$.

\vskip2mm

Our main results in this section are the following.

\begin{proposition}[Graph-parametrization of $\cW^\pm(\mathcal{A}, \Fmu)$]\label{lemma:graph_A}
For any $\sigma >0$, for $\mu$ small enough the following holds.
\begin{enumerate}
    \item $\cW^\pm(\mathcal{A}, \Fmu)$ admits an analytic graph-parametrization $w^\pm_\mu \colon \cD^\pm \to \mathbb{R}$.
    \item For any ${\delta}>0$, there is an integer $m>1$ such that
    \beq\label{eq:inclusions}
        \Fmu^{-m}\left(\cW^-(\mathcal{A}, \Fmu)\right) \subset W^{-}_{{\delta}}(\mathcal{A}, \Fmu)\quad  \text{ and }\quad
        \Fmu^m\left(\cW^+(\mathcal{A}, \Fmu)\right) \subset W^{+}_{{\delta}}(\mathcal{A}, \Fmu).
    \eeq
    \item $\Fzero \left( \cW^{-}(\mathcal{A}, \Fmu) \right)$ admits an analytic graph-parametrization $\bw_\mu \colon \cD^- \to \mathbb{R}$.
    \item There is a $c \in\, ]0, 1[$ such that the analytic graph-parametrizations $w_{\mu}^+$ and $\bw_\mu$ satisfy:
    \begin{equation}\label{eq:w_wtilde_A}
        \| w^+_{\mu} - w_0^+ \|_{\funCr{2}(\cD^+)} \leq {c}^{\nu(\mu)} \text{ and } \| \bw_\mu - w_0^- \|_{\funCr{2}(\cD^-)} \leq {c}^{\nu(\mu)}
    \end{equation}
\end{enumerate}
\end{proposition}

%
%
%

We will need two preliminary steps to extend the local manifolds of $\cA$  before passing to the proof of Proposition~\ref{lemma:graph_A}.

%

\subsubsection{A global flow-box for the system $\cF_0$.}
We first construct a flow-box along the separatrix of the pendulum. Let us set
\begin{equation}
    \om = \Big(\frac{7}{10}, 2 \sin(\frac{7\pi}{10} )\Big) \in \mathbb{A}
\end{equation}
the point of angular coordinate $\theta_2 = \frac{7}{10}$ on the separatrix of the pendulum.
We also write $B$ for the domain $\{(u,s) \in \mathbb{R}^2, |u| <  \tilde\delta, |s| < \til \delta \}$, where $\tilde\de\leq\de_0$
with $\de_0$ defined in Proposition~\ref{prop:complex_param} .

\vskip2mm

One easily checks the existence of $m_0 = \min\big\{m \in \mathbb{N}, \Phi^{-mP}(\om\big\} \in B$.
We introduce the two points
\begin{equation}\label{eq:omega0}
    \omega_0 = \Phi^{-m_0 P}(\om) \in B_{\tilde \delta}\quad \text{ and } \quad\omega_{-m_0} = \Phi^{-m_0 P}(\omega_0) =  \Phi^{-2m_0 P}(\om) .
\end{equation}
In Moser $(u,s)$ coordinates, we set
\begin{equation}
    \omega_0=(u_0, s_0) \quad \text{ and } \quad  \omega_{-m_0}=(u_{-m_0}, s_{-m_0}).
\end{equation}
For any $\mathfrak{s} \in ]0,\delta_0[,$ we denote by $\Sigma(\mathfrak{s}) = \{(u_0, s) \in \mathbb{R}^2, |s|< \mathfrak{s} \} \subset B$ a transverse section for $\Phi^P$. 
There exists $\mathfrak{s}_0 > 0$ such that
\begin{equation}
    S_0 := \bigcup_{t \in [-m_0, 0]} \Phi^{tP}(\Sigma(\mathfrak{s}_0)) \subset B.
\end{equation}
We set $\Sigma_0 = \Sigma(\mathfrak{s}_0)$ and introduce the set $E$ formed by the points $(\theta_2, r_2) \in \mathbb{A}$ such that 
\begin{equation}
|P(\theta_2, r_2)|<  Q(u_0 \mathfrak{s}_0)
\end{equation}
and whose intersection with $B$ is formed by the points of Moser $(u,s)$ coordinates which satisfy
$$
s_{-m_0}<s<s_0.
$$
\vskip-3mm
\begin{figure}[h]
\centering
\includegraphics[width=0.5\textwidth]{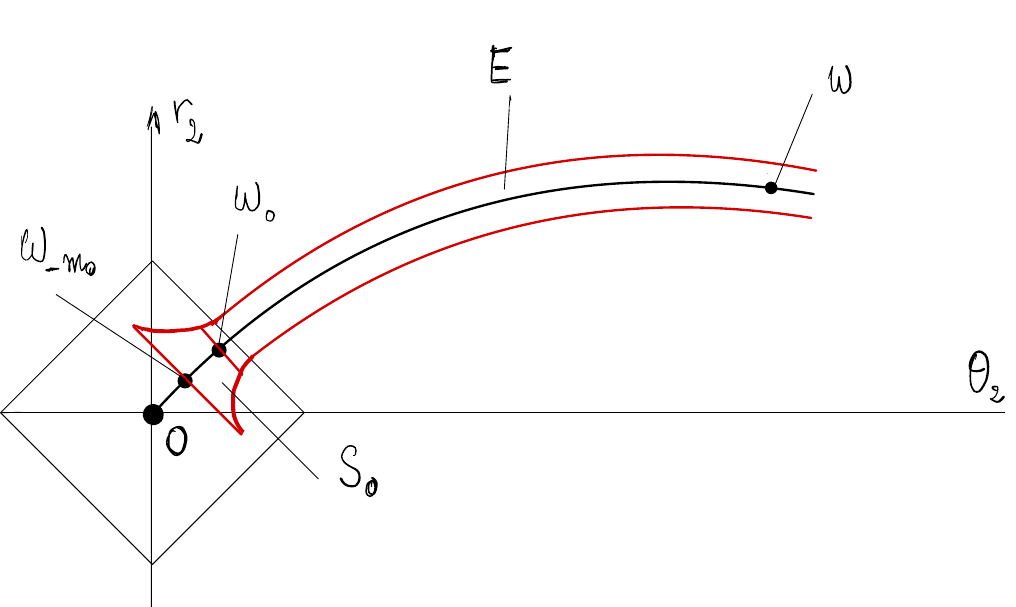}
\vskip-1mm
\caption{The flow box for the pendulum}
\end{figure}
Since $\Sigma_0 \subset E$ and $\Sigma_0$ intersects any orbit of $\Phi^P$ only once, one can define on $E$ the time-energy coordinates $(e, \tau)$
\begin{equation}
    e(\theta_2, r_2) = P(\theta_2, r_2)  \text{ and } \Phi^{\tau(\theta_2, r_2)P}(\theta_2, r_2) \in \Sigma_0.
\end{equation}
Note that the hyperbolic coordinates $(u,s)$ and time-energy coordinates $(\tau, e)$ both exist on $S_0$.

We can now introduce the flow-box $\mathbb{E} = \mathbb{A} \times E$ equipped with the symplectic set of coordinates $(\theta_1, r_1, \tau, e)$. In these coordinates,
\begin{equation}
    \Fzero \colon \begin{array}{ccc}
        \mathbb{E} & \to & \mathbb{E}  \\
         (\theta_1, r_1, \tau, e) & \mapsto & (\theta_1+r_1, r_1, \tau +1, e) 
    \end{array}.
\end{equation}


\subsubsection{Graph-parametrizations for intermediate manifolds}

We will now use the local results of Proposition~\ref{prop:complex_param} together with the behavior of graph-parametri\-zations under composition
whose details are given in Appendix~\ref{sec:appA}.

\begin{lemma}\label{lemma:9}
Let $\rho >0.$ There exists $\mu_\star >0$ and $c_\star \in \ ]0,1[$ such that for any $\mu \in [0, \mu_\star],$
\begin{equation}
    \mathcal{V}_\mu^- := W^-_{\delta_0}(\mathcal{A}, \Fmu) \cap S_0
\end{equation}
is analytically graph-parametrized in the coordinates $(\theta_1, r_1, \tau)$ by $v_\mu \colon \mathbb{A} \times ]-m_0 + \rho, -\rho[ \to \mathbb{R}$. Furthermore,
\begin{equation}\label{eq:Vmu_graph}
    \| v_\mu \|_{\funCr{2}} \leq c_\star^{\nu(\mu)}.
\end{equation}
\end{lemma}

\begin{proof}
Proposition \ref{prop:complex_param} gives a parametrization of $\mathcal{V}_\mu^-$ by an analytic \mbox{$v^\star_\mu \colon X_{\tilde \delta}^- \to \mathbb{R}$} in coordinates $(\theta_1, r_1, s, u).$ We then apply lemma \ref{lemma:app9} of Appendix~\ref{sec:appA} to $S = S_0$ equipped with the coordinates $(\theta_1, r_1, \tau, e),$ $S^\star =  B_{\tilde \delta}$ equipped with $(\theta_1, r_1, s, u)$, $V_0 = \{e = 0\}$ and $V = W^-_{\tilde \delta}(\mathcal{A}, \Fmu).$ 
\end{proof}

\begin{lemma}\label{lemma:10}
Let $\rho >0$ small enough. There exists $\mu_{\dagger}>0,$ $c_{\dagger} \in ]0, 1[$ and $C>0$ such that for any $\mu \in [0, \mu_{\dagger}],$ the following holds in coordinates $(\theta_1, r_1, \tau, e).$
\begin{enumerate}
    \item $\Fmu^{m_0 -1} (\mathcal{V}_\mu^-)$ is analytically graph-parametrized by \mbox{$v_\mu \colon \mathbb{A} \times ]-1+\rho, m_0 -1 - \rho[ \to \mathbb{R}$} with
    \begin{equation}\label{eq:lem10_1}
        \| v_\mu \|_{\funCr{2}} \leq c_{\dagger}^{\nu(\mu)}.
    \end{equation}
    \item $\tilde{\mathcal{V}_\mu^-} := \Fzero \circ \Fmu^{m_0 - 1}(\mathcal{V}_\mu^-)$ is analytically graph-parametrized by \mbox{$\tilde{v}_\mu \colon \mathbb{A} \times ]\rho, m_0 - \rho[ \to \mathbb{R}$} with
    \begin{equation}\label{eq:lem10_2}
        \| \tilde{v}_\mu \|_{\funCr{2}} \leq c_{\dagger}^{\nu(\mu)}.
    \end{equation}
    \item $\Fmu^{m_0}(\mathcal{V}_\mu^-)$ is analytically graph-parametrized by $\hat v_\mu \colon \mathbb{A} \times ]\rho, m_0 - \rho[ \to \mathbb{R}$ with
    \begin{equation}\label{eq:lem10_3}
        \| \hat{v}_\mu \|_{\funCr{2}} \leq C \mu.
    \end{equation}
\end{enumerate}
\end{lemma}

\begin{proof}
Let us set $\Theta_-$ the angular coordinate of the point $\Phi^{-P}(\om).$ One establishes thanks to the explicit equation of the separatrix
\begin{equation}
    \Theta_- = \frac{2}{\pi} \arctan(e^{-2 \pi} \tan( \frac{7 \pi }{20})) < \frac{1}{10}.
\end{equation}
So on $\mathcal{D} = \{ 0 < \theta_2 < \Theta_-\},$ there exists $d \in\ ]0, 1[$ such that for any $\mu \in [0, \mu_\sigma],$
\begin{equation}\label{eq:prooflem10}
    \| \Phi^{f^\mu} - \Id \|_{\funCr{2}(\mathcal{D})} \leq d^{\nu(\mu)}
\end{equation}
and by the Faa-Di-Bruno formula, the equation holds again relative to $(\theta_1, r_1, \tau, e)$ coordinates, up to shrinking of $d$ and $\mu.$

\vskip2mm

Let us show the first item of the proposition by applying $(m_0 - 1)$ times $\Fmu = \Phi^{f^\mu} \circ \Fzero$ to the manifold $\mathcal{V}_\mu^-.$
In $(\theta_1, r_1, \tau, e)$ coordinates, $\Fzero{}_{|\mathcal{V}_\mu^-}$ is the translation by $1$ in the $\tau$ coordinates. By lemma \ref{lemma:9}, $\Fzero(\mathcal{V}_\mu^-)$ is graph-parametrized by $\check{v}_\mu^{1} \colon \mathbb{A} \times ]-m_0+1 + \frac{\rho}{2}, 1 - \frac{\rho}{2}[ \to \mathbb{R}$ and $\check{v}_\mu^{1}$ satisfies an exponential estimate of the form  \eqref{eq:Vmu_graph}. Now, since $\Phi^{f^\mu}_{|\Fzero(\mathcal{V}_\mu^-)}$ satisfies equation \eqref{eq:prooflem10}, we can use lemma \ref{lemma:app2} to get a graph-parametrization of $\Fmu(\mathcal{V}_\mu^-)$ by some \mbox{$v_\mu^1 \colon \mathbb{A} \times ]-m_0 + 1 + \rho, 1- \rho[ \to \mathbb{R}$} with an exponential estimate analogue to equation \eqref{eq:lem10_1}. Repeating this reasoning $m_0-1$ times yields a proof of the first item.

\vskip2mm

The second item is proven the same way, $\Fzero$ being a plain translation by $1$ in the flow-box $\mathbb{E}.$

\vskip2mm

For the third item of the proposition, we apply the map $\Phi^{f^\mu}$ to $\Fzero \circ \Fmu^{m_0 -1}(\mathcal{V}_\mu^-)$. Lemma \ref{lemma:app2} is applied to switch from the coordinates $(\theta_1, r_1, \tau)$ on $\mathbb{A} \times ]\rho, m_0 - \rho[$ to the $(\theta_1, \theta_2, r_1)$ coordinates, and the result comes from the fact that the inequality 
$\| \Phi^{f^\mu} - \Id \| \leq C \mu$ holds.
\end{proof}


\subsubsection{\bf Proof of Proposition~\ref{lemma:graph_A}.}
We can now provide a proof of the existence of local analytic graph-parametrizations of the invariant manifolds $W^\pm(\mathcal{A}, \Fmu)$ of the invariant annulus $\mathcal{A}.$

\begin{proof}
We prove the first item by gluing two graph-parametrizations. Let us construct the first one. Denote by $\omega$ the point with Moser coordinates $u= \tilde \delta,$ $s=0$ and 
let $\theta_2^{\delta_0}$ be the angular coordinate of $\omega.$ By Lemma \ref{lemma:app_angular} applied to $S^*$ with coordinates $(\theta_1, r_1, s,u)$ and $S$ equipped with coordinates $(\theta_1, \theta_2, r_1, r_2),$ there exists $\mu_1 >0$ such that for any $0 \leq \mu \leq \mu_1,$ 
\begin{equation}
    W^-(\mathcal{A}, \Fmu) = \{(\theta_1, \theta_2, r_1, w_\mu^1(\theta_1, \theta_2, r_1)) \in \mathbb{A}^2, \theta_2 \in ]-\theta_2^{\hat{\delta}} + \varrho, \theta_2^{\de_0}- \varrho[\}
\end{equation}
is graph-parametrized by $w_\mu^1$ over $\A^2 \cap \{ \theta_2 \in ]-\theta_2^{\de_0} + \varrho, \theta_2^{\de_0}- \varrho[ \}.$

\vskip2mm

Now, we construct the second graph-parametrization. Denote by $\theta_2^0$ the angular coordinate of the point $\omega_0$ defined in Equation \eqref{eq:omega0}. As above, the lemma \ref{lemma:app_angular} yields, after gluing of the domains obtained by third item of Lemma \ref{lemma:10}, the existence of a $\mu_2 >0$ such that for any 
$\mu \in [0, \mu_2]$,
\begin{equation}
    W^-(\mathcal{A}, \Fmu) = \{ (\theta_1, \theta_2, r_1, w_\mu^2(\theta_1, \theta_2, r_1)) \in \mathbb{A}^2, \theta_2 \in ]\theta_2^0 + \varrho, \frac{7}{10} - \varrho[ \}
\end{equation}
is graph-parametrized by $w_\mu^2$ over $\A^2 \cap \{ \theta_2 \in ]\theta_2^0 + \varrho, \frac{7}{10} - \varrho[  \}.$

For $\varrho >0$ small enough, $\frac{7}{10} - \varrho > \frac{6}{10}$ and $\theta_2^0 + \varrho < \theta_2^{\tilde \delta} - \varrho.$ We glue $w_\mu^1$ and $w_\mu^2$ to obtain the following analytic graph-parametrization $w_\mu^{-}$ of $W^{-}(\mathcal{A}, \Fmu)$:
\begin{equation}\label{eq:W^-A}
    W^{-}(\mathcal{A}, \Fmu) = \{ (\theta_1, \theta_2, r_1, w_\mu^-(\theta_1, \theta_2, r_1) ) \in \A^2, \theta_2 \in   ]-\Theta, \frac{6}{10}[  \} \text{ where } \Theta = \theta_2^{\hat \delta} - \varrho >0.
\end{equation}
Similarly, we obtain an analytic graph-parametrization $w_\mu^{+}$ of $W^+(\mathcal{A}, \Fmu)$:
\begin{equation}\label{eq:W^+A}
	W^+(\mathcal{A}, \Fmu) = \{ (\theta_1, \theta_2, r_1, w_\mu^+ (\theta_1, \theta_2, r_1)) \in \A^2, \theta_2 \in ]\frac{4}{10}, 1 + \Theta[ \}
\end{equation}
This proves the first item.

\vskip2mm

The inclusions of equation \eqref{eq:inclusions} come from the flow-box $\mathbb{E}$. The existence of the analytic parametrization $\bw_\mu$ of $\Tilde{W}^{-}_\mu = \Fzero \left( W^{-}(\mathcal{A}, \Fmu) \right) \cap \{ \theta_2 \in [0, \frac{6}{10}]\}$ is obtained by applying Lemma \ref{lemma:10} again.

\vskip2mm

We prove the last item. For $D_1 = \T \times ]- \theta_2^{\hat \delta} + \varrho, \theta_2^{\hat \delta} - \varrho[ \times \R,$ the existence of $c_1 \in ]0,1[$ such that
\begin{equation}\label{eq:est_w1}
    \| w_\mu^1 - w_0\|_{\funCr{2}(D_1)} \leq c_1^{\nu(\mu)}
\end{equation}
follows from Proposition \ref{prop:complex_param} and Lemma \ref{lemma:10}. For $D_2 = \T \times ]\theta_2^0 + \varrho, \frac{7}{10} - \varrho[ \times \R,$ the existence of $c_2 \in ]0,1[$ such that
\begin{equation}\label{eq:est_w2}
    \| w_\mu^2 - w_0\|_{\funCr{2}(D_2)} \leq c_2^{\nu(\mu)}
\end{equation}
follows from Lemmas \ref{lemma:10} and \ref{lemma:app2}. The estimate for $w_\mu^-$ is obtained by gathering the inequalities \eqref{eq:est_w1} and \eqref{eq:est_w2}. One proves the one for $w_\mu^+$ similarly. To finish, the estimate for $\bw_\mu$ follows from Lemma~\ref{lemma:10}. The proposition is proved.
\end{proof}


\subsection{Graph-parametrizations of the invariant manifolds of the circles}\label{sec:graph_param_circles}

To parametrize the invariant manifolds of $C_{r_1}$, $r_1 \in \R$, we define the domains:
\beq
    O_{\gamma}^- = \{ (\theta_1, \theta_2) \in \Tore^2, \theta_2 \in ]0, \gamma[ \},\quad
    O_{\gamma}^+ = \{ (\theta_1, \theta_2) \in \Tore^2, \theta_2 \in ]1-\gamma, 1[ \}, \; \gamma \in ]0,1[.
\eeq
The connected component of $C_{r_1}$ inside $W^\pm(C_{r_1}, \Fmu) \cap \{ \theta_2 \in ]0, \gamma[ \}$ will be denoted by 
$W_{\gamma}^\pm(C_{r_1},\Fmu)$.

Our goal is to obtain graph-parametrizations defined on the domain $\cO := O_{0.6}^- \cap O_{0.6}^+ $. We finally set  $\cW^\pm(C_{r_1},\Fmu)=W_{0.6}^\pm(C_{r_1},\Fmu)$.

\begin{lemma}[Graph-parametrization of $\cW^\pm(C_{r_1},\Fmu)$]\label{lemma:circles}
For any $\sigma >0,$ for $\mu>0$ small enough, the following holds.
\begin{enumerate}
    \item $\cW^\pm(C_{r_1},\Fmu)$ admits an analytic graph-parametrization $w_{r_1,\mu}^\pm \colon O_{0.6}^\pm \to \mathbb{R}^2$.
    \item There exists $\gamma>0$ such that for any $r_1 \in \mathbb{R}$,
    \begin{itemize}
    \item $\Fzero \left( W_{\gamma}^-(C_{r_1}, \Fmu) \right)$ has an analytic graph-parametrization $\bw_{r_1,\mu} \colon \cO \to \mathbb{R}^2$,
    \item the following inclusions hold: 
    \begin{equation}\label{eq:inc_circ}
    \cW^-(C_{r_1},\Fmu) \subset \Fmu(W_\gamma^-(C_{r_1}, \Fmu)) \text{ and } \Fmu(\cW^+(C_{r_1},\Fmu)) \subset W_\gamma^+(C_{r_1}, \Fmu).
    \end{equation}
    \end{itemize}
    \item There exists $c \in ]0, 1[$ such that the analytic graph-parametrizations $w_{\mu}^\pm$ and $\bw_{r_1,\mu}$ satisfy:
    \begin{equation}\label{eq:w_wtilde_C}
        \| w^\pm_{r_1,\mu} - w_0 \|_{\funCr{1}(O^\pm_{0.6})} \leq {c}^{\nu(\mu)} \text{ and } \| \bw_{r_1,\mu} - w_\mu^+ \|_{\funCr{1}( \cO)} \leq {c}^{\nu(\mu)}.
    \end{equation}
\end{enumerate}
\end{lemma}

In the last section, we actually proved a better statement than that of Lemma \ref{lemma:graph_A}. Indeed, instead of the definition domains
\begin{itemize}
    \item $D_{0.6}^- = \{(\theta_1, \theta_2, r_1) \in \Tore^2 \times \mathbb{R}, \theta_2 \in ]0, \frac{6}{10}[\}$
    \item $D_{0.6}^+ = \{(\theta_1, \theta_2, r_1) \in \Tore^2 \times \mathbb{R}, \theta_2 \in ]\frac{4}{10}, 1[\},$
\end{itemize}
we obtained parametrizations $w_\mu^{\pm}$ defined over
\begin{itemize}
    \item $\{(\theta_1, \theta_2, r_1) \in \Tore^2 \times \mathbb{R}, \theta_2 \in ]-\Theta, \frac{6}{10}[\}$ for the unstable manifold
    \item $\{(\theta_1, \theta_2, r_1) \in \Tore^2 \times \mathbb{R}, \theta_2 \in ]\frac{4}{10}, 1+\Theta[\}$ for the stable manifold,
\end{itemize}
for some $\Theta >0$, see the equations \eqref{eq:W^-A}-\eqref{eq:W^+A}. This will be of a great use in the forthcoming proof of graph-parametrizations of the invariant manifolds $W^\pm(C_{r_1}, \Fmu)$ of the invariant circles.

\begin{proof}[Proof of lemma \ref{lemma:circles}]
We apply lemma \ref{lemma:appB} of appendix \ref{sec:appB} to $\Fmu$ and the invariant annulus $\mathcal{A}.$ As a consequence, the $W^\pm(x, \Fmu),$ $x \in C_{r_1},$ $r_1 \in \mathbb{R}$, are the leaves of the characteristic foliation of the immersed coisotropic submanifold $W^\pm(\mathcal{A}, \Fmu).$ Furthermore, the manifold $W^\pm(C_{r_1}, \Fmu)$ is the disjoint union of $W^\pm(x, \Fmu)$ for $x \in C_{r_1}.$ This, together with the inclusions \eqref{eq:inclusions} of Proposition \ref{lemma:graph_A}, provide the inclusions \eqref{eq:inc_circ}.

\vskip2mm

We introduce the maps 
\beq
H_\mu^+:  \T  \times \ ]\frac{4}{10}, 1 + \Theta[ \ \times \R^2 \to \R
\qquad
H_\mu^- :  \T\times \ ]- \Theta, \frac{6}{10}[\ \times \R^2  \to  \R
\eeq
defined by
\beq
H_\mu^+(\theta_1,\theta_2,r_1,  r_2)= r_2 - w_\mu^+(\theta_1, \theta_2, r_1)
\qquad
H_\mu^- (\theta_1,\theta_2,r_1,  r_2) = r_2 - w_\mu^-(\theta_1, \theta_2, r_1)
\eeq
Then, $(H^\pm_\mu)^{-1}(\{0\}) = W_{0.6}^\pm(\mathcal{A}, \Fmu)$ and the orbits of the Hamiltonian flows are the $W^\pm(x, \Fmu),$ $x \in \mathcal{A}.$ Note that $H_0^+ = H_0^-$. We define
\begin{equation}
    \Phi_\mu^\pm = \Phi^{\theta_2 H_\mu^+} \circ \Phi^{- \theta_2 H_0}.
\end{equation}
$\Phi_\mu^\pm$ leaves the coordinate $\theta_2$ invariant and $\Phi_\mu^\pm \left(\cW^\pm (C_{r_1}, \Fzero) \right) = \cW^\pm(C_{r_1}, \Fmu).$ From Proposition \ref{lemma:graph_A}, Equation \eqref{eq:w_wtilde_A},
\begin{equation}
        \| H_\mu^\pm - H_0 \|_{\funCr{2}} = \| w_\mu^\pm - w_0 \|_{\funCr{2}} \leq c^{\nu(\mu)}.
\end{equation}
Now,
\begin{equation}
    \Phi_\mu^+ = \Phi^{\theta_2 H_0 + \theta_2(H_\mu^+ - H_0)} \circ \Phi^{- \theta_2 H_0} \text{ with }  \| \Phi^{\theta_2 H_0 + \theta_2 (H_\mu^+ - H_0)} \|_{\funCr{1}} \leq c^{\nu(\mu)},
\end{equation}
and the same holds with $\Phi_\mu^-.$ An application of lemma \ref{lemma:app2} concludes the proof of the first item and the estimates on $w^\pm_{r_1, \mu}$. The estimate on $\bw_{r_1, \mu}$ follows from a straightforward adaptation of the previous reasoning for the intermediate manifold $\Fmu(W_{\gamma}^-(C_{r_1}, \Fmu))$.
\end{proof}

\section{Homoclinic properties of the perturbed system}\label{sec:orbits}

In this section, we prove the existence of transverse homoclinic points for the invariant circles of $\Fmu$, and derive estimates for the eigenvalues and eigenvectors of the associated $2 \times 2$ splitting matrix. All along this section, we denote by $W^\pm(\cA,\Fmu)$ and $W^\pm(C_{r_1},\Fmu)$ the subsets of the respective invariant manifolds that are analytically parametrized on $\{ \frac{4}{10} \leq \theta_2 \leq \frac{6}{10} \}$. 

\subsection{Homoclinic annulus and transverse splitting for $\Fmu$}

Here, we apply the result of the previous sections to construct a parametrization of the homoclinic annulus
\begin{equation}
    \mathcal{H}_\mu := W^{+}(\mathcal{A}, \Fmu) \cap W^{-}(\mathcal{A}, \Fmu).
\end{equation}
The parametrization domain will lie in a neighborhood of $\{\theta_2 = \frac{1}{2}\}.$ The second and third items of the proposition will be used later on for deriving lower bounds of the splitting.

\begin{proposition}\label{prop:hom_annulus}
There exists $\sigma >0,$ $\Bar{\mu} >0,$ such that for all $\mu \in \ ]0, \bar \mu[,$ the following holds.
\begin{enumerate}
    \item $\mathcal{H}_\mu$ is a homoclinic annulus biasymptotic to $\mathcal{A}$ for $\Fmu.$ This $2$-dimensional annulus is analytically parametrized:
    \begin{equation}
        \mathcal{H}_\mu = \Bigl\{ (\theta_1, \theta_2, r_1, r_2) \in \mathbb{A}^2, \theta_2 = \Theta_2^\mu(\theta_1, r_1), r_2 = R_2^\mu(\theta_1,r_1) \Bigr\}.
    \end{equation}
    \item There exists $\bar a \in \, ]0,1[$ such that
    \begin{equation}
        \| \Theta_2^\mu - \frac{1}{2}\|_{\funCr{1}(\mathbb{A})} \leq \bar a^{\nu} \text{ and }  \| R_2^\mu - 2\|_{\funCr{1}(\mathbb{A})} \leq \bar a^{\nu} 
    \end{equation}
    \item For any $(\theta_1,  \theta_2, r_1) \in \Tore^2 \times \R,$ if $|\theta_2 - \frac{1}{2}| \leq \frac{1}{\nu},$
    \begin{equation}
        |\partial_{\theta_2}(w_{\mu}^+ - w_\mu^-)| \geq \mu \nu.
    \end{equation}
\end{enumerate}
\end{proposition}

\begin{proof}
In this proof, we write $\nu (\mu)= \nu$. We work on $\cD= D_{0.6}^+ \cap D_{0.6}^-$. Using the inclusions \eqref{eq:inclusions} of Proposition \ref{lemma:graph_A} and equation \eqref{eq:mufmu}, for any $0 \leq \mu \leq \bar \mu(\sigma),$ $W^-(\mathcal{A}, \Fmu)$ reads
\begin{equation}
     \Bigl\{ (\theta_1, \theta_2,r_1 - \mu f_1^{'}(\theta_1) (f_2^\mu)(\theta_2), \bw_{\mu}(\theta_1, \theta_2, r_1 + \mu f_1^{'}(\theta_1) f_2^{\mu}(\theta_2))- \mu f_1 (\theta_1) (f_2^{\mu})^{'}(\theta_2) ) \in \mathbb{A}^2, (\theta_1, \theta_2, r_1) \in \cD \Bigr\}.
\end{equation}
On $\cD$, $W^-(\mathcal{A}, \Fmu)$ is therefore graph-parametrized by
\begin{equation}
    w_\mu^- \colon \begin{array}{ccl}
        \cD &  \to & \mathbb{R} \\
        (\theta_1, \theta_2, r_1) & \mapsto & \bw_{\mu}(\theta_1, \theta_2, r_1 + \mu f_1^{'}(\theta_1) f_2^{\mu}(\theta_2)) - \mu f_1 (\theta_1) (f_2^\mu)^{'}(\theta_2). 
    \end{array}
\end{equation}
From Proposition \ref{lemma:graph_A}, $W^+(\mathcal{A}, \Fmu)$ is graph-parametrized by $w_\mu^+$. Note that looking for points in $\mathcal{H}_\mu$ amounts to solve  
\begin{equation}\label{eq:wmu+}
    w_{\mu}^+(\theta_1, \theta_2, r_1) = \bw_{\mu}(\theta_1, \theta_2, r_1 + \mu f_1^{'}(\theta_1) f_2^{\mu}(\theta_2)) - \mu f_1 (\theta_1) (f_2^\mu)^{'}(\theta_2)
\end{equation}
where $(\theta_1, \theta_2, r_1) \in \cD$.
\vskip2mm
Let us set
\begin{equation}
    \mathcal{E} \colon \begin{array}{ccl}
        \cD & \to & \mathbb{R} \\
        (\theta_1,\theta_2, r_1) & \mapsto & \bw_{\mu}(\theta_1, \theta_2, r_1 + \mu f_1^{'}(\theta_1) f_2^{\mu}(\theta_2)) - w_{\mu}^+(\theta_1, \theta_2, r_1).
    \end{array}
\end{equation}
By Proposition \ref{lemma:graph_A}, equation \eqref{eq:w_wtilde_A}, for any $a \in \, ]c , 1]$, for $\mu$ small enough
\begin{equation}\label{eq:Eps}
    \| \mathcal{E} \|_{\funCr{2}(\cD)} \leq a^{\nu}.
\end{equation}
The function $f_1$ does not vanish on $\Tore$. Therefore, setting
\begin{equation}
    E \colon \begin{array}{ccl}
        \cD &  \to & \mathbb{R} \\
        (\theta_1, \theta_2, r_1) & \mapsto & (f_2^\mu)^{'}(\theta_2) - \frac{1}{\mu f_1 (\theta_1)} \mathcal{E}(\theta_1, \theta_2, r_1) 
    \end{array}, 
\end{equation}
equation \eqref{eq:wmu+} gets rephrased as $E(\theta_1, \theta_2, r_1) = 0.$

From here, let us write $\Bar{\theta}_2 = \theta_2 - \frac{1}{2}$. On the one hand,
\begin{equation}\label{eq:ineq_cosnu}
    | \Bar{\theta}_2 | \leq \frac{1}{\nu} \Rightarrow \cos^\nu(\pi \Bar{\theta}_2) \geq 1 - \frac{\pi^2}{2 \nu} \; ,
\end{equation}
on the other hand,
\begin{equation}
    (f_2^\mu)^{''}(\Bar{\theta}_2) = - \nu \pi^{2} \cos^\nu{\pi \Bar{\theta}_2} + \nu (\nu -1) \pi^2 \sin^2{\pi \Bar{\theta}_2} \cos^{\nu -2}{\pi \Bar{\theta}_2}.
\end{equation}
It follows that for any $0 < \mu \leq \bar\mu(\sigma, a),$
\begin{equation}\label{eq:f1mu''}
    |\Bar{\theta}_2| \leq \frac{1}{\nu} \Rightarrow |(f_2^\mu)^{''}(\Bar{\theta}_2)| \geq 4 \pi \nu.
\end{equation}
From $(f_2^{\mu})^{'}(\frac{1}{2}) = 0$ and equation \eqref{eq:Eps},
\begin{equation}
    |E(\theta_1, \frac{1}{2}, r_1)| \leq 2 \pi \frac{a^{\nu}}{\mu}.
\end{equation}
By definition of $\nu$ , for any $a < \Bar{a} < 1,$ there exists $\sigma>0$ with
\begin{equation}\label{eq:absorb}
    (\frac{a}{\Bar{a}})^{\nu} = \smallO{\mu^2}.
\end{equation}
As a consequence, for $\mu$ small enough
\begin{equation}
    |E(\theta_1, \frac{1}{2}, r_1)| \leq \bar{a}^{\nu}.
\end{equation}
Furthermore, equation \eqref{eq:f1mu''} and Proposition \ref{lemma:graph_A} yield $|\partial_{\theta_2} E(\theta_1, \theta_2, r_1)| \geq \frac{\nu}{2}.$ 
We can apply the implicit function theorem: for $\mu$ small enough, there exists  a map
\begin{equation}
    \Theta_2^{\mu} \colon  \mathbb{A} \to [\frac{1}{2} - \frac{1}{\nu}, \frac{1}{2} + \frac{1}{\nu}],
\end{equation}
such that for any $(\theta_1, r_1) \in \mathbb{A},$
\begin{equation}
     E\Bigl(\theta_1, \Theta_2^\mu(\theta_1, r_1), r_1 \Bigr) = 0,
\end{equation}
and
\begin{equation}\label{eq:Theta1mu}
    \| \Theta_2^{\mu} - \frac{1}{2} \|_{\funCr{1}(\mathbb{A})} \leq \bar{a}^{\nu(\mu, \tilde \sigma)}.
\end{equation}
Let us set
\begin{equation}
    R^\mu_2 \colon \begin{array}{ccl}
        \mathbb{A} & \to & \mathbb{R}  \\
         (\theta_1, r_1) & \mapsto & w_\mu^-( \theta_1, r_1, \Theta_2^\mu(\theta_1, r_1))
    \end{array}.
\end{equation}
By enlarging a bit $\bar{a}$, Proposition \ref{lemma:graph_A}, Equation \eqref{eq:Theta1mu} and the mean value theorem yield
\begin{equation}
    \|R_2^\mu - 2 \|_{\funCr{1}(\mathbb{A})} \leq \bar a^{\nu}.
\end{equation}
for $\mu$ small enough.
The function $R_2^\mu$ being analytic, the first two items of the proposition are proved by setting 
$$
\mathcal{H}_\mu = (\Theta_2^\mu, R_2^\mu)(\mathbb{A}).
$$

Let us show the last item. From Proposition \ref{lemma:graph_A}, for $\mu$ small enough, on $\cD$:
\begin{equation}
    |\partial_{\theta_2} (w_{\mu}^+ - \bw_{\mu}) | \leq c^{\nu}.
\end{equation}
Taking the derivative of equation \eqref{eq:wmu+},
\begin{equation}
    \partial_{\theta_2} w_\mu^+ = \partial_{\theta_2} \bw_{\mu} + \mu f_1^{'} (f_2^\mu)^{'}  \partial_{r_2} \bw_{\mu} - \mu f_1 (f_2^\mu)^{''}.
\end{equation}
By enlarging a bit $\bar a$ and shrinking $\sigma$, Proposition \ref{lemma:graph_A} and Equation \eqref{eq:Theta1mu} yield for $\mu$ small enough
\begin{equation}
    | \mu (f_1)^{'} (f_2^\mu)^{'}  \partial_{r_2} \bw_{\mu} | \leq \bar a^{\nu}.
\end{equation}
The function $f_1$ is continuous and strictly positive on the compact $\T$. Using in addition equation \eqref{eq:f1mu''}, it comes at once
\begin{align}
    |\partial_{\theta_2}(w_\mu^+ - w_\mu^-)| &= |\partial_{\theta_2} \bw_{\mu} + \mu f_1^{'} (f_2^\mu)^{'}  \partial_{r_1} \bw_{\mu} - \mu f_1 (f_2^\mu)^{''} - \partial_{\theta_2} w_\mu^-|\\
    &\geq \mu f_1 |(f_2^\mu)^{''}| - \bar{a}^{\nu}\\
    &\geq \mu \nu
\end{align}
for $\mu >0$ small enough. This ends the proof.
\end{proof}


\subsection{Homoclinic orbits of invariant circles}\label{sec:hom_circ}

For any $r_1^0 \in \mathbb{R}$, we now look inside $\mathcal{H}_\mu$ for homoclinic points of the invariant circles $C_{r_1^0} \subset \mathcal{A}$. Since $\mathcal{H}_\mu$ is $2$-dimensional, this amounts to solve a $1$-dimensional problem.

\begin{proof}[Proof of Theorem \ref{prop:homoclinic}]
Let $r_1^0 \in \mathbb{R}$ and set $C = C_{r_1^0}.$ We look for homoclinic points of $C.$ Using the coordinates $(\theta_1, r_1)$ on $\mathcal{H}_\mu,$ let us compute the circles $C^\pm_\mu = W^\pm(C, \Fmu) \cap \mathcal{H}_\mu.$ From Section \ref{sec:graph_param_circles}, we recall the notation $O_{0.6}^+= \{ (\theta_1, \theta_2) \in \T \times ]0, \frac{6}{10}[ \}$ and $\cO = \{(\theta_1, \theta_2) \in \T \times ]\frac{4}{10}, \frac{6}{10}[ \}$. We consider, from Lemma \ref{lemma:circles}, the graph-parametrizations
\begin{equation}
    w^+_{r_1^0, \mu} \colon O_{0.6}^+ \to \mathbb{R}^2 \text{ and } \bw^-_{r_1^0, \mu} \colon \cO \to \mathbb{R}^2
\end{equation}
of $W^+(C, \Fmu)$ and $\mathcal{F}_0 (W^-_\gamma (C, \Fmu))$ respectively.
They are both close to the pendulum separatrix:
\begin{align}
\label{eq:w+mu_sep}
    w^+_{r_1^0, \mu}(\theta_1, \theta_2)&= ( r_1^0 + \rho_1^+(\theta_1, \theta_2, \mu), 2 \sin{\pi \theta_2} + \rho_2^+(\theta_1, \theta_2, \mu)), \qquad \theta_1 \in \T, \; \theta_2 \in \, ]0, \frac{6}{10}[\\
    \bw_{r_1^0, \mu} (\theta_1, \theta_2)&= ( r_1^0 + \brho_1(\theta_1, \theta_2, \mu), 2 \sin{\pi \theta_2} + \brho_2(\theta_1, \theta_2, \mu)),  \qquad \theta_1 \in \T, \; \theta_2 \in \, ]\frac{4}{10}, \frac{6}{10}[
\label{eq:w-tildemu_sep}
\end{align}
and there exists $a \in \, ]c, 1[$ and $\mu_0 >0$ such that for $\mu$ small enough
\begin{equation}\label{eq:rho_i_pm}
    \| \rho_i^+ \|_{\funCr{1}(O_{0.6}^+)} \leq a^{\nu} \text{ and }     \| \brho_i \|_{\funCr{1}(\cO)} \leq a^{\nu}, \; i= 1, 2.
\end{equation}
In what follows, we may increase a bit $c$ and reduce  $\sigma$ without explicitly spelling it. Thanks to equation \eqref{eq:w+mu_sep}, $(\theta_1, \theta_2, r_1, r_2) \in W^+(C, \Fmu)$ if and only if
\begin{equation}\label{eq:C+}
\left\{
\begin{array}{cl}
    r_1 =& r_1^0 + \rho_1^+(\theta_1, \theta_2, \mu) \\
    r_2 =& 2 \sin{\pi \theta_2} + \rho_2^+(\theta_1, \theta_2, \mu)  
\end{array}
\right. .
\end{equation}
Thanks to equation \eqref{eq:w-tildemu_sep} and the inclusion of Equation \eqref{eq:inc_circ}, 
$$(\theta_1, \theta_2, r_1, r_2) \in W^-(C, \Fmu) \subset \phi^{f^{\mu}} \circ \mathcal{F}_0(W^{-}_\gamma(C, \Fmu))$$
 if and only if
\begin{equation}\label{eq:C-}
\left\{
\begin{array}{cl}
    r_1 =& r_1^0 + \brho_1(\theta_1, \theta_2, \mu) - \mu (f_1)^{'} (\theta_1) f_2^\mu (\theta_2)  \\
    r_2 =& 2 \sin{\pi \theta_2} + \brho_2(\theta_1, \theta_2, \mu) - \mu f_1(\theta_1) (f_2^\mu)^{'}(\theta_2) 
\end{array}
\right. .
\end{equation}
We start by solving equation \eqref{eq:C+}. It is implicit in $\theta_1$:
\begin{equation}
\left\{
\begin{array}{cl}
    r_1 =& r_1^0 + \rho_1^+(\theta_1, \Theta_2^\mu(\theta_1, r_1),  \mu)\\
    r_2 =& 2 \sin{\pi \Theta_2^\mu(\theta_1, r_1)} + \rho_2^+(\theta_1,\Theta_2^\mu(\theta_1, r_1), \mu)
\end{array}
\right. .
\end{equation}
From equation \eqref{eq:rho_i_pm} and the implicit function theorem, there exists an analytic $r_1^+(\cdot, \mu) \colon \Tore \to \mathbb{R}$ such that
\begin{equation}
     | r_1^0 - r_1^+(\cdot, \mu) |_{\funCr{1}(O_{\gamma})} \leq a^{\nu}.
\end{equation}
The circle $C_{\mu}^+ = W^+(C, \Fmu) \cap \mathcal{H}_\mu$ is consequently parametrized by the free variable $\theta_1 \in \Tore$ through the following set of explicit equations:
\begin{equation}
\begin{array}{lll}
	\theta_2 = \Theta_2^\mu\left((\theta_1, r_1^+(\theta_1, \mu))\right)\\
	r_1 = r_1^+(\theta_1, \mu)\\
	r_2 = 2 \sin{\pi \Theta_2^\mu\left(\theta_1, r_1^+(\theta_1, \mu)\right)} + \rho_2^+\bigl(\Theta_2^\mu\left(\theta_1, r_1^+(\theta_1, \mu)\right)\bigr)
\end{array}.
\end{equation}
We achieve a similar procedure for the parametrization of the circle $C_{\mu}^- = W^-(C, \Fmu) \cap \mathcal{H}_\mu.$ Its equation is implicit in $\theta_1:$
\begin{equation}
    r_1 = r_1^0 + \brho_1( \theta_1, \Theta_2^\mu(\theta_1, r_1), \mu) - \mu f_1^{'}(\theta_1) f_2^\mu(\Theta_2^\mu(\theta_1, r_1)).
\end{equation}
From equation \eqref{eq:rho_i_pm} and the implicit function theorem, there exists an analytic $r_1^-(\cdot, \mu) \colon \Tore \to \mathbb{R}$ such that
\begin{equation}
    \| r_1^0 - \mu f_1^{'} - r_1^-(\cdot, \mu)  \|_{\funCr{1}(O_{\gamma})} \leq a^{\nu}.
\end{equation}
The circle $C_{\mu}^-$ is consequently parametrized by the free variable $\theta_1 \in \Tore$ through the following set of explicit equations:
\begin{equation}
\begin{array}{lll}
     \theta_2 = \Theta_2^\mu(\theta_1, r_1^-(\theta_1, \mu)) \\
     r_1 =  r_1^-(\theta_1, \mu) \\
     r_2 =  2 \sin{\pi \Theta_2^\mu(\theta_1, r_1^+(\theta_1, \mu))} + \brho_2(\theta_1, \Theta_2^\mu(\theta_1, r_1^-(\theta_1, \mu))) - \mu f_1 (\theta_1) (f_2^\mu)^{'}(\Theta_2^\mu(\theta_1, r_1^-(\theta_1, \mu)))
\end{array}
\end{equation}
Thus, the homoclinic points of $C$ are the points at which $r_1^- = r_1^+$ holds. Using the expression of $f_1$, their $\theta_1$ coordinates is given by
\begin{equation}\label{eq:hom_angles1}
    \mu \cos{2 \pi \theta_1}= e_2^-(\theta_1, \mu) - e_2^+(\theta_1, \mu).
\end{equation}
This has 2 solutions $\hat{\theta}_1$ and $\check{\theta}_1$ such that
\begin{equation}\label{eq:hom_angles2}
|     \hat{\theta}_1(\mu) - \frac{1}{4} | \leq  a^{\nu} \text{ and }  | \check{\theta}_1(\mu) - \frac{3}{4} | \leq  a^{\nu},
\end{equation}
The points $\hat{\xi}_{\mu}$ and $\check{\xi}_{\mu}$ are found by specifying the parametrization of $W^+(C, \Fmu)$ at $\theta_1 = \hat{\theta}_1(\mu)$ and $\theta_1 = \check{\theta}_1(\mu).$
\end{proof}


\subsection{Estimates for the splitting at homoclinic intersections}\label{sec:hom_int}

As a main consequence of the previous constructions, the invariant manifolds in a neighborhood of the homoclinic intersections satisfy the Graph Condition \ref{cond}. We can therefore derive bounds for the splitting matrix coefficents by gathering the estimates we computed all along this section. We emphasize that these estimates are uniform with respect to $r_1 \in \mathbb{R}.$

\begin{proposition}
There exists $a \in \, ]0, 1[$ such that for $\mu$ small enough, for any  $r_1 \in \mathbb{R},$ the following holds. Denoting by
\begin{equation}
    w_{r_1, \mu}^+ = (\varrho_1^+, \varrho_2^+) \text{ and }     w_{r_1, \mu}^- = (\varrho_1^-, \varrho_2^-)
\end{equation}
the graph-parametrisations of $W^\pm(C_{r_1}, \Fmu),$ for any $|\theta_1 - \tilde \theta_1| \leq \frac{1}{4}$ and $|\theta_2 - \frac{1}{2}| \leq \frac{1}{\nu}$, 
\begin{align}
\label{eq:splitting_varrho1}
    |\partial_{\theta_1}(\varrho_1^+ - \varrho_1^-)(\theta_1, \theta_2)| &\leq a^{\nu}\\
    |\partial_{\theta_1}(\varrho_2^+ - \varrho_2^-)(\theta_1, \theta_2)| &\geq  \mu\\
    |\partial_{\theta_2}(\varrho_1^+ - \varrho_1^-)(\theta_1, \theta_2)| &\geq  \mu \nu\\
    |\partial_{\theta_2}(\varrho_2^+ - \varrho_2^-)(\theta_1, \theta_2)| &\leq a^{\nu}
\label{eq:splitting_varrho4}
\end{align}
\end{proposition}

\begin{proof}
Using the explicit equations \eqref{eq:w+mu_sep}-\eqref{eq:w-tildemu_sep} and \eqref{eq:C-},
\begin{align}
    (\varrho_1^+ - \varrho_1^-)(\theta_1, \theta_2) &= \rho_1^+(\theta_1, \theta_2, \mu) - \brho_1(\theta_1, \theta_2, \mu) + \mu f_1^{'} (\theta_1) f_2^\mu(\theta_2)\\
    (\varrho_2^+ - \varrho_2^-)(\theta_1, \theta_2) &= \rho_2^+(\theta_1, \theta_2, \mu) - \brho_2(\theta_1, \theta_2, \mu) + \mu f_1 (\theta_1) (f_2^\mu)^{'}(\theta_2).
\end{align}
For $\sigma >0$ and $\mu_0>0$ small enough, equations \eqref{eq:splitting_varrho1}-\eqref{eq:splitting_varrho4} come from equation \eqref{eq:ineq_cosnu} and estimates \eqref{eq:rho_i_pm} on $\rho$ and $\brho.$
\end{proof}

We are now able to prove the theorem \ref{thm:splittingFmu}.

\begin{proof}[Proof of Theorem \ref{thm:splittingFmu}]
At a homoclinic point, the splitting matrix reads 
$$\begin{pmatrix}
    s_1(\mu) & o(\mu)\\
    o(\mu) & s_2(\mu)
\end{pmatrix},$$ with
\begin{equation}
 		|s_1(\mu)| \geq  \mu, \; 	|o(\mu)| \leq a^{\nu}, 		\;     |s_2(\mu)| \geq  \mu \nu.
\end{equation}
Thanks to some elementary analysis, the eigenvalues $\alpha_1$ and $\alpha_2$ verify
\begin{equation}
| \alpha_1(\mu) - s_1(\mu) | \leq a^{\nu} \text{ and } | \alpha_2(\mu) - s_2(\mu) | \leq a^{\nu}
\end{equation}
and the normalised eigenvectors $e_1$ and $e_2$ verify
\begin{equation}
\begin{array}{cc}
    e_1(\mu) = \begin{pmatrix}
        \gamma(\mu)\\
        1
    \end{pmatrix} &
    e_2(\mu) = \begin{pmatrix}
        1\\
        \zeta(\mu)
    \end{pmatrix}
\end{array}
\end{equation}
with $|\zeta|,$ $|\gamma| \leq a^{\nu}.$ This concludes the proof. 
\end{proof}

\section{The main two theorems}\label{sec:thms}

This section is devoted to the statements and proofs of the main two theorems of this work.

\subsection{Lower bounds for a near-integrable system on $\A^n$}

Here, we use our previous construction of the family $(\Fmu)_{\mu>0}$ of perturbations of the hyperbolic diffeomorphism $\Fzero$ on $\mathbb{A}^2$ to get a family $(\Psi_j)_{j \in \mathbb{N}}$ on $\mathbb{A}^n$, $n \geq 3$, such that for large $j$, $\Psi_j$ is a perturbation of $n$-coupled rotators. For this family $(\Psi_j)_j,$ we prove the existence of invariant $(n-1)$-tori, homoclinic transverse intersections of their stable and unstable manifolds and we give lower bounds on the splitting at these points.

\vskip2mm

Let $(p_j)_{j \geq 0}$ the ordered sequence of prime numbers and $j \geq n-3.$ We set 
$$N_j = p_{j - (n-3)} p_{j - (n-4)} \ldots p_{j}.$$
The sequence $(N_j)_j$ is made in order to construct periodic points of period $N_j$, and this choice will be made clear later, see Lemma \ref{lemma:6.2}. We introduce furthermore objects that we will use in the sequel.

\vskip2mm

Let us start by considering the first two factors of $\A^n = \A^2 \times \A^{n-2}$. We will use the rescaled pendulum
\begin{equation}
    P_j (\theta_2, r_2) = \frac{1}{2}r_2^2 + \frac{1}{N_j^2} \cos{2 \pi \theta_2}
\end{equation}
for our rescaled version of the hyperbolic pendulum. The upper part of the separatrix still admits an explicit equation:
\begin{equation}
    W(O, \Phi^{P_j}) = \Big\{ \big(\theta_2, \frac{2}{N_j} \sin{ \pi \theta_2}\big) \in \A, \theta_2 \in [0,1] \Big\}.
\end{equation}

We consider the diffeomorphism $\Fzero$ of the previous sections with its hyperbolic part being rescaled by a factor $\frac{1}{N_j^2}:$
\begin{equation}\label{eq:Fj}
    F_j = \Phi^{\frac{r_1^2}{2} + P_j},    
\end{equation}
and couple this rescaling of $\Fzero$ with $(n-2)$ rotators: 
\begin{equation}\label{eq:G}
    G = \Phi^{\frac{1}{2}(r_3^2 + \ldots + r_n^2)}.
\end{equation}

On the whole $\A^n$, for the Hamiltonian
\begin{equation}
    H_j \colon \begin{array}{ccl}
        \mathbb{A}^n & \to & \mathbb{R}   \\
        (\theta, r) & \mapsto& \frac{r_1^2}{2} + P_j(\theta_2, r_2) + \frac{1}{2}(r_3^2 + \dots + r_n^2) 
    \end{array},
\end{equation}
the $2(n-1)$ annulus $\mathcal{N} = \mathbb{A} \times  \{O\}  \times \mathbb{A}^{n-2} = \mathcal{A} \times \mathbb{A}^{n-2}$ is normally hyperbolic for $\Phi^{H_j}$. Its stable and unstable manifolds factorize:
\begin{equation}
    W^\pm(\mathcal{N}, \Phi^{H_j}) = \mathbb{A} \times W^{\pm}(O, \Phi^{P_j}) \times \mathbb{A}^{n-2}
\end{equation}
and the invariant $(n-1)$-tori 
\begin{equation}
\mathcal{T}_{r_1^0, \hat{r}^0} = \Big\{(\theta,r) \in \mathbb{A}^{n}, r_1 = r_1^0, (\theta_2, r_2)=O,  r_i = \hat{r}^0_i, 3 \leq i \leq n  \Big\} \subset \mathcal{N}, \qquad (r_1^0, \hat{r}^0) \in \R \times \R^{n-2},
\end{equation}
foliate $\mathcal{N}$. The stable and unstable manifolds of $\mathcal{T}_{r_1, \hat{r}}$ are
\begin{equation}
    W^\pm(\mathcal{T}_{r_1, \hat{r}}, \Phi^{H_j}) = (  \Tore \times \{ r_1 \} ) \times W^{\pm}(O, \Phi^{P_j}) \times  ( \Tore^{n-2} \times \{ \hat{r} \}).
\end{equation}

The following coupling lemma is proved in \cite[Lemma 2.1]{JPM2002}.

\begin{lemma}\label{lemma:6.1}
Let $m, m' \in \mathbb{N}$. Let $F \colon \mathbb{A}^m \to \mathbb{A}^m$ and $G \colon \mathbb{A}^{m'} \to \mathbb{A}^{m'}$ be two diffeomorphisms. Let $N \geq 2$ and $a \in \mathbb{A}^{m'}$ such that $G^N(a) = a.$ Let $f \in \func{\mathbb{A}^m}$ and $g \in \func{\mathbb{A}^{m'}}$ such that their Hamiltonian flows are complete.
If
\begin{equation}
    g(a) = 1, \; dg(a) = 0, \; \forall 1 \leq k \leq N-1, \; g(G^k(a)) = 0 \text{ and }  \; dg(G^k(a)) = 0,
\end{equation}
then by setting $\Psi = \Phi^{f \otimes g} \circ (F \times G),$
\begin{equation}\label{eq:coupling}
    \forall x \in \mathbb{A}^m, \Psi^N(x,a) = (\Phi^f \circ F^N(x), a).
\end{equation}
\end{lemma}

In other words, the following diagram commutes:
\begin{equation}
\begin{tikzcd}
 \mathbb{A}^m \times \{a\}\arrow{r}{\Phi^f \circ F^N} \arrow[d, hook] & \mathbb{A}^m \times \{a\} \arrow[d, hook] \\%
 \mathbb{A}^m \times \mathbb{A}^{m'}\arrow{r}{\Psi^N}& \mathbb{A}^m \times \mathbb{A}^{m'}
\end{tikzcd}.
\end{equation}

In order to extend to $\A^n$ our perturbed system $(\Fmu)_{\mu>0}$ on $\mathbb{A}^2$, we consider
\begin{equation}\label{eq:fj}
   f_j \colon
    \begin{array}{ccl}
    \T^2 & \to & \mathbb{R}\\
    (\theta_1, \theta_2) & \mapsto    & \mu_j f_1(\theta_1) f_2^{N_j \mu_j}(\theta_2)
    \end{array} \text{ where } \mu_j = \frac{1}{N_j^4}e^{-8 \pi \sigma (n-2) p_j}.
\end{equation}
Observe that $f_j$ is a rescaling of $f^{\mu}$, see the definition \eqref{eq:f^mu}.

\vskip2mm

We are in a position to introduce the final object. The diffeomorphism with which we obtain lower bounds for the splitting of stable and unstable manifolds at homoclinic transverse intersections is of the form
\begin{equation}\label{eq:psij}
    \Psi_j = \Phi^{f_j \otimes g_j}(F_j \times G),
\end{equation}
with $F_j$, $G$ and $f_j$ respectively defined in Equations \eqref{eq:Fj}, \eqref{eq:G} and \eqref{eq:fj}. The function $g_j$ is chosen such that the coupling lemma \ref{lemma:6.1} applies at some point $a^j.$ For now, set 
\begin{equation}
    g_j \colon \A^{n-2} \to \R \colon (\theta_3, \ldots, \theta_n) \mapsto \Pi_{i=3}^n \left( \frac{1}{p_{j - (n-i)}}\sum\limits_{l=0}^{p_{j-(n-i)}-1}\cos(2 \pi l \theta_i) \right)^2
\end{equation}
and
\begin{equation}
    a^j = (0_{\T^{n-2}}, \hat{r}^{j}) \in \mathbb{A}^{n-2}, \; \hat{r}^j = (\frac{1}{p_{j-(n-3)}}, \ldots, \frac{1}{p_j}).
\end{equation}

\vskip2mm

We focus on the first two factors of $\A^n$. It is therefore convenient to set
\begin{equation}\label{eq:phij}
    \varphi_j = \Phi^{f_j} \circ F_j^{N_j} \colon \mathbb{A}^2 \to \mathbb{A}^2.
\end{equation}

By construction,  on the $(n-3)$ last factors of $\A^n$,  $a_j$ is of period $N_j$ for the diffeomorphism~$\Psi_j$.
\begin{lemma}\label{lemma:6.2} For all $x\in\A^2$:
    \begin{equation}
      \Psi_j^{N_j}(x, a^j) = (\varphi_j(x), a^j).
    \end{equation}
Consequently, $\mathbb{A}^2 \times \{a^j \}$ is invariant by the map $\Psi_j^{N_j}.$
\end{lemma}

\begin{proof}
We verify that $g_j(a^j)= 1$ and $dg_j(a^j) = 0$. We further compute
\begin{equation}
  \forall k \in [\![ 0,  N_j ] \!], \;  G^k(a^j) = \bigl( (\frac{k}{p_{j- (n-3)}}, \ldots, \frac{k}{p_j}), \hat{r}^j \bigr) \in \mathbb{A}^{n-2},
\end{equation}
and
\begin{equation}
\forall k \in [\![1, N_j-1 ]\!], \;    g_j(G^k(a^j))=0  \; \text{ and }  dg_j(G^k(a^j))=0.
\end{equation}
We conclude by applying Lemma \ref{lemma:6.1}.
\end{proof}

Thanks to the choice of $f_2^{\mu}$, $\mathcal{N}$ is invariant and normally hyperbolic for $\Psi_j$ and $\Phi^{H_j}$ coincides with $\Psi_j$ on $\mathcal{N}.$ Identifying $\mathbb{A}^{n-1}$ with $\mathcal{N},$
\begin{equation}
    \Psi_j \colon \begin{array}{ccc}
        \mathcal{N} & \to & \mathcal{N}  \\
        (\theta_1, r_1, \theta_3, r_3, \ldots, \theta_n, r_n) & \mapsto & (\theta_1 + r_1, r_1, \theta_3 + r_3, r_3, \ldots, \theta_n + r_n, r_n) 
    \end{array}
\end{equation}
and $\Psi_j$ leaves therefore every $(n-1)$-dimensional torus $\mathcal{T}_{r_1, \hat{r}} \subset \mathcal{N}$ invariant.

\vskip2mm

The following two lemmas explain the relevance of the quantity $N_j$ and the map $\varphi_j \colon \mathbb{A}^2 \to \mathbb{A}^2$ in the study of the dynamical properties of $\Psi_j.$
\begin{lemma}\label{lemma:6.3}
\begin{enumerate}
\item $\mathcal{A}$ is invariant and normally hyperbolic for $\varphi_j.$
\item For any $r_1 \in \mathbb{R},$ $C_{r_1}$ is invariant by $\varphi_j$:
\begin{equation}
    \varphi_j \colon \begin{array}{ccl}
        C_{r_1} & \to & C_{r_1}  \\
        \theta_1 & \mapsto & \theta_1 + N_j r_1
    \end{array}.
\end{equation}
\item For any $r_1 \in \mathbb{R},$ for any $\hat{r}^j \in \mathbb{R}^{n-2},$
\begin{equation}
    W^\pm (\mathcal{T}_{r_1, \hat{r}^j}, \Psi_j) \cap \Big( \mathbb{A}^2 \times \{a^j \} \Big) = W^\pm(C_{r_1}, \varphi_j).
\end{equation}
\end{enumerate}
\end{lemma}

\begin{proof}
The first two points follow from the definition \eqref{eq:phij} of $\varphi_j$. The proof of the third item relies on the equality $W^\pm (\mathcal{T}_{r_1, \hat{r}^j}, \Psi_j) =W^\pm (\mathcal{T}_{r_1, \hat{r}^j}, \Psi_j^{N_j})$ and Lemma \ref{lemma:6.2}.
\end{proof}

Now, the two families $(\varphi_j)_{j \in \mathbb{N}}$ and $(\Fmu)_{\mu >0}$ of diffeomorphisms on $\mathbb{A}^2$ are conjugated by a plain rescaling.

\begin{lemma}\label{lemma:conj}
For any $\lambda \in \mathbb{R}^*,$ we set $\sigma_{\lambda} \colon \begin{array}{ccl}
    \mathbb{A}^2 & \to & \mathbb{A}^2  \\
    (\theta,r) & \mapsto &(\theta, \lambda r) 
\end{array}.$ Then for any $j \geq n-3,$
\begin{equation}
    \varphi_j = (\sigma_{N_j})^{-1} \circ \mathcal{F}_{N_j \mu_j} \circ \sigma_{N_j}.
\end{equation}
\end{lemma}

\begin{proof}
$\sigma_\lambda$ is conformal symplectic, so for any Hamiltonian $H,$
\begin{equation}
    \Phi^{H \circ \sigma_\lambda} = \sigma_\lambda^{-1} \circ \Phi^{\lambda H} \circ \sigma_\lambda.
\end{equation}
In a notation manner consistent with Section \ref{sec:system}, let us set $\cP_j(\theta_1, \theta_2, r_1, r_2) = \frac{r_1^2}{2} + P_j(\theta_2, r_2)$. Noticing that $\cP \circ \sigma_{N_j} = N_j^2 \cP_j$, where $\cP$ has been defined in Equation \eqref{eq:P}, and renormalizing by $N_j:$
\begin{equation}
    \Phi^{N_j \cP_j} = \sigma_{N_j}^{-1} \circ \Phi^{\cP} \circ \sigma_{N_j}.
\end{equation}
Also, since $f^j \circ \sigma_{N_j} = f^j,$
\begin{equation}
    \Phi^{f^j} = \sigma_{N_j}^{-1} \circ (\Phi^{N_j f^j}) \circ \sigma_{N_j}.
\end{equation}
So using that $f^{N_j \mu_j} = N_j f_j$,
\begin{align}
   \sigma_{N_j}^{-1} \circ \mathcal{F}_{N_j \mu_j} \circ \sigma_{N_j} &= \sigma_{N_j}^{-1} \circ \Phi^{N_j f^j} \circ \Phi^{\cP} \circ \sigma_{N_j}\\
   &= \Phi^{f^j} \circ \Phi^{N_j {\cP}_j}
\end{align}
which proves our claim.
\end{proof}

We are now ready to state and prove lower bounds for the splitting of $\Psi_j.$ 

\begin{proposition}\label{prop:everything}
There exists $j_0 \in \mathbb{N}$ such that for any $j \geq j_0$ and $r_1 \in \mathbb{R}$:
\begin{enumerate}
    \item the Graph Condition of section \ref{cond} is satisfied by $W^\pm(\mathcal{T}_{r_1, \hat{r}^j}, \Psi_j)$ in angle-action coordinates,
    \item for $\Psi_j$, the invariant circle $\mathcal{T}_{r_1, \hat{r}^j}$ has $2$ transverse homoclinic points
    \begin{equation}\label{eq:homo_eq}
        \hat{\eta}_j = (\sigma_{N_j}^{-1}(\hat{\xi}_{N_j r_1, N_j \mu_j}), a^j) \text{ and } \check{\eta}_j = (\sigma_{N_j}^{-1}(\check{\xi}_{N_j r_1, N_j \mu_j}), a^j),
    \end{equation}
    where $\hat{\xi}$ and $\check{\xi}$ are defined by the theorem \ref{prop:homoclinic},
    \item the splitting matrix of the manifolds $W^\pm(\mathcal{T}_{r_1, \hat{r}^j}, \Psi_j)$ at $\hat{\eta}_j$ is
    \begin{equation}
        \begin{pmatrix}
            S_j & 0 \\
            0 & \hat{S}_j
        \end{pmatrix}
    \end{equation}
    with $S_j = \frac{1}{N_j} \mathfrak{S}(\hat{\xi}_{N_j r_1, N_j \mu_j}, \mathcal{F}_{N_j \mu_j})$ and $\hat{S}_j \in \operatorname{Sym}_{n-2}(\mathbb{R})$,
    \item the eigenaxes $d_1^j$ and $d_2^j$ of the splitting matrix $\begin{pmatrix}
            S_j & 0 \\
            0 & \hat{S}_j
        \end{pmatrix}$ in the plane $(\theta_1, \theta_2)$ converge to the $\theta_1$ and $\theta_2$ axes respectively. The corresponding eigenvalues $(\alpha_1^j, \alpha_2^j)$ satisfy
    \begin{equation}
       | \alpha_1^j| \geq \mu_j  \text{ and }  | \alpha_2^j | \geq \mu_j \nu(\mu_j, \sigma),
    \end{equation}
    \item third and fourth items also hold for the second family $\check{\eta}$ of homoclinic points.
\end{enumerate}
\end{proposition}

\begin{proof}
Since $\mathcal{N}$ is normally hyperbolic for $\Psi_j,$ techniques of the section \ref{sec:graph_param} apply to prove the first item.
\vskip2mm
We will look for homoclinic points in $\A^2 \times \{ a^j \}$. From Lemma \ref{lemma:6.3}, our study of $W^\pm(\mathcal{T}_{r_1, \hat{r}^j}, \Psi_j)$ amounts to look at $W^\pm (C_{r_1}, \varphi_j)$. Using the conjugacy of Lemma \ref{lemma:conj},
\begin{equation}
    W^\pm (C_{r_1}, \varphi_j) = \sigma_{N_j}^{-1} \left( W^\pm(C_{N_j r_1}, \mathcal{F}_{N_j \mu_j})\right).
\end{equation}
From Lemma \ref{lemma:circles}, $W^\pm (C_{r_1}, \varphi_j)$ is analytically graph-parametrized by
\begin{equation}\label{eq:param_Phi_j}
\begin{array}{ccl}
O_{0.6}^\pm & \to & \mathbb{R}^2\\
(\theta_1, \theta_2) & \mapsto & \frac{1}{N_j} w_{N_j r_1, N_j \mu_j}^\pm(\theta_1, \theta_2)
\end{array}.
\end{equation}
By Theorem \ref{prop:homoclinic}, $C_{r_1} \subset \A^2$ has two homoclinic points for $\varphi_j$:
\begin{equation}
    \sigma_{N_j}^{-1}(\hat{\xi}_{N_j r_1, N_j \mu_j}) \text{ and } \sigma_{N_j}^{-1}(\check{\xi}_{N_j r_1, N_j \mu_j})
\end{equation}
and the splitting matrix of $\varphi_j$ at these two points is
\begin{equation}
    \frac{1}{N_j} \mathfrak{S}(\hat{\xi}_{N_j r_1, N_j \mu_j}, \mathcal{F}_{N_j \mu_j})  \text{ and } \frac{1}{N_j} \mathfrak{S}(\check{\xi}_{N_j r_1, N_j \mu_j}, \mathcal{F}_{N_j \mu_j}).
\end{equation}
Therefore, $\mathcal{T}_{r_1, \hat{r}^j} \subset \A^n$ has two homoclinic points for $\Psi_j$ and they are given by Equation \eqref{eq:homo_eq}.
\vskip2mm
The third item is obtained out of Equation \eqref{eq:param_Phi_j}. The fourth item follows from the third one and Theorem \ref{thm:splittingFmu}.
\end{proof}
In order to show the main theorems in the next section, one last inequality controlling the perturbation $\Psi$ is required. For any $\varrho >0$, we denote by $U_\varrho$ a complex neighorhood of $\A^n$ of width~$\varrho$.

\begin{lemma}\label{lemma:6.4}
There exists $j_0 \in \mathbb{N}$ and $C>0$ such that for any $j \geq j_0,$
\begin{equation}
    \| \Psi_j - \Phi^{\frac{|r|^2}{2}}\|_{\funCr{2}(U_{\frac{\sigma}{6}})} \leq \frac{C}{N_j^2}.
\end{equation}
\end{lemma}

\begin{proof}
Let $d$ be the product distance on $\mathbb{C}^p,$ $O \subset \mathbb{C}^p$ an open subset, $\delta >0$ and $U \subset O$ such that $d(U, \mathbb{C}^p \setminus O) \geq 2 \delta.$ Let $U \subset U^{'} \subset \mathbb{C}^p$ such that $d(U^{'}, \mathbb{C}^p \setminus O) \geq \delta.$ Let $X, Y$ two holomorph vector fields on $O$ such that $\|X\|_{\funCr{0}(O)},$ $\|Y\|_{\funCr{0}(O)}< \delta.$ Then, the flows of $X$ and $Y$ are well defined from $[0,1] \times U \to U^{'}$ and denoting $\Phi_X,$ $\Phi_Y$ the time-one flows, for any $z \in U,$
\begin{equation}
    \| \Phi_X(z) - \Phi_Y(z) \| \leq \| X-Y\|_{\funCr{0}(O)} + \min(\text{Lip}_{U^{'}} X, \text{Lip}_{U^{'}} Y) \int_0^1 \| \Phi_X(s,z) - \Phi_Y(s,z) \| \text{d}s.
\end{equation}
Gronwall inequality gives
\begin{equation}\label{eq:gronwall}
    \| \Phi_X(z) - \Phi_Y(z) \| \leq \| X-Y\|_{\funCr{0}(O)}e^{ \min(\text{Lip}_{U^{'}} X, \text{Lip}_{U^{'}} Y)}.
\end{equation}
Cauchy estimates deliver in turn the existence of $c_0 >0$ with
\begin{equation}\label{eq:gronwall_cauchy}
    \| \Phi_X(z) - \Phi_Y(z) \| \leq \| X-Y\|_{\funCr{0}(O)}e^{ c_0 \min(\| X \|_{\funCr{0}(O)}, \| Y \|_{\funCr{0}(O)})}.    
\end{equation}
In the sequel, we use the inequalities \eqref{eq:gronwall} and \eqref{eq:gronwall_cauchy} to prove the present lemma. Setting $\varrho = \frac{\sigma}{6},$ for any $j \geq n-3$,
\begin{align}
    \| \Psi_j - \Phi^{\frac{|r|^2}{2}}\|_{\funCr{0}(U_{\varrho})} &= \| (\Phi^{f_j \otimes g_j} - \Id) \circ \Phi^{H_j} + \Phi^{H_j} - \Phi^{\frac{|r|^2}{2}} \|_{\funCr{0}(U_{\varrho})}\\
    &\leq \| \Phi^{f_j \otimes g_j} - \Id \|_{\funCr{0}(\Phi^{H_j}(U_{\varrho}))} + \| \Phi^{H_j} - \Phi^{\frac{|r|^2}{2}} \|_{\funCr{0}(U_{\varrho})}.
\end{align}
One checks in a direct way: $\| X^{H_j}- X^{\frac{|r|^2}{2}}\|_{\funCr{0}(U_{\sigma})} \leq \frac{2 \pi e^{2 \pi \sigma}}{ N_j^2}$ and \mbox{$\text{Lip}_{\mathbb{C}^p}X^{\frac{|r|^2}{2}}=1.$} Applying Equation \eqref{eq:gronwall} to $\mathcal{U} = U_{\varrho}$ and $O = U_{3 \varrho}$:
\begin{equation}\label{eq:H_j-harm}
    \| \Phi^{H_j}- \Phi^{\frac{|r|^2}{2}} \|_{\funCr{0}(U_{\varrho})} \leq \frac{2 \pi e^{1 + 2 \pi \sigma}}{N_j^2}.
\end{equation}
Since $\| f_j \otimes g_j \|_{\funCr{0}(U_\sigma)} \leq \frac{1}{N_j^2},$ a consequence of Cauchy estimates is the existence of $C_1 >0$ such that for any $j$, $\|X^{f_j \otimes g_j}\|_{\funCr{0}(U_{5 \varrho})} \leq \frac{C_1}{N_j^2}.$ For any $j$ large enough, $\Phi^{H_j}(U_{\varrho}) \subset U_{3 \varrho}.$ So by Equation \eqref{eq:gronwall_cauchy} with $O = U_{5 \varrho}$ and $\mathcal{U} = U_{3 \varrho},$ there exists $C_2 >0$ such that for any $j$ large enough,
\begin{equation}\label{eq:S_j-Id}
    \| \Phi^{f_j \otimes g_j} - \Id \|_{\funCr{0}(U_{5 \varrho})} \leq \frac{C_2}{N_j^2}.
\end{equation}
The conclusion follows from the estimates \eqref{eq:H_j-harm} and \eqref{eq:S_j-Id}.
\end{proof}

\subsection{Proofs of the main theorems: discrete and continuous cases}

\begin{proof}[Proof of the theorem \ref{thm:discrete}]

For $j_0$ large enough, the theorem of Prime Numbers gives $p_{j-(n-3)} \geq \frac{1}{2}p_j$ and thus $p_j \leq 2 N_j^{\frac{1}{n-2}}.$ By Lemma \ref{lemma:6.4}, $N_j \leq (\frac{c}{\epsilon_j})^{\frac{1}{2}}$ and so $p_j \leq 2 c^{\frac{1}{2(n-2)}} (\frac{1}{\epsilon_j})^{\frac{1}{2(n-2)}}.$ For $\bar \kappa > 17 \pi c^{\frac{1}{2(n-2)}}\sigma (n-2)$ and $j$ large enough, by definition of $\mu_j,$
\begin{equation}
    \mu_j = \frac{1}{N_j^4}e^{-8 \pi \sigma (n-2) p_j} \geq \exp (-\bar \kappa (\frac{1}{\epsilon_j})^{\frac{1}{2(n-2)}}).
\end{equation}
Now, for $\kappa > \bar \kappa$ and $j \geq j_0$ large enough, we obtain thanks to the fourth item of proposition \ref{prop:everything}
\begin{equation}
    |\alpha_1^j|, | \alpha_2^j | \geq \exp(-\kappa (\frac{1}{\epsilon_j})^{\frac{1}{2(n-2)}}).
\end{equation}
The rest of the proposition \ref{prop:everything} ends the proof of the theorem.
\end{proof}

Let $d$ be the supremum distance on $\mathbb{C}^n.$ For $\rho >0,$ we set $V_\rho = \{z \in \mathbb{C}^n/\mathbb{Z}^n, d(z, \Tore^n) < \rho \}.$ For $R >0$, we set $D = \{x \in \mathbb{R}^n, \| x \| < R \}.$ We then write $W_\rho = \{ z \in \mathbb{C}^n, d(z, D) < \rho \}$ and $U_\rho = V_\rho \times W_\rho.$

\begin{proof}[Proof of the theorem \ref{thm:cont}]
We use the interpolation techniques of \cite{Kuksin1994}. In particular, we will apply the following suspension result.
\begin{theorem}[\cite{Kuksin1994}, section 1]\label{thm:kuksin}
For $j \in \mathbb{N}$, let $\mathfrak{F}_j \colon \Tore^n \times D \to \mathbb{A}^n$ be an exact symplectic diffeomorphism that admits an analytic extension over $U_\varrho,$ where $\varrho >0$ does not depend on $j$. We set $\epsilon_j = \|F_j - \Phi^{\frac{|r|^2}{2}} \|_{\funCr{0}(U_\varrho)}.$ We assume $\epsilon_j \underset{j \to \infty}{\to} 0.$

Then, there exists $C>0$ and $j_0 \in \mathbb{N}$ such that for any $j \geq j_0,$ there exists a non-autonomous real analytic Hamiltonian $\mathcal{H}_j \colon \Tore^n \times \Tore \to \mathbb{R}$ with a periodic time-dependency verifying the following:
\begin{itemize}
    \item $\Phi^{\mathcal{H}_j}$ is well-defined on $\Tore^n \times D$ and there, $\Phi^{\mathcal{H}_j} = \mathfrak{F}_j,$
    \item there exists $\rho \in ]0, \varrho[$ such that for every $j \geq j_0,$ $\mathcal{H}_j$ is analytic on $\bar U_\rho = V_\rho(\Tore^{n+1}) \times W_\rho(D)$ and
    \begin{equation}\label{eq:kuksin}
        \left\| \mathcal{H}_j - \frac{|r|^2}{2} \right\|_{\funCr{0}(\bar U_\rho)} \leq C \epsilon_j.
    \end{equation}
\end{itemize}
\end{theorem}

We set $\mathfrak{F}_j = \Psi_j {}_{|\Tore^n \times D}$. $\mathfrak{F}_j$ is the composition of Hamiltonian flows at time $1$ and close to an exact symplectic diffeomorphism. It is therefore exact itself: for the Liouville form $\theta$ on $\mathbb{A}^n,$ there exists a generating function $\mathcal{S}_j$ such that
\begin{equation}
    \mathfrak{F}_j^* \theta - \theta = d \mathcal{S}_j.
\end{equation}
The diffeomorphism $\mathfrak{F}_j$ extends analytically to $U_\rho$ with the same estimate as the one given by Lemma \ref{lemma:6.4}. By the theorem \ref{thm:kuksin}, there exists $\mathcal{H}_j \colon \bar U_\rho \to \mathbb{C}$ verifying the inequality \eqref{eq:kuksin}. We transform the non-autonomous Hamiltonian $\mathcal{H}_j$ into an autonomous one by considering 
$$h_j(\theta, r, \theta_{n+1}) = \mathcal{H}_j(\theta, r, \theta_{n+1}) + r_{n+1}.$$
 The section $h_j^{-1}(\{e\}) \cap \{ \theta_{n+1} = 0 \}$ is symplectic, transverse to $\Phi^{h_j}$ and admits $(\theta,r)$ as coordinate system. The resulting Poincaré map equals $\Psi_j$ and this ends the proof of the theorem.
\end{proof}

\begin{appendix}
\section{Graph-parametrizations and smooth diffeomorphisms}\label{sec:appA}

In this appendix, we give lemmas to obtain graph-parametrizations of submanifolds of $\A^2$ under small changes of coordinates or composition with $\Phi^{f^\mu}$, using that $\Phi^{f^\mu}$ is a diffeomorphism close to the identity. These lemmas are used all along Section \ref{sec:graph_param}.
\vskip2mm
This first lemma switches the parametrisation of $W^-_{\tilde \delta}(\mathcal{A}, \Fmu)$ from the Moser coordinates $(\theta_1, r_1, s, u)$ to the time-energy coordinates $(\theta_1, r_1, \tau, e)$ in a neighborhood of the annulus $\mathcal{A}$. 

\begin{lemma}\label{lemma:app9}
Let $\frac{\tilde \delta}{2} > \rho >0.$ There exists $\mu_\star >0$ and $c_\star \in ]0,1[$ such that for any $\mu \in [0, \mu_\star],$
\begin{equation}
    \mathcal{V}_\mu^- := W^-_{\tilde \delta}(\mathcal{A}, \Fmu) \cap S_0
\end{equation}
is analytically graph-parametrized in the coordinates $(\theta_1, r_1, \tau)$ by $v_\mu \colon \mathbb{A} \times ]-m_0 + \rho, -\rho[ \to \mathbb{R}$. Furthermore,
\begin{equation}\label{eq:Vmu_graph}
    \| v_\mu \|_{\funCr{2}} \leq c_\star^{\nu(\mu, \sigma)}.
\end{equation}
\end{lemma}

\begin{proof}
By Proposition \ref{prop:complex_param}, there exists $\tilde \delta$ and $\tilde \mu >0$ such that for any $0 \leq \mu \leq \tilde \mu$,  $\mathcal{V}_\mu^-$ is parametrized by an analytic \mbox{$v^\star_\mu \colon X_{\tilde \delta}^- \to \mathbb{R}$}. In coordinates $(\theta_1, r_1, s, u)$, $\mathcal{V}_0^-$ is graph-parametrized by the zero function on $X_{\tilde \delta}^-$. Therefore, from Cauchy formula and Eq. \eqref{eq:prop_sec4}, there exists $c \in ]0,1[$ such that
\begin{equation}\label{eq:vmuC2}
\forall \mu \in ]0, \tilde \mu], \; \|v^\star_\mu \|_{\funCr{2}(X_{\tilde \delta}^-)} \leq c^{\nu(\mu, \sigma)}.
\end{equation}
The rest of the proof is devoted to obtain a parametrization of $\mathcal{V}_\mu^-$ in the coordinates $(\theta_1, r_1, \tau, e)$.

\vskip2mm

Let $\phi \colon \mathbb{A} \times S_0 \to  \mathbb{A} \times S_0 $ the diffeomorphism transforming the coordinates $(\theta_1, r_1, s, u)$ into $(\theta_1, r_1, \tau, e)$. We set
$$ \Pi_1 \colon \mathbb{A} \times S_0 \to X_{\tilde \delta}^-$$ 
the canonical projection over $X_{\tilde \delta}^-$ and
$$ 
\psi \colon \begin{array}{ccl} X_{\tilde \delta}^- & \to & X_{\tilde \delta}^-\\ x & \mapsto & \Pi_1 \circ \phi(x, v_\mu^\star(x)) \end{array}.$$
By Eq. \eqref{eq:vmuC2} and the Faa-Di-Bruno formula, there exists $C_1 >0$ such that 
\begin{equation}\label{eq:psidC2}
\forall 0 \leq \mu \leq \mu_\star, \; \| \psi - \Id \|_{\funCr{2}(X_{\tilde \delta}^-)} \leq C_1 c^{\nu(\mu, \sigma)}.
\end{equation}

Let us set $\delta = \tilde \delta - \rho$ and prove that $\psi \colon X_\delta \to X_\delta$ is an analytic diffeomorphism. Let $\omega \in X_\delta$ and $x \in B(\omega, \frac{\rho}{2}) \subset X_{\tilde \delta}$. We set $T_\omega (x) = \omega - \psi(x) + x$. By Eq. \eqref{eq:psidC2}, for any $\mu$ small enough,    
$$ 
\| T_\omega(x) - \omega \|  = \| \psi(x) - x \| \leq \frac{\rho}{2}
$$
and $T_\omega(x) \in B(\omega, \frac{\rho}{2})$. In addition, $\| D T_\omega \| \leq \demi$ and so $T_\omega$ is a contraction on $B(\omega, \frac{\rho}{2})$. It has a unique fixed point $\gamma(\omega)$ and therefore, $\psi$ is locally invertible. This inverse is global, because if $z \in X_\delta$ is such that $\psi(z) = \omega$, then $\| z- \omega\| \leq \frac{\rho}{2}$ and so holds $z = \gamma(\omega)$.
\vskip2mm
Since $\| D \psi - \Id \|_{\funCr{0}(X_\delta)} \leq \demi$ for $\mu$ small enough, $\psi^{-1} \colon X_\delta \to X_\delta$ is continuous, and then analytic by standard arguments.
\vskip2mm
Now, we introduce $\mathscr{S}_{\tilde \delta} = \{ s \in \mathbb{R}, | s | <\tilde \delta \}$ so that $\mathbb{A} \times S_0 = X_{\tilde \delta}^- \times \mathscr{S}_{\tilde \delta}$. We denote by
$$ \Pi_2 \colon \mathbb{A} \times S_0 \to \mathscr{S}_{\tilde \delta}$$
the canonical projection over $\mathscr{S}_{\tilde \delta}.$ The map
$$ v_\mu \colon \begin{array}{ccc} X_{\tilde \delta} &\to & \mathscr{S}_{\tilde \delta}\\ x & \mapsto & \Pi_2 \circ \phi ( \psi^{-1}(x), v_\mu^\star \circ \psi^{-1}(x) )	 \end{array} $$
is analytic and parametrizes $\phi( \mathcal{V}_\mu^-)$.
\vskip2mm
The last step proves the estimate \eqref{eq:Vmu_graph}. From equation \eqref{eq:psidC2}, usual calculus gives estimates on $\psi^{-1}$: there exists $C_2 >0$ such that
\begin{equation}\
\forall \mu \in [0, \mu_\star], \; \| \psi^{-1} - \Id \|_{\funCr{2}(X_{\tilde \delta}^-)} \leq C_2 c^{\nu(\mu, \sigma)}.
\end{equation}
Since $\Pi_2 \circ \phi ( \cdot, v_0) = 0$, the estimate \eqref{eq:Vmu_graph} follows from Eq. \eqref{eq:vmuC2} and one more use of the Faa-Di-Bruno formula.
\end{proof}

A straightforward adaptation of this last proof gives the following lemma, delivering a parametrisation of $W^-(\mathcal{A}, \Fmu)$ in coordinates 
$(\theta_1, r_1, \theta_2, r_2)$ in a neighborhood of $\mathcal{A}$. It is used in the proof of Proposition \ref{lemma:graph_A}.

\begin{lemma}\label{lemma:app_angular}
Let $\frac{\tilde \delta}{2} > \rho >0.$ There exists $\mu_\star >0$ and $c \in ]0,1[$ such that for any $\mu \in [0, \mu_\star],$  $W^-(\mathcal{A}, \Fmu)$ is analytically graph-parametrized in the coordinates $(\theta_1, r_1, \theta_2, r_2)$ by \\ \mbox{$v_\mu \colon \mathbb{A} \times ]- \theta_2^{\tilde \delta} + \rho,  \theta_2^{\tilde \delta} -\rho[ \to \mathbb{R}$.} Furthermore,
\begin{equation}\label{eq:Vmu_graph2}
    \| v_\mu - v_0 \|_{\funCr{2}} \leq c_\star^{\nu(\mu, \sigma)}.
\end{equation}
\end{lemma}

Our last lemma allows one to obtain the graph-parametrization of $\Phi^{f^\mu}(W^-(\mathcal{A}, \Fmu))$ 
out of the one of $W^-(\mathcal{A}, \Fmu)$. It is used in the proofs of Lemma \ref{lemma:10} and Proposition \ref{lemma:graph_A}.

\begin{lemma}\label{lemma:app2}
Let $]a,b[ \subset \mathbb{T} \setminus \{ \demi \}$ be an open interval and $\frac{b-a}{2} > \rho >0$. Let us assume that there exists $\mu_\star >0$ and $c \in ]0,1[$ such that for any $0 \leq \mu \leq \mu_\star$, $W^{-}(\mathcal{A}, \Fmu)$ is parametrized by an analytic map $v_\mu \colon \mathbb{A} \times ]a,b[ \to \mathbb{R}$ such that 
\begin{equation}\label{eq:vuC2}
\| v_\mu \|_{\funCr{2}} \leq c^{\nu(\mu, \sigma)}.
\end{equation}
Then, there exist $C>0$, $\mu_\star >0$ and $c \in ]0,1[$ such that for any $0 \leq \mu \leq \mu_\star$, $\phi^{f^\mu}(W^{-}(\mathcal{A}, \Fmu))$ is parametrized by an analytic map $\hat v_\mu \colon \mathbb{A} \times ]a + \rho,b-\rho[ \to \mathbb{R}$ such that
\begin{equation}\label{eq:hatvmu}
\| \hat v_\mu \|_{\funCr{2}} \leq C \mu \| f_2^\mu \|_{\funCr{2}(]a,b[)}.
\end{equation}
\end{lemma}

\begin{proof}
The proof follows exactly the same outline as the one of Lemma \ref{lemma:app9}. We set
$$ \psi \colon \begin{array}{ccl}  \mathbb{A} \times ]a,b[ & \to &  \mathbb{A} \times ]a,b[\\ (\theta_1, r_1, \theta_2) & \mapsto &  (\theta_1, r_1- \mu f_1^{'}(\theta_1) f_2^\mu(\theta_2), \theta_2) \end{array}.$$
By Eq. \eqref{eq:vmuC2} and the Faa-Di-Bruno formula, there exists $C_1 >0$ such that for $0 \leq \mu \leq \mu_\star$
\begin{equation}\label{eq:psifmu}
\| \psi - \Id \|_{\funCr{2}(\mathbb{A} \times ]a,b[)} \leq C_1 \mu \| f^{\mu} \|_{\funCr{2}(]a,b[)}.
\end{equation}
\vskip2mm
Let us set prove that $\psi \colon \mathbb{A} \times ]a + \rho,b-\rho[ \to \mathbb{A} \times ]a + \rho,b-\rho[$ is an analytic diffeomorphism. From the properties of $f_2^\mu$, for any $\mu$ small enough,
$$\forall x \in \mathbb{A} \times ]a,b[, \| \psi(x) - x \| \leq \frac{\rho}{2}.$$
$\psi$ also has its differential close enough to the identity and as in the proof of Lemma \ref{lemma:app9}, we obtain that $\psi \colon \mathbb{A} \times ]a + \rho,b-\rho[ \to \mathbb{A} \times ]a + \rho,b-\rho[$ is an analytic diffeomorphism.
\vskip2mm
We set $\Pi \colon \mathbb{A}^2 \to \R \colon (\theta_1, r_1, \theta_2, r_2) \mapsto r_2.$ The map
$$ 
v_\mu \colon \begin{array}{ccl} \mathbb{A} \times ]a + \rho,b-\rho[ &\to & \mathbb{A} \times ]a + \rho,b-\rho[\\ x & \mapsto & \Pi \circ \Phi^{f^\mu} ( \psi^{-1}(x), v_\mu \circ \psi^{-1}(x) )	 \end{array}
 $$
is analytic and parametrizes $\phi^{f^\mu}(W^{-}(\mathcal{A}, \Fmu))$. The estimate \eqref{eq:hatvmu} follows from 
equation\eqref{eq:vuC2}, Eq. \eqref{eq:psifmu} and one more use of the Faa-Di-Bruno formula.
\end{proof}

\section{Normal hyperbolicity in symplectic geometry}\label{sec:appB}

This appendix details the symplectic geometry of the stable and unstable manifolds. More precisely, let $M$ be a symplectic manifold, $f$ a symplectomorphism and $V\subset M$ an invariant submanifold for $f.$ Under some assumptions on the hyperbolicity of $f$ around $V,$ this appendix proves the coisotropy of the stable and unstable manifolds of $V$ and describe their characteristic foliations. See the lemma \ref{lemma:appB} for a precise statement.This result is applied at the section \ref{sec:graph_param_circles} to study the geometry of stable and unstable manifolds of invariant circles $(C_{r_1})_{r_1 \in \R}$ for $\Fmu$ and to prove their graph-parametrizations.

\vskip2mm

For now, let $(M, \|.\|)$ be a smooth Riemannian manifold, $f$ a smooth diffeomorphism of $M$ and $V \subset M$ an invariant submanifold for $f.$ Let $E$ be a subbundle of $T_V M$ such that $Tf(E) \subset E.$ For $a \in V,$ we introduce the following notations:
\begin{equation}
    B_a(E) = \{x \in E_a, \|x\| \leq 1 \},
\end{equation}
and denoting by $\|T_a f_{|E}\| = \sup\{\|T_a f. u \|, u \in B_a(E) \},$ we set
\begin{equation}
    M(Tf_{|E}) = \sup\{ \|T_a f_{|E}\|, a \in V \}, \quad m(Tf_{|E}) = \frac{1}{M(Tf^{-1}_{|E})}.
\end{equation}
Let $s$ be a positive integer.
\begin{definition}[Normal hyperbolicity]
$V$ is $s$-normally hyperbolic for $f$ if there exists $E^+$ and $E^-$ two subbundles of $T_V M$ and a metric $\|.\|$ on $M$ such that
\begin{equation}
    T_V M = E^+ \oplus T_V V \oplus E^- \text{ and } Tf(E^\pm) \subset E^\pm,
\end{equation}
and
\begin{equation}
     M(Tf_{|E^+}) < (m(Tf_{|TV}))^s \leq 1 \leq (M(Tf_{|TV})^s< m(Tf_{|E^-}).
\end{equation}
\end{definition}

\begin{theorem}[Local invariant manifolds] Assume that $N$ is an $s$-normally hyperbolic invariant submanifold for $f$. Then
there exists a neighborhood $N$ of $V$ in $M$ such that, denoting by $d$ the distance on $M$ associated to $\|.\|,$
\begin{align}
    W^+(V,f) &= \{ z \in N, \quad \forall \rho \in ]M(Tf_{|E^+}) , m(Tf_{|TV}) [, \quad \lim\limits_{n \to \infty} \rho^{-n} d(f^n(z), V)=0 \}\\
    W^-(V,f) &= \{ z \in N, \quad \forall \rho \in ]m(Tf_{|TV}) , M(Tf_{|E^-}) [, \quad  \lim\limits_{n \to \infty} \rho^{-n} d(f^{-n}(z), V)=0 \}
\end{align}
are $\funCr{s}$-submanifolds of $N.$ Furthermore, for any $z \in V,$ $W^{\pm}(V,f)$ is tangent at $z$ to $E^\pm \oplus TV.$ 
\end{theorem}

As a consequence, for any $z \in W^\pm(V,f),$ there exists a unique $x \in V$ such that $z \in W^\pm(x,f).$ Let us set
\begin{equation}
    x = l^\pm(z) \in V.
\end{equation}

\begin{proposition}[Control set]
There exists a tubular neighborhood $\hat{N}$ of $V$ in $N$ and two constants $\chi >0$ and $ \mu >0$ with $\chi \mu < 1$ such that: for any $z \in W^+(V,f) \cap \hat{N}:$
\begin{align}
    \forall v \in T_z W^+(V,f), \; \| T_z f \cdot v\| \leq \mu \| v \|\\
    \forall v \in T_z W^+(l^+(z),f), \; \| T_z f \cdot v\| \leq \chi \| v \|\\
    \forall v \in T_z W^-(V,f), \; \| T_z f^{-1} \cdot v\| \leq \mu \| v \|\\
    \forall v \in T_z W^-(l^-(z),f), \; \| T_z f^{-1} \cdot v\| \leq \chi \| v \|.
\end{align}
$\hat{N}$ is said to be a control set for $(V,f).$
\end{proposition}

\begin{lemma}\label{lemma:appB}
Let $(M, \Omega)$ a smooth symplectic manifold, $f$ a symplectomorphism and $V$ a smooth submanifold being invariant for $f.$ Assume $V$ to be $s$-normally hyperbolic for $f,$ and let $\hat{N}$ a control set for $(f,V)$ and $C>0$ such that
\begin{equation}
    \forall z \in \hat{N}, \forall v,w \in T_zM, |\Omega(v,w)| \leq C \| v \| \| w\|.
\end{equation}
We assume the dimension of $W^\pm(x,f)$ to be equal for any $x \in V.$ Then:
\begin{enumerate}
    \item for any $x \in V,$ $W^\pm(x,f)$ is isotropic,
    \item $W^\pm(V,f)$ is coisotropic,
    \item the leaf of $x \in V$ for the coisotropic characteristic foliation of $W^\pm(V,f)$ is $W^\pm(x,f).$ 
\end{enumerate}
\end{lemma}

\begin{proof}
Let $z \in W^+(V,f) \cap \hat{N}.$ Since $f$ is symplectic: for any $v \in T_z W^+(V,f),$ $w \in T_z W^+(l^+(z),f)$ and $m \in \mathbb{N,}$
\begin{align}
    |\Omega(v,w)| &= | \Omega(T_z f^m(v), T_z f^m(w))|\\
    &\leq C \| T_z f^m \cdot v \| \| T_z f^m \cdot w \|\\
    &\leq C (\mu \chi)^m \| v \| \| w \|.
\end{align}
Letting $m \to \infty$ proves  $T_z W^+(V,f) \subset \left(T_z W^+(l^+(z),f) \right)^\perp.$ Since $z$ is arbitrary and $W^+(x,f) \subset W^+(V,f),$ for any $x \in V,$ $W^+(x,f)$ is isotropic.
Let us set $2n$ for the dimension of $M$, $n_0$ for the dimension of $V$ and $\Bar{n}$ for the dimension of $W^+(x,f)$. From $T_V M = E^+ \oplus T V \oplus E^-$ follows 
\begin{equation}
    2n = 2 \Bar{n} + n_0
\end{equation} 
The foliation of $W^+(V,f)$ provides that the dimension of $W^+(V,f)$ is $n_0 + \Bar{n}.$ From linear algebra:
\begin{equation}\label{eq:app_dim_folchar}
    \dim\left(T_z W^+(V,f)^\perp \right) = 2n - (n_0 + \Bar{n}) = \Bar{n}.
\end{equation}
From this, we deduce the coisotropy of $W^+(V,f)$. Its characteristic foliation follows from equation~\eqref{eq:app_dim_folchar}. The proof is similar for unstable manifolds.
\end{proof}

\end{appendix}

\bibliographystyle{alpha}
\bibliography{bib.bib}

\end{document}